\documentclass[11pt]{article}

\usepackage{amsmath,amssymb,amsfonts,amsthm,mathtools,mathrsfs,bbm,bm,dsfont,bbold,upgreek,amstext,amsopn,amscd}

\usepackage{yfonts}

\usepackage{graphicx,epsfig,psfrag,pgfplots}
\usepackage[all]{xy}
\usepackage{tikz-cd}

\usepackage[english]{babel}
\usepackage{geometry}
\usepackage{emptypage}
\usepackage{indentfirst}
\usepackage{fancyhdr}
\usepackage{float}
\usepackage[absolute]{textpos}

\usepackage{caption}
\usepackage{esint}

\usepackage{xcolor}

\usepackage{makeidx}
\usepackage{pifont}

\usepackage{hyperref}

\newtheorem{theorem}{Theorem}
\newtheorem*{prop*}{Theorem}

\newtheorem{coro}[theorem]{Corollary}
\newtheorem{defi}[theorem]{Definition}
\newtheorem{lemma}[theorem]{Lemma}
\newtheorem{prop}[theorem]{Proposition}
\newtheorem{rmk}[theorem]{Remark}

\numberwithin{equation}{section}
\numberwithin{theorem}{section}

\renewcommand{\epsilon}{\varepsilon}

\newcommand{\ZZZ}{\mathds{Z}}
\newcommand{\CCC}{\mathds{C}}
\newcommand{\NNN}{\mathds{N}}

\newcommand{\RRR}{\mathds{R}}
\newcommand{\TTT}{\mathds{T}}
\newcommand{\uno}{\mathds{1}}

\newcommand{\calA}{{\mathcal A}}
\newcommand{\BB}{{\mathcal B}}

\newcommand{\OOOO}{{\mathcal O}}

\newcommand{\calH}{{\mathcal H}}

\newcommand{\calL}{{\mathcal L}}
\newcommand{\MM}{{\mathcal M}}
\newcommand{\NN}{{\mathcal N}}

\newcommand{\calP}{{\mathcal P}}
\newcommand{\calQ}{{\mathcal Q}}
\newcommand{\RR}{{\mathcal R}}
\newcommand{\SSSS}{{\mathcal S}}
\newcommand{\TT}{{\mathcal T}}

\newcommand{\gote}{{\mathfrak e}}

\newcommand{\gotl}{{\mathfrak l}}

\newcommand{\gotq}{{\mathfrak q}}

\newcommand{\gotw}{{\mathfrak w}}

\newcommand{\gotC}{{\mathfrak C}}

\newcommand{\gotF}{{\mathfrak F}}

\newcommand{\gotL}{{\mathfrak L}}

\newcommand{\gotR}{{\mathfrak R}}

\newcommand{\gotT}{{\mathfrak T}}

\newcommand{\matG}{{\mathscr G}}
\newcommand{\matH}{{\mathscr H}}

\newcommand{\matP}{{\mathscr P}}
\newcommand{\matQ}{{\mathscr Q}}
\newcommand{\matR}{{\mathscr R}}

\newcommand{\matU}{{\mathscr U}}
\newcommand{\matV}{{\mathscr V}}

\newcommand{\matW}{{\mathscr W}}

\newcommand{\und}{\underline}

\newcommand{\ttV}{\mathtt{V}}
\newcommand{\ttW}{\mathtt{W}}

\newcommand{\ol}{\overline}

\usepackage{pgfplots}
\usepackage{caption}
\usepackage{subcaption}

\newcommand{\io}{\infty}
\newcommand{\e}{\varepsilon}
\newcommand{\al}{\alpha}
\newcommand{\de}{\delta}

\newcommand{\be}{\beta}

\newcommand{\m}{\mu}
\newcommand{\x}{\xi}

\newcommand{\g}{\gamma}
\newcommand{\om}{\omega}
\newcommand{\h}{\eta}

\newcommand{\f}{\varphi}
\newcommand{\s}{\sigma}
\newcommand{\z}{\zeta}
\newcommand{\id}{\mathbb{1}}
\newcommand{\del}{\partial}

\newcommand{\av}[1]{\langle #1 \rangle}

\newcommand{\SSS}{\boldsymbol{S}}

\newcommand{\ii}{{\rm i}}

\newcommand{\vto}{\mathop{\vartheta}\limits^ \circ}
\newcommand{\sto}{\mathop{\SSS}\limits^ \circ}
\newcommand{\pto}{\mathop{\calP}\limits^ \circ}

\newcommand{\bvert}{\boldsymbol{\vert}}

\newcommand{{\resonance}}{relevant self-energy cluster }

\def\tilde#1{\widetilde{#1}}
\newcommand{\jap}[1]{\langle #1 \rangle}

\DeclareMathOperator{\Val}{\matV}
\DeclareMathOperator{\Wal}{\matW}

\DeclareMathOperator{\dist}{dist}

\def\ins#1#2#3{\vbox to0pt{\kern-#2 \hbox{\kern#1 #3}\vss}\nointerlineskip}

\makeindex

\begin{document}

\title{\bf Almost-Periodic Solutions for Quasi-Integrable Hamiltonian Systems on an Infinite Lattice}

\author
{\bf Ruben Bottini, Livia Corsi
\vspace{2mm}
\\ \small
 Dipartimento di Matematica, Universit\`a di Roma Tre, Roma,
I-00146, Italy
\\ \small 
E-mail: ruben.bottini@uniroma3.it, livia.corsi@uniroma3.it}

\date{}

\maketitle

\begin{abstract}
%
%
We extend the classical KAM theorem to the case of a quasi-integrable Hamiltonian system on the lattice $\ZZZ$,
namely we prove that a relatively large set of invariant tori for the unperturbed dynamics persists under perturbation,
provided a quantitative ``twist” condition and a strong analyticity assumption on the Hamiltonian. 
We use a renormalization-group scheme based on the so-called tree formalism, which extends naturally from
the finite dimensional case.
%
%

\smallskip

\noindent{\bf Keywords}: {KAM theory, infinite-dimensional Hamiltonian systems, renormalization group}

\smallskip

\noindent{\bf MSC classification}: {37K55, 37K06}

\end{abstract}

\tableofcontents

\section{Introduction}\label{introduction}

The study of dynamical systems has been a cornerstone of Mathematical Physics for centuries. A 
particularly rich and challenging area of
investigation is the realm of Hamiltonian systems,
which provides a mathematical framework for describing a vast array of phenomena, from classical 
mechanics to quantum field theory.

In particular, for quasi-integrable Hamiltonian systems in finite dimension, the persistence of 
invariant tori has been a central focus of research:
in fact, in a completely integrable Hamiltonian system each initial condition gives rise to 
motion confined on an invariant torus on which the dynamics is linear,
so it is natural to ask whether some of these tori persist under perturbation.

A major breakthrough in this context, in the case of finite dimensional phase spaces,
is due to Kolmogorov, Arnol'd and Moser \cite{kol,Ar1,Mos}, who were able to overcome the technical problem 
related to the appearance, in the perturbative expansion, of arbitrarily
 small divisors: in fact, the presence of small divisors makes it impossible to use classical analytical
  tools such as the standard Implicit Function Theorem.
  
Roughly, the idea of KAM is the following: first, one fixes the frequency vector of the torus so that it satisfies a suitable arithmetic condition and then, using a ``twist'' assumption allowing frequency-to-amplitude modulation,
one compensates the small divisors with a rapidly convergent Newton-type method (i.e. a super-exponential algorithm, mimicking Newton's method of tangents), 
which counterbalances the divergences introduced by the small divisors. In particular, the ``twist'' assumption
also ensures that the measure of the set of initial data in a ball giving rise to such quasi-periodic motions is in fact
asymptotically full.

Many physically relevant models — such as nonlinear wave equations, beam and plate 
models in elasticity, and infinite lattices in solid-state physics — naturally lead to 
infinite-dimensional Hamiltonian systems: the aim of this paper is to extend the KAM theorem to the
infinite-dimensional setting. 

With this in mind, let us first describe the classical KAM theorem in a bit more detail. Consider a
quasi-integrable smooth Hamiltonian of the form
\begin{equation}\label{hami}
\calH(\theta,I) = h(I) + \e f(\theta,I),\qquad (\theta,I) \in \TTT^d\times\RRR^d,
\end{equation}
and fix $I_0\in\RRR^d$ so that $\om(I_0):=\del_I h(I_0)$ satisfies some quantitative non-resonance condition.
Assume that the matrix $\del_I^2 h$ is invertible in a neighbourhood of $I_0$ (\emph{twist condition}), then the 
KAM theorem states that the corresponding torus \emph{survives the perturbation}, i.e.

\begin{enumerate}

\item the corresponding Hamilton equations admit an invariant manifold $\TT_\e$, 

\item $\TT_\e$ is $\e$-close to the ``flat torus'' torus $\TT_0:=\TTT^d\times\{I_0\}$

\item the dynamics
on $\TT_\e$ is analytically conjugated with the dynamics on $\TT_0$, which in turn is
 given by $(\f,I_0)\mapsto(\f + \om(I_0)t,I_0)$, 

\end{enumerate}

\noindent
provided
$\e$ is ``small enough'' depending on the regularity of $f$, on $(\del_I^2 h)^{-1}$ and on
the quantitative non-resonance condition.
For classical KAM, the latter is the Diophantine condition: we say that $\om\in\RRR^d$ is
$\g$-\emph{Diophantine} if\footnote{Here and henceforth $\|\cdot\|_p$ denotes the standard $\ell^p$-norm, while $\|\cdot\|$
denotes the $\ell^\io$-norm.}
\begin{equation}\label{diof}
|\om\cdot\nu|>\frac{\gamma}{\|\nu\|_1^\tau}, \qquad \forall\ \nu\in\ZZZ^d\setminus\{0\}.
\end{equation}

In particular it is well known that the relative measure of vectors satisfying \eqref{diof} in some ball
is equal to $1- O(\g)$ for $\tau > d-1$, and it is zero for $\tau = d-1$. Finally, for $\tau<d-1$ no vector in $\RRR^d$
satisfies \eqref{diof}. This, together with the invertibility assumption on $\del^2 h$, implies that
for many choices of $I_0$, the corresponding torus survives the perturbation, provided the smallness condition
\[
|\e|< \frac{C\g^2}{(d!)^\al}
\]
for some constants $\al$, $C$ depending on the regularity of $f$ and on $(\del_I^2 h)^{-1}$.

It is therefore clear that extending such a result to an infinite-dimensional setting requires some work.

If we consider the simplified $D$-dimensional Hamiltonian
\begin{equation}\label{toy}
\calH(\theta,I) = \frac{1}{2}I\cdot I + \sum_{j=1}^D \e_j f_j(\theta_1,\ldots,\theta_{d_j}),\qquad d_{j-1}<d_j,\quad j=2,\ldots D,
\end{equation}
and for each $j=1,\ldots,D$ one assumes the Diophantine condition 
\[
|\gotw_j\cdot \nu| > \frac{\g_j}{\|\nu\|_1^{\tau_j}},\qquad \forall\ \nu\in\ZZZ^{d_j}\setminus\{0\},\qquad \
\gotw_j=(\om_1,\ldots,\om_{d_j})
\]
then if
\[
|\e_j|< \frac{C\g_j^2}{(d_j!)^\al},
\]
one may expect to be able to prove the persistence of tori also for $D\to+\infty$,
for instance requiring $\e_j\sim (d_j)^{-\al}$ or $\g_j\sim (d_j)^{\al/2}$: in fact these are roughly the ideas 
of P\"oschel \cite{Poo} and Chierchia-Perfetti \cite{CP} respectively.
Other classical results in this context are those in \cite{way,FSW,Psch}, where short range interaction or
special spatial structure are considered.

If one wants to directly consider the infinite-dimensional setting, it is worth remembering that while all norms
are equivalent in a finite dimensional space, this is not the case in infinite-dimensional settings: a weaker norm
defines a much larger space, potentially allowing more room 
 for the solution to ``escape'' from a confined region (see for instance \cite{CKSTT,GHP}). This phenomenon
 highlights the interplay between regularity, compactness, and the persistence of invariant tori.
On the other hand it
may be possible that, by carefully choosing the norms, one may obtain bounds uniform in the dimension: this
is essentially the idea of Bourgain in \cite{Brg}, which has been exploited and extended also in \cite{CGP}, where 
the special class of \emph{infinite dimensional mechanical Hamiltonians} is considered.
Precisely in \cite{CGP}, the same idea as in \cite{Poo,CP} is exploited although encoded in the norm: they require
the analyticity strip of $f$ w.r.t.~$\theta_j$ to grow to infinity fast enough as $j\to+\infty$.

The purpose of this paper is to extend the result in \cite{CGP} to a broader class of infinite-dimensional
Hamiltonian systems. While in \cite{CGP} the setting is restricted to a mechanical system of infinitely many
weakly interacting rotators, with perturbations depending only on the angular variables, here we consider
general nearly-integrable Hamiltonians of the form \eqref{hami}, with infinitely many degrees of freedom
and with a perturbation depending on both the angle and action variables.
This entails two additional difficulties, which require a different functional setting w.r.t.~the one in
\cite{CGP}. First, it is not sufficient to require the Hamiltonian to be analytic as a scalar function: 
one also needs  regularity and boundedness properties of its associated Hamiltonian vector field. 
In particular, this leads us to impose strong analyticity assumptions with respect to the action variables, 
controlling all Fréchet derivatives in suitable operator norms. Second, the usual finite-dimensional twist 
condition must be replaced by a quantitative condition on the hessian of $h(I)$, which is trivially satisfied
when $\del^2h = \uno$.
Indeed, in the infinite-dimensional setting, invertibility alone does not provide the uniform bounds 
needed in the perturbative construction. We therefore require both the hessian and its inverse to 
belong to suitable classes of majorant operators, acting boundedly on the action space and on the 
space of bounded sequences; see Definition \ref{differenzialiliv}.

The functional setting is encoded in the spaces $\mathscr{H}^s_{\star,\rho}$; see Definition \ref{sobolev}.
These spaces combine analytic regularity in the angular variables, expressed through an exponentially 
weighted Fourier norm, with quantitative analytic regularity in the action variables. The angular weight is 
chosen so as to provide an increasing analyticity width for the modes with higher indices, while the 
action-variable norm controls the full sequence of Fréchet derivatives required in the construction. 
In this way, the functional assumptions provide a framework in which both the Hamiltonian vector 
field and the infinite-dimensional twist operator can be controlled quantitatively.

Let us describe our main result in more concrete terms. Consider an infinite-dimensional nearly-integrable Hamiltonian system satisfying the regularity and the quantitative twist assumptions mentioned above. 
If the frequency $\om$ associated with a given action via the unperturbed hamiltonian
satisfies a suitable non-resonance 
condition, then, for sufficiently small perturbations,
the corresponding invariant torus $\TT$ of the integrable 
system persists:  the perturbed system possesses an invariant set which can be 
parametrized as a small deformation of $\TT$, and the dynamics on such a set is analytically 
conjugated to the linear flow with frequency $\om$ on $\TT$. 
Moreover, the construction is not confined to a single prescribed torus: if the unperturbed
hamiltonian is quadratic, we also obtain a 
measure-theoretic result showing that the set of initial actions for which the persistence threshold 
is bounded below by a prescribed positive value has asymptotically full measure as this value tends to zero.

Thus our result provides an infinite-dimensional KAM theorem for a general class of action-dependent
Hamiltonians, extending the mechanical setting of \cite{CGP}.

It is worth noticing that, similarly to \cite{CGP}, the non-resonance condition we require on
the frequency is the 
\emph{Bryuno condition}(see Definition \ref{br} below), which has been first introduced by Bryuno  
in the finite dimensional setting \cite{Bry}. 
Compared to the Bourgain infinite-dimensional Diophantine condition (see \eqref{diostr}), the 
infinite-dimensional Bryuno condition is the same as the classical one in finite dimension, provided one choses 
the norm on integer vectors appropriately.
It is known (see \cite{Yo1, Yo2}) that, in dimension $d=2$, the 
Bryuno condition
is the minimal condition for the KAM theorem to hold in the analytic class. However very recently it has
been proved that in dimension $d\ge3$ such condition can be further relaxed; see
 \cite{ArCo}. It would be interesting to study whether a condition in the spirit of \cite{ArCo} could
 be used also in the infinite-dimensional context.

The method we use can be seen as an infinite-dimensional extension of the one in \cite{GBG},
much like as it happens in \cite{CGP0} compared to \cite{CGPap}.
Both in the case of perturbation of harmonic oscillators \cite{CGP0,CGPap}
and the one where the unperturbed Hamiltonian satisfies a suitable ``twist'' condition, 
the method used in the infinite-dimensional context
is very similar to the one in the finite dimensional case, and it is called ``tree formalism".
A few words are in order on this technique. 
The tree formalism  has been used plenty of times both in theoretical and mathematical physics.
In the context of KAM theory it was originally introduced by Gallavotti in
 \cite{ga} inspired by the pioneering result by Eliasson in \cite{El0} 
 and it is somewhat reminiscent of the Feynmann diagrams used in Quantum Field Theory.
Roughly, it consists in looking for the solution of the equation of motion as a formal Lindstedt series,
and representing the coefficients through sums of combinatorial trees. Each node and line encodes 
analytic data (i.e., derivatives of the perturbation, frequencies, momenta), and this allows 
us to study the convergence in a systematic way. In particular, the expansion itself
somehow suggests the natural functional setting ensuring the convergence of the series.
It is worth mentioning that diagrammatic and combinatorial techniques have recently played a central role in some remarkable 
developments in kinetic theory. In particular, the works of Deng, Hani and Ma have led to major advances in the rigorous derivation of kinetic 
and fluid equations from particle systems. Among their most striking achievements, they established a long-time derivation
 of the Boltzmann equation from hard-sphere dynamics and subsequently derived the corresponding fluid equations from the underlying 
 particle dynamics, thereby resolving Hilbert's sixth problem \cite{DH,DHM,DHM2}. These results provide a remarkable illustration of the 
 effectiveness of diagrammatic methods in tackling challenging problems in mathematical physics.

 \noindent
{\bf  Acknowledgements.} We thank M.~Procesi for many useful comments on the manuscript. L.C. has been supported by the research projects PRIN 2020XBFL “Hamiltonian and dispersive PDEs”,  PRIN 2022HSSYPN “Turbulent Effects vs Stability in Equations from Oceanography” (TESEO).


\section{Preliminary Analysis}\label{funct}

Since our aim is to extend the KAM Theorem in infinite dimension, 
we first need to specify the phase space and give an appropriate meaning to the notion of real 
analyticity in an infinite dimensional setting.

\subsection{Functional Setting and Statement of the Main Result}

Let us start by introducing the phase space.

\begin{defi}\label{zetafinito}
 Set\footnote{The subscript $f$ stands for ``finite support".}
\begin{equation}\label{zetaf}
    \ZZZ^\ZZZ_f :=\{\nu\in\ZZZ^\ZZZ : \|\nu\|_1<+\infty\},
\end{equation}
and fix $\al>2$ once and for all. For every $\nu\in\ZZZ^\ZZZ_f$ we define the $\star$-norm as
\begin{equation}\label{stella}
|\nu|_\star := \sum_{j\in\ZZZ}\langle j\rangle^\alpha|\nu_j|;\qquad \langle{j}\rangle:=\max\{1,|j|\}.
\end{equation}
\end{defi}

\begin{rmk}\label{pefforza}
\emph{The condition $\|\nu\|_1<+\infty$ in \eqref{zetaf} implies that for any $\nu\in\ZZZ^\ZZZ_f$, 
there exists $j_0=j_0(\nu)>0$ such that $\nu_j=0$, for all $|j|>j_0$.}
\end{rmk}

We consider the infinite-dimensional torus $\TTT^\ZZZ$ endowed with the 
   metric\footnote{In fact, the topology induced by the metric \eqref{metrica1} 
   makes $\TTT^\ZZZ$ a Banach manifold modeled on $\ell^{\infty}(\RRR)$ {(see \cite{MP})}.}
\begin{equation}\label{metrica1}
   \dist(\theta,\,\theta'):=\sup_{j\in\ZZZ}\inf_{k\in\ZZZ}|\theta_j-\theta'_j-2k\pi|
\end{equation}
inherited from $\ell^{\io}(\RRR)$. We also introduce the Banach space of sequences
$$
\ell^{\mathfrak{q},\infty}(\RRR):=
\left\{I=\{I_j\}_{j\in\ZZZ}\,:\,I_j\in\RRR,\,\|I\|_{\ell^{\mathfrak{q},\infty}}:=
\sup_{j\in\ZZZ}|I_j|\langle j\rangle^\mathfrak{q}<+\infty\right\}
$$
and, for any $I\in\ell^{\mathfrak{q},\io}(\RRR)$ and any $\rho>0$, let
\begin{equation}\label{actions}
   \mathscr{U}_{\rho, {\bar{I}}}(\ell^{\mathfrak{q},\infty}(\RRR)):=
\left\{I=\{I_j\}_{j\in\ZZZ}\in\ell^{\gotq,\io}\,:\,\|I - \bar{I}\|_{\ell^{\mathfrak{q},\infty}}<\rho\right\}
\end{equation}
be the open ball with radius $\rho>0$ centered {at the point} $\bar{I}\in\ell^{\mathfrak{q},\infty}(\RRR)$. 
Let also $\ol{\matU}_{\rho,\bar{I}}(\ell^{\gotq,\io}(\RRR))$ be the closed ball with radius $\rho$ centered at $\bar{I}$.
{From now on we will write
$\mathscr{U}_\rho(\ell^{\mathfrak{q},\io}(\RRR)):=\mathscr{U}_{\rho,0}(\ell^{\mathfrak{q},\io}(\RRR))$, where $0$
here has to be interpreted as the null sequence, i.e~$I_j=0$ for any $j\in\ZZZ$.} Same for the closed ball.

\begin{rmk}\label{nominato}
 \emph{From now on we will restrict our analysis to the special case 
$\mathfrak{q}>1$ which in particular implies\footnote{Actually it suffices 
$\mathfrak{q}>1/2$, however we shall need $\alpha>\mathfrak{q}>1$ later on.} 
$\ell^{\mathfrak{q},\infty}(\RRR)\subseteq\ell^2(\RRR)$.
}
\end{rmk}

\begin{rmk}
\emph{
Given $I\in\ell^{\mathfrak{q},\infty}(\RRR)$ and a 
sequence $\psi\in\RRR^\ZZZ$, the quantity
\begin{equation}\label{inner}
I\cdot\psi:=\sum_{j\in\ZZZ}I_j\,\psi_j,
\end{equation}
is well defined if $|\psi_j| \lesssim |j|^{\be(\mathfrak{q}-1)}$, for some 
$\be\in(0,1)$.
}
\end{rmk}

Let us introduce the following notion of relative probability measure. 

\begin{defi} \label{mucca}
Given any $r>0$, we endow $ \ol{\matU}_r(\ell^{\gotq,\io})$ with the product probability measure $\mu_r$ induced from the
product measure on $[-1/2,1/2]^\ZZZ$ by the map
\begin{equation} \label{muuu}
\begin{aligned}
\ol{\matU}_r(\ell^{\gotq,\io})  &\longrightarrow [-1/2,1/2]^\ZZZ \\
\{I_{j}\}_{j\in\ZZZ} &\longmapsto \{ \jap{j}^\gotq I_j/(2r)\}_{j\in\ZZZ}
\end{aligned}
\end{equation}
\end{defi}


Next, we introduce the notion of ``real analiticity" for functions which depend 
on (infinitely many) angles and (infinitely many) actions. Real analytic functions 
of infinitely many angles are studied in details in ref.~\cite{MP}.

For any $s>0$ set\footnote{Here and henceforth, given any $z\in\CCC$ we denote with $\bar{z}$ its complex conjugate.}
\begin{equation}
\RR_s:= \Big\{f:\TTT^\ZZZ \to \RRR \,:\, f(\theta)=\sum_{\nu\in\ZZZ^\ZZZ_f} e^{\ii \nu\cdot\theta} f_\nu,\; \bar{f}_\nu = f_{-\nu} \in \CCC,\;
\sum_{\nu\in\ZZZ^\ZZZ_f} e^{s|\nu|_\star}|f_\nu| <\io
\Big\}.
\end{equation}
{Moreover, let $S_p$ be the group of permutations of $p$ elements.} For any $\rho>0$ set
\begin{equation}\label{analiticone}
\begin{aligned}
\calA_{{\rho}}:=\Big\{
f:&\mathscr{U}_{\rho}(\ell^{\mathfrak{q},\io}(\RRR))\to\CCC\;: \; f(I)=f({0})+
\sum_{p\ge1}\sum_{j_1,\ldots,j_p\in\ZZZ} f_{j_1,\ldots,j_p}I_{j_1}\ldots I_{j_p},\\
&f_{j_1,\ldots,j_p}\in\CCC,\,{f_{j_1,\ldots,j_p}=f_{\sigma(j_1),\ldots,\sigma(j_p)}, 
\quad \forall\, \sigma\in S_p,}\\
&|f|_\rho:= |f({0})| + \sum_{p\ge1}\left|\sum_{j_1,\ldots,j_p\in\ZZZ} |f_{j_1,\ldots,j_p} | I_{j_1}\ldots I_{j_p}\right|<\io
\Big\}.
\end{aligned}
\end{equation}

\begin{defi}$\textbf{\emph{(Real analytic function).}}$\label{deficiente}
For any $s,\rho>0$ let $\calA_{s,{\rho}}$ be the set of functions $f:\TTT^\ZZZ\times\mathscr{U}_{\rho}(\ell^{\mathfrak{q},\infty}(\RRR))\to\RRR$
such that the following holds:
\begin{enumerate}

\item $f$ is of the form
\begin{equation}\label{jedi}
\begin{aligned}
f(\theta,I) &= \sum_{\nu\in\ZZZ^\ZZZ_f} e^{\ii \nu\cdot\theta} f_{\nu}(I) = 
{f(\theta,{0})}+\sum_{p\ge1}\sum_{j_1,\ldots,j_p\in\ZZZ} f_{j_1,\ldots,j_p}(\theta)I_{j_1}\ldots I_{j_p} \\
 &={\sum_{\nu\in\ZZZ^\ZZZ_f}e^{\ii\nu\cdot\theta}f_\nu({0})+ \sum_{p\ge1} \sum_{j_1,\ldots,j_p\in\ZZZ} \sum_{\nu\in\ZZZ^\ZZZ_f}
 e^{\ii \nu\cdot\theta}f_{\nu,j_1,\ldots,j_p}I_{j_1}\ldots I_{j_p}}
\end{aligned}
\end{equation}
with $\bar{f}_{\nu}(I) =f_{-\nu}(I)\in \calA_\rho$ and $f_{j_1,\ldots,j_p}(\theta)\in\RR_s$,

\item one has
\[
\sum_{\nu\in\ZZZ^\ZZZ_f}e^{s|\nu|_\star}|f_\nu({0})|+ \sum_{\nu\in\ZZZ^\ZZZ_f} e^{s| \nu|_\star}\sum_{p\ge1} \left| \sum_{j_1,\ldots,j_p\in\ZZZ} |f_{\nu,j_1,\ldots,j_p}| I_{j_1}\ldots I_{j_p}\right|<\io.
\]

If $f\in\calA_{s,\rho}$ we say that $f$ is a real analytic function of $(\theta,I)$.
\end{enumerate}
\end{defi}

\begin{rmk}
\emph{
Note that if $f\in\calA_{s,\rho}$ then for any $\theta\in \TTT^\ZZZ$ one has $f(\theta,\cdot)\in \calA_\rho$
and for any $I\in \mathscr{U}_\rho(\ell^{\mathfrak{q},\infty}(\RRR))$ one has $f(\cdot,I)\in\RR_s$.
}
\end{rmk}
\begin{defi}\label{tensonu}
    For all $\nu\in\ZZZ^\ZZZ_f$, let us define $\nu^{q+1}$ as the symmetric 
    $q-$linear tensor
    
    $$
    \nu^{q+1}:\underbrace{\CCC^\ZZZ\times\ldots\times\CCC^\ZZZ}_{q-times}\to\CCC^\ZZZ,
    $$
    whose action is given by
    
    \begin{equation}\label{bellaz}
        \nu^{q+1}[z_1,\ldots,z_q]:=\nu\prod_{1\leq j\leq q}(\nu\cdot z_j),
    \end{equation}
    and set
    
    \begin{equation}\label{stimaz}
        \|\nu^{q+1}\|_{op}:=\sup_{\substack{\|z_j\|=1\\\forall 1\leq j\leq q}}
        \|\nu^{q+1}[z_1\ldots,z_q]\|=\|\nu\|\|\nu\|^q_1.
    \end{equation}
\end{defi}

\begin{rmk}\label{haha}
\emph{
    Since $\nu\in\ZZZ^\ZZZ_f$, the scalar products in \eqref{bellaz} are well defined. The tensor 
    $\nu^{q+1}$ is then well defined and it is continuous when acting on 
    $\ell^{{\io}}(\CCC)\times\ldots\times\ell^{{\io}}(\CCC)$. 
In the equations of motion we will work at the level of the Hamiltonian vector field, 
hence we need 
$\del_If$ to be an analytic map 
w.r.t.~the actions from $\TTT^\ZZZ\to\ell^{\infty}(\RRR)$ and $\del_\theta f$ 
to be an analytic map w.r.t.~the angles from $\TTT^\ZZZ\to\ell^{{\gotq,\io}}(\RRR)$. 
Thus, we systematically consider the $(q + 1)-$differential in $\CCC$ as a $q$-linear
 tensor with values in $\ell^{{\io}}(\RRR)$.
 }
\end{rmk}

Next we need to introduce the differentials of an analytic function of infinitely many variables:
the well-posedness of 
these definitions will be proved in Appendix \ref{stapp}.

%

\begin{defi}$\textbf{\emph{(Differentials)}.}$\label{differenziali}
Let $s,\rho>0$, $f \in \calA_{s,\rho}$, and $p,q\ge0$.
We define the $q-$th order differential w.r.t.~the angles as
\begin{equation}\label{difa}
d^q_\theta f[z_1,\ldots,z_q](\theta,I):=
\sum_{\nu\in\ZZZ^\ZZZ_f}\ii^q\prod_{1\leq n\leq q}
(\nu\cdot z_n)e^{\ii\nu\cdot\theta}{f}_\nu(I),
\quad \forall z_1,\ldots,z_q\in\ell^{{\io}}(\CCC).
\end{equation}
We also define, for all $\x_1,\ldots,\x_p\in\ell^{\mathfrak{q},\infty}(\RRR)$, 
the $p-$th order differential w.r.t.~the actions as
\begin{equation}\label{difA}
d^p_If[\x_1,\ldots,\x_p](\theta,I):=
\sum_{\nu\in\ZZZ^\ZZZ_f}e^{\ii\nu\cdot\theta}\sum_{j_1,\ldots,j_p\in\ZZZ}
\frac{\del^p {f}_\nu(I)}{\del I_{j_1}\ldots\del I_{j_p}}(\x_1)_{j_1}\ldots(\x_p)_{j_p}.
\end{equation}
If $p=q=0$ we set $d_\theta^0f(\theta,I),d_I^0f(\theta,I):=f(\theta,I)$.
\end{defi}

\begin{rmk}\label{lineari}
\emph{
Note that $d_\theta^qf(\theta,I)$ is a $q$-linear tensor defined on the 
product $\ell^{{\io}}(\CCC)\times\ldots\times\ell^{{\io}}(\CCC)$ which takes 
{complex} values. Similarly, $d_I^pf(\theta,I)$ is a $p$-linear tensor defined on the product
$\mathscr{U}_{\rho}(\ell^{\mathfrak{q},\infty}(\RRR))\times\ldots\times\mathscr{U}_{\rho}(\ell^{\mathfrak{q},\infty}(\RRR))$
which takes real values.
}
\end{rmk}

\begin{rmk}\label{componentessa}
\emph{The symbol $\del_{I_j}f_\nu(I):=\frac{\del}{\del I_j}f_\nu(I)$ has to be
interpreted as the usual partial derivative with respect to the $j-$th 
component of the sequence $I\in\ell^{\mathfrak{q},\infty}(\RRR)$.
Note that $\del_{I_j}f$ is a component of the sequence $\del_If:=\{\del_{I_j}f\}_{j\in\ZZZ}$ 
and we shall prove — again in Appendix \ref{stapp} — that this sequence coincide with 
the $\ell^2-$gradient of $f$ w.r.t.~the actions, and satisfies the Cauchy 
estimates in $\ell^{\infty}(\RRR)$.
Similarly, the sequence 
$\del_\theta f:=\{\del_{\theta_j}f\}_{j\in\ZZZ}$ coincides with the $\ell^2-$gradient w.r.t.~the angles, 
and it satisfies the Cauchy estimates in $\ell^{{\gotq,\io}}(\RRR)$.
}
\end{rmk}

\begin{rmk}
\emph{Composing the differentials \eqref{difa}, \eqref{difA} in Definition \ref{differenziali}, 
one has
$$
\begin{aligned}
d^q_\theta d^p_If[z_1,\ldots,z_q,\x_1,\ldots,\x_p](\theta,I)=&
\sum_{\nu\in\ZZZ^\ZZZ_f}\ii^q\prod_{1\leq n\leq q}(\nu\cdot z_n)
e^{\ii\nu\cdot\theta}\\
&\times\sum_{j_1,\ldots,j_p\in\ZZZ}
\frac{\del^pf_\nu(I)}
{\del I_{j_1}\ldots\del I_{j_p}}(\x_1)_{j_1}\ldots(\x_p)_{j_p},
\end{aligned}
$$
for all $z_1,\ldots,z_q\in\ell^\io(\RRR),\,\x_1,\ldots,\x_p\in\ell^{\mathfrak{q},\infty}(\RRR)$. Note that by definition
one has $d^q_\theta d^p_If[z_1,\ldots,z_q,\x_1,\ldots,\x_p]=
d^p_Id^q_\theta f[z_1,\ldots,z_q,\x_1,\ldots,\x_p]$.
}
\end{rmk}

Remark \ref{lineari} allows us to define the operator norms
\begin{equation}\label{normesicure}
\|d_\theta^qf(\theta,I)\|_{op,\io}:=\sup_{\substack{{\|z_j\|=1}\\
{\forall j=1,\ldots,q}}}|d_\theta^qf[z_1,\ldots,z_q](\theta,I)|;
\end{equation}
and
\begin{equation}\label{normesicure2}
\|d_I^pf(\theta,I)\|_{op,\gotq,\io}:=
\sup_{\substack{{\|\x_j\|_{\mathfrak{q},\infty}=1}\\
{\forall j=1,\ldots,p}}}|d_I^pf[\x_1,\ldots,\x_p](\theta,I)|.
\end{equation}

Using Definition \ref{differenziali}, we can prove (see Lemma \ref{existebis} and Corollary
\ref{existe2} in Appendix \ref{stapp}) that if
$f:\TTT^\ZZZ\times\mathscr{U}_{\rho}(\ell^{\mathfrak{q},\infty}(\RRR))\to\RRR$ admits the series representation \eqref{jedi} and 
its analytic norm 
\begin{equation}\label{eccolaqui}
|f|_{s,\rho,\star}:=\sum_{\nu\in\ZZZ^\ZZZ_f}
e^{s|\nu|_\star}\sum_{p\ge0}\frac{1}{p!}\|d_I^pf_\nu(0)\|_{op,\gotq,\io}\rho^p
\end{equation}
is finite, then $f$ is a real analytic function.

\medskip

Next we need to introduce the notion of regular vector field.

\begin{defi}\label{anangle}$\textbf{\emph{(Sequences analytic w.r.t.~the angles).}}$
Let $(\ell(\RRR),|\cdot|_\ell)$ be a sequence space on $\RRR$ {indexed by $\ZZZ$}. We say that 
$g:\TTT^\ZZZ\to\ell(\RRR)$ is a sequence analytic w.r.t.~the angles 
if, for all $j\in\ZZZ$, $g_j$ is a real analytic function of infinitely many angles. 
Equivalently, $g$ can be written as   
$$
g(\theta)=\sum_{\nu\in\ZZZ^\ZZZ_f}e^{\ii\nu\cdot\theta}g_\nu;\qquad \bar{g}_\nu=g_{-\nu}\in\ell(\CCC)
$$
and its analytic norm   
$$
|g|_{s,\ell}:=\sum_{\nu\in\ZZZ^\ZZZ_f}e^{s|\nu|_\star}|g_\nu|_\ell
$$
is finite.
\end{defi}

\begin{defi}\label{anactions}$\textbf{\emph{(Sequences analytic w.r.t.~the actions).}}$
Let $(\ell(\RRR),|\cdot|_\ell)$ be a sequence space on $\RRR$ {indexed by $\ZZZ$}. We say that a 
function $g:\mathscr{U}_\rho(\ell^{\mathfrak{q},\infty}(\RRR))\to\ell(\RRR)$ is a sequence
analytic w.r.t.~the actions if, for all $j\in\ZZZ$, $g_j$ is a real analytic function 
of infinitely many actions. Equivalently, $g$ can be written as
$$
g(I)=\sum_{p\ge0}\frac{1}{p!}d_{I}^pg\underbrace{[I,\ldots,I]}_{p-times}(0)
$$
and its analytic norm
$$
|g|_{\rho,\ell}:=\sum_{p\ge0}\frac{1}{p!}\bvert d_I^pg(0)\bvert_{op,\ell}\rho^p
$$
is finite, where we denoted with $\|\cdot\|_{op,\ell}$ the majorant operator 
norm induced by the $\ell(\RRR)$-norm, i.e. 
\begin{equation}\label{om2}
    \bvert d^p_Ig(0)\bvert_{op,\ell}:=
    \sup_{\|\x_j\|_{\mathfrak{q},\infty}=1}\left|
    \sum_{j_1,\ldots,j_p\in\ZZZ}\left|\frac{\del^pg(0)}{\del I_{j_1}\ldots\del I_{j_p}}\right|_{{\ell}}
    (\x_1)_{j_1}\ldots(\x_p)_{j_p}\right|.
\end{equation}
\end{defi}

If $\ell(\RRR)=\ell^{\infty}(\RRR)$, we shorten $\bvert\cdot\bvert_{op,\ell^{\infty}}=\bvert\cdot\bvert_{op,\infty}$, while if 
$\ell(\RRR)=\ell^{\mathfrak{q},\infty}(\RRR)$, we shorten
$\bvert\cdot\bvert_{op,\ell^{\mathfrak{q},\infty}}=\bvert\cdot\bvert_{op,\mathfrak{q},\infty}$. 
In view of Definitions \ref{anangle}, \ref{anactions}, one has the following definition.

\begin{defi}$\textbf{\emph{(Analytic sequences).}}$\label{anal}
Let $(\ell(\RRR),|\cdot|_\ell)$ be a sequence space on $\RRR$ {indexed by $\ZZZ$}. 
We say that a function $g:\TTT^\ZZZ\times\mathscr{U}_\rho
(\ell^{\mathfrak{q},\infty}(\RRR))\to\ell(\RRR)$ is an analytic sequence if it is a sequence in $\ell(\RRR)$
analytic w.r.t.~both the angles and the actions, i.e.~$g$ can be written as 
$$
g(\theta,I)=\sum_{\nu\in\ZZZ^\ZZZ_f}e^{\ii\nu\cdot\theta}\sum_{p\ge0}
\frac{1}{p!}d_I^pg_\nu\underbrace{[I,\ldots,I]}_{p-times}(0),
$$
its analytic norm
\begin{equation}\label{doppiosenso}
|g|_{s,\rho,\ell}:=\sum_{\nu\in\ZZZ^\ZZZ_f}e^{s|\nu|_\star}\sum_{p\ge0}\frac{1}{p!}\bvert d_I^pg_\nu(0)\bvert_{op,\ell}\rho^p
\end{equation}
is finite, {and the condition $(g_\nu)_j=\overline{(g_{-\nu})_j}$ holds for all $\nu\in\ZZZ^\ZZZ_f$ and for all $j\in\ZZZ$.}
\end{defi}

If $\ell(\RRR)=\ell^{\infty}(\RRR)$, we shorten $|\cdot|_{s,\rho,\ell^{\infty}}=|\cdot|_{s,\rho,\infty}$, while if 
$\ell(\RRR)=\ell^{\mathfrak{q},\infty}(\RRR)$, we shorten $|\cdot|_{s,\rho,\ell^{\mathfrak{q},\infty}}=|\cdot|_{s,\rho,\mathfrak{q},\infty}$.

\begin{defi}\label{sobolev}
For all $s,\,\rho>0$ we denote with $\mathscr{H}^s_{\star,\rho}:=\mathscr{H}^s_{\star}
(\TTT^\ZZZ\times\mathscr{U}_{\rho}(\ell^{\mathfrak{q},\infty}(\RRR)),\RRR)$ 
the space
\begin{equation}\label{estospazio}
\begin{aligned}
\mathscr{H}^s_{\star,\rho}:=
\Big\{f:\TTT^\ZZZ\times\mathscr{U}_{\rho}(\ell^{\mathfrak{q},\infty}(\RRR))\to 
&\RRR\,\,:\,\,f(\theta,I)=\sum_{\nu\in\ZZZ^\ZZZ_f}e^{\ii\nu\cdot\theta}f_\nu(I), \\
&
\bar{f}_{\nu}(I) = f_{-\nu}(I),
\,\,\|f\|_{s,\rho,\star}<+\infty \Big\},
\end{aligned}
\end{equation}
where the $\mathscr{H}^{s}_{\star,\rho}$-norm is defined as
\begin{equation}\label{om1}
\|f\|_{s,\rho,\star}:=\sum_{\nu\in\ZZZ^\ZZZ_f}e^{s|\nu|_\star}|f_\nu(0)|+
\sum_{\nu\in\ZZZ^\ZZZ_f}\sum_{p\ge0}\frac{1}{p!}e^{s|\nu|_\star}\rho^p\bvert d^p_I
\del_If_\nu(0)\bvert_{op,\mathfrak{q},\infty}.
\end{equation}
Moreover, given any Banach space $(X,|\cdot|_{X})$, we denote with
 $\mathscr{H}^s_\star(\TTT^\ZZZ,X)$ the set of functions $u:\TTT^\ZZZ\to X$ such that
 the $\mathscr{H}^{s}_\star$-norm
$$
\|u\|_{s,\star,X}:=\sum_{\nu\in\ZZZ^\ZZZ_f}e^{s|\nu|_\star}|u_\nu|_X
$$
is finite.
If the Banach space is $(\RRR,|\cdot|)$, we shorten
$\|\cdot\|_{s,\star,\RRR}=\|\cdot\|_{s,\star}$.
\end{defi}

In appendix \ref{stapp} we show that the space $\mathscr{H}^s_{\star,\rho}$ is a subspace 
of the space of real analytic functions. Hence from now on we restrict our analysis on 
functions in $\mathscr{H}^s_{\star,\rho}$. Also, it follows that if 
$f\in\mathscr{H}^s_{\star,\rho}$, then $f$ admits a Fourier series representation 
\begin{equation}\label{fourierf0}
f(\theta,I) = \sum_{\nu\in\ZZZ^\ZZZ_f} e^{\ii \nu\cdot \theta} {f}_\nu(I),\qquad {f}_{-\nu}=
\Bar{f_\nu},\qquad \|f\|_{s,\rho,\star}<+\infty,
\end{equation}
where
   \begin{equation}\label{cisiamo1}
      f_\nu(I) := \fint_{\TTT^\ZZZ}e^{-\ii\nu\cdot\f}f(\f,I) d\f :=\lim_{d\to+\infty}\frac{1}
      {(2\pi)^{2d+1}}\int_{\TTT^{2d+1}}e^{-\ii\nu\cdot\f}f(\f,I) d\f_{-d}\ldots d\f_d,
      \end{equation}
see for instance Lemma 4.4 of \cite{CGP}.

Let us now introduce the non-resonance condition.

\begin{defi}\label{br}$\emph{\textbf{(Bryuno condition).}}$
Given $\om\in\RRR^\ZZZ$, let us consider the non-increasing sequence 
$\beta^\star_\om=\{\beta^\star_\om(m)\}_{m\ge1}$ given by
\begin{equation}\label{beta}
\beta^\star_\om(m):= \inf_{\substack{\nu\in\ZZZ^\ZZZ_f\\
0<|\nu|_\star\le 2^m}} |\om\cdot\nu|,\qquad \om\cdot\nu:=\sum_{j\in\ZZZ}\om_j\nu_j.
\end{equation}
Set the $\star$-Bryuno function as
\begin{equation}\label{juno}
\BB^\star(\om):=\sum_{m\ge1}\frac{1}{2^m}\log\left(\frac{1}{\beta^\star_\om(m)}\right).
\end{equation}
Denote also
\begin{equation}\label{set}
\mathfrak{B}^\star:=\{\om\in\RRR^\ZZZ :\; \BB^\star(\om)<\io\}.
\end{equation}
We say that $\om$ satisfies the \emph{Bryuno Condition w.r.t.~the $\star$-norm} 
or, equivalently, that $\om$ is a $\star$-Bryuno sequence, if 
$\om\in\mathfrak{B}^\star$.
\end{defi}

\begin{rmk}\label{proofona}
\emph{
    One could replace the sequence $\{2^m\}_{m\in\NNN}$ with an arbitrary diverging
    increasing sequence $\{r_m\}_{m\ge0}$ on $[1,+\infty)$ such that $\{1/r_m\}_{m\ge0}$ 
    is summable, with no significant change in the following discussions; see 
   Appendix B of \cite{CGPap}.
    }
\end{rmk}

\begin{defi}\label{differenzialiliv}
Let $(\ttV,\|\cdot\|_\ttV)$ and $(\ttW,\|\cdot\|_\ttW)$ be sequence Banach spaces and
let $\calL(\ttW,\ttV)$ be the set of continuous linear operators from $\ttW$ to $\ttV$ which admit
a matrix representation as
\[
({L}w)_j := \sum_{k\in I_\ttW,}(L_{k}^j w_{k}),\qquad\qquad \forall \ j\in I_{\ttV}.
\]
We define
\begin{equation}\label{maj}
\MM(\ttW,\ttV):=\{L\in \calL(\ttW,\ttV) \;: \; \und{L} \in \calL(\ttW,\ttV)\},
\end{equation}
where $\und{L}$ is the Cauchy majorant defined component-wise as
\begin{equation}\label{maggiorante}
(\und{L}w)_j := \sum_{k\in I_\ttW,}(|L_{k}^j|w_{k}),\qquad\qquad \forall \ j\in I_{\ttV},
\end{equation}
with $I_{\ttV}, I_{\ttW}$ the indices sets of $\ttV,\ttW$ respectively.
Note that $\MM(\ttW,\ttV)$ is a Banach space endowed with the operator norm 
\begin{equation}\label{normaop}
\| L\|_{\MM(\ttW,\ttV)}:= \sup_{\|w\|_{\ttW}=1}\|\und{L}w\|_\ttV.
\end{equation}
As customary,
if $\ttW=\ttV$ we shorten $\MM(\ttV,\ttV)=\MM(\ttV)$. If $\ttV=\ell^{\gotq,\io}$ we shorten 
$\|{L}\|_{op}= \| L\|_{\MM(\ell^{\gotq,\io})}$, while if $\ttV=\ell^\io$ we shorten 
$\|{L}\|= \| L\|_{\MM(\ell^{\io})}$ .
\end{defi}

We are ready to state our main result, which extends KAM Theorem to the infinite dimension.

\begin{theorem}$\emph{\textbf{(KAM).}}$\label{KAMMONISSIMO}
Let $s,\rho_0>0$, $\e\in\RRR$ and consider a Hamiltonian $\calH \in \mathscr{H}^s_{\star,\rho_0}$ of the form
\begin{equation}\label{hamset}
\mathcal{H}(\theta,I) = h(I) + \e f(\theta,I),\qquad (\theta,I)\in\TTT^\ZZZ\times\mathscr{U}_{\rho_0}(\ell^{\mathfrak{q},\infty}(\RRR)).
\end{equation}    
Assume that $\del^2_Ih(I),(\del^2_Ih(I))^{-1}\in\MM(\ell^{\mathfrak{q},\infty}(\RRR))
\cap\MM(\ell^{\infty}(\RRR))$,
and there exists $C>0$ such that $\|(\del^2_Ih(I))^{-1}\|_{op}{, \|(\del^2_Ih(I))^{-1}\|}\leq C$, 
for all $I\in\mathscr{U}_{\rho_0}(\ell^{\mathfrak{q},\infty}(\RRR))$.
Then, for all $I_0\in\mathscr{U}_{\rho_0}(\ell^{\mathfrak{q},\infty}(\RRR))$ such that 
$\om(I_0):=\del_Ih(I_0)\in\mathfrak{B}^\star$, there exists 
$\e_0=\e_0(I_0)$ such that for all $|\e|<\e_0$, 
there exist $s_1\in(0,s)$, $\al\in \mathscr{H}^{s_1}_\star(\TTT^\ZZZ,\ell^{\io}(\RRR))$ and 
$A\in \mathscr{H}^{s_1}_\star(\TTT^\ZZZ, \ell^{\mathfrak{q,\infty}}(\RRR))$
such that the following holds.
 
\begin{enumerate}

\item 
One has $\|\al\|,\|A\|_{\mathfrak{q},\io}\to0$ as $\e\to0$.
 
\item  
The set $\TT_{I_0}:=\{(\theta(\f),I(\f))\,:\, \f\in\TTT^\ZZZ\}$ with
\begin{equation}\label{torinoo1}
    \theta(\f)=\f+\al(\f);\quad I(\f)=I_0+A(\f),
\end{equation}
is invariant for the dynamics.
  
\item
The dynamics on $\TT_{I_0}$ is given by $\f\mapsto\f+\om(I_0)t$.

\end{enumerate}

Moreover, 
{if $h$ is quadratic, namely there are $h_0\in\RRR$, $\om_0\in \ell^{\gotq,\io}(\RRR)$ and 
$\calQ,\calQ^{-1}\in \MM(\ell^{\mathfrak{q},\infty}(\RRR))
\cap\MM(\ell^{\infty}(\RRR))$ such that
\[
h(I) = h_0 + \om_0\cdot I + \frac{1}{2}\calQ I\cdot I,
\]
}
setting for any $\bar\e>0$
\[
\TT(\bar\e):=\{I_1\in \mathscr{U}_{\rho_0}(\ell^{\mathfrak{q},\infty}(\RRR))\;:\; \om_0 + \calQ I_1 
\in \mathfrak{B}^\star,\, \e_0(I_1)\le \bar\e\},
\]
one has
\begin{equation}\label{misurazza}
\lim_{\bar\e\to0}\,\,\mu_{\rho_0} \left(\mathscr{U}_{\rho_0}(\ell^{\mathfrak{q},\infty}(\RRR)) \setminus\TT(\bar\e)\right)=0.
\end{equation}

\end{theorem}

The set $\TT(\bar\e)$ is known in the literature as the
\emph{Kolmogorov} set; see for instance \cite{CFa} for a recent overview. We believe that with the techniques
developed in \cite{BePro}, a result as in \eqref{misurazza} could be obtained also for general $h(I)$
provided $\del_I h,(\del_I h)^{-1}\MM(\ell^{\mathfrak{q},\infty}(\RRR))\cap \MM(\ell^{\infty}(\RRR))$.

\section{Recursive Equations and Trees Expansion}\label{TREH}

\subsection{On the Recursive Dynamics}

In this section, we shall construct formal solutions to a family of infinite-dimensional 
Hamiltonian systems, which formally exhibit almost-periodic behaviour. This will set 
 the stage for the analysis of convergence and the rigorous construction of invariant
 tori in the next chapters.

We start by taking {$\rho=c\,\e^{1/3},\, c=c(\|h\|_{s,\rho_0,\star})$, so that}
for all $I\in \mathscr{U}_{\rho}(\ell^{\gotq,\io})$
one has
\[
h(I_0+I) =h(I_0)+  \om \cdot I + \frac{1}{2} \mathcal QI\cdot I + \e \mathscr R(I),
\]
{
where
$ \om = \om(I_0)$, 
$\mathcal Q = \del^2 h (I_0)\in \MM(\ell^{\mathfrak{q},\infty}(\RRR))\cap\MM(\ell^{\infty}(\RRR))$,
and $\e\mathscr R\in \matH^{s}_{\star,\rho}$ is a remainder such that $|\e\mathscr R(I)| \le \mathfrak{C}\|I\|_{\gotq,\io}^3$} for some
positive constant $\mathfrak{C}$.
Renaming $f+ \mathscr R \rightsquigarrow f $ we may write, up to dropping the constant $h(I_0)$,
\begin{equation}\label{Ham0}
   \mathcal{H}(\theta,I,\e) := \om\cdot I + 
   \frac{1}{2}\mathcal{Q}I\cdot I+\e f(\theta,I). 
\end{equation}

We use a ``counterterm approach'' {\it \`a la} Moser and
 consider the family $\{\mathcal{H}_\eta\}_\eta$ of infinite-dimensional 
Hamiltonians of the form

\begin{equation}\label{Ham}
   \mathcal{H}_\eta(\theta,I,\e) := (\om+ \eta)\cdot I+
   \frac{1}{2}\mathcal{Q}I\cdot I+\e f(\theta,I), 
\end{equation}
with $\eta\in\ell^{\mathfrak{q},\infty}(\RRR)$ (called \emph{counter-term}) such that 
$\|\eta\|_{\mathfrak{q},\infty}=\OOOO(\e)$. Later we shall prove that it is possible
to fix the average of $I(t)$ in such a way that we can take $\h=0$; see Corollary
\ref{laprova}.

The corresponding Hamilton equations are

\begin{equation}\label{sistema}
\left\{
\begin{aligned}
&\dot \theta= \om + \eta+ \mathcal{Q}I+\e\del_If(\theta,I) \\
&\dot I = -\e\del_\theta f(\theta,I).
\end{aligned}
\right.
\end{equation}


Our aim is to find a time almost-periodic solution to \eqref{sistema}, i.e.~given  any $T>0$, to find a $C^1$ map 
$[-T,T]\ni t\mapsto(\theta(t),I(t))\in\TTT^\ZZZ\times\ell^{\mathfrak{q},\infty}(\RRR)$, 
almost-periodic in $t$ with frequency $\om$.

To be precise we look for 
$u\in \mathscr{H}^s_\star(\TTT^\ZZZ,\ell^{{\io}}(\RRR)\times\ell^{\mathfrak{q},\infty}(\RRR))$ of the form
\begin{equation}\label{diffeo}
\begin{aligned}
u:&\TTT^\ZZZ \longrightarrow \TT \subseteq \TTT^\ZZZ\times\ell^{\mathfrak{q},\infty}(\RRR) \\
 & \f\longmapsto u(\f) = (\f+a(\f),\, \tilde{A}(\f))
\end{aligned}
\end{equation}
solving
\begin{equation}\label{eqvera}
\begin{aligned}
&(\om\cdot \del_\f)a = \eta+ \mathcal{Q}\tilde A+\e\del_If(\f+a,\,\tilde A), \\
& (\om\cdot \del_\f)\tilde A = -\e\del_\theta f(\f+a(\f),\,\tilde A),
\end{aligned}
\end{equation}
so that the function $t\mapsto (\om t+a(\om t),\,\tilde{A}(\om t))$ is a global solution to 
\eqref{sistema}.


\begin{rmk}\label{Gauge}
\emph{
    If $u\in \mathscr{H}^s_\star(\TTT^\ZZZ,\ell^\io(\RRR)\times\ell^{\mathfrak{q},\infty}(\RRR))$ solve \eqref{eqvera},
   and $\om$ has rationally independent components, then
      for all $\f_0\in\TTT^\ZZZ$, $u(\cdot+\f_0)$ solves
       \eqref{eqvera} respectively as well. This property is called ``translation
        covariance" and it will be used at length throughout this paper. We stress that this 
        is the crucial symmetry allowing KAM theorem to hold true already in finite dimension; see \cite{LGJV}.
        }
\end{rmk}



Set 
$$
A_0:=\bigl\langle \tilde{A}(\cdot)\bigr\rangle_\f:=\fint_{\TTT^\ZZZ} \tilde A(\f)d\f,\qquad A(\f):= \tilde{A}(\f)-A_0.
$$

We shall prove the following result.

\begin{theorem}\label{main}
Let $\om\in\mathfrak{B}^\star$ and $\mathcal{Q}\in \MM(\ell^{\mathfrak{q},\infty}(\RRR))
\cap\MM(\ell^{\infty}(\RRR))$. Then, for all 
$s,\,\rho>0$, all $f\in \mathscr{H}^{s}_{\star}(\TTT^\ZZZ\times\mathscr{U}_\rho
(\ell^{\mathfrak{q},\infty}(\RRR)),\,\RRR)$ and all $A_0\in\matU_{\rho/2}(\ell^{\gotq,\io}(\RRR))$, there exist $\eta=\eta(A_0)\in\ell^{{\gotq,\io}}(\RRR)$ 
and $\e^\star=\e^\star(s,\,\om,\,\|f\|_{s,\rho,\star}) >0$ small enough such that for all
$\e\in(-\e^\star,\e^\star)$ the Hamiltonian $\mathcal{H}_\eta$ in \eqref{Ham} admits 
an invariant torus with frequency $\om$, i.e.~there exists
$u_\e\in \mathscr{H}^{\frac{s}{4}}_\star(\TTT^\ZZZ,\ell^\io(\RRR)\times\ell^{\mathfrak{q},\infty}(\RRR))$ 
solutions of \eqref{eqvera} analytic w.r.t.~$\e$ and reducing to $u_0:\f\mapsto(\f,A_0)$ as $\e\to0$. 
Moreover, it is possible to fix $A_0$ such that $\eta(A_0)=0$,
so that $\mathcal{H}_0$ admits an invariant torus with frequency $\om$.
\end{theorem}

Fix $A_0\in \matU_{\rho/2}(\ell^{\gotq,\io}(\RRR))$.
We start by looking for $a_\e = \uno+a(\cdot)$ and $\tilde{A}_\e =A_0+{A}(\cdot)$, with $a(\cdot)=a(\cdot;A_0,\e)$
 and ${A}(\cdot)={A}(\cdot;A_0,\e)$ reducing to zero as $\e\to0$, and $A(\cdot)$ having zero average.
 Introduce the upper triangular linear operator

\begin{equation}\label{operatore}
    \mathcal{D}:= \left(\begin{matrix}
    \om\cdot\del_\f & -\mathcal{Q} \\ 0 & \om\cdot\del_\f
\end{matrix}\right),
\end{equation}
and set
\begin{equation}\label{effestorto}
\begin{aligned}
\mathscr{F}_a &:= \mathscr{F}_1(a,\,A_0,\,A;\h):= \eta+ \mathcal{Q}A_0+\e\del_I
f(\f+a(\f),\,A_0+A(\f)) \\
\mathscr{F}_A&:=\mathscr{F}_2(a,\,A_0,\,A;\h):=-\e\del_\theta 
f(\f+a(\f),\,A_0+A(\f)),
\end{aligned}
\end{equation}
so that solving \eqref{eqvera} is equivalent to solve

\begin{equation}
    \mathcal{D}v=\mathscr{F}(v), \qquad v \in\mathscr{K}^s_\star,
\end{equation}
where
\[
\mathscr{K}^s_\star:=
 \{(a,A)\in  \mathscr{H}^s_{\star}(\TTT^\ZZZ,\ell^{{\io}}(\RRR)\times\ell^{\mathfrak{q},\infty}(\RRR))\,:\, \av{A}_\f=0\}
\]
and
 $\mathscr{F}=(\mathscr{F}_a,\,\mathscr{F}_A)$.
For all $s>0$, decompose the space $\mathscr{K}^s_\star$ as 

\begin{equation}
    \mathscr{K}^s_\star=(\mathscr{K}^s_\star)_0 \oplus (\mathscr{K}^s_\star)_\perp,
\end{equation}
where 
$$
(\mathscr{K}^s_\star)_0:={\rm Ker}(\mathcal{D})=\{(a,\,{A})\in\mathscr{K}^s_\star\,:\, a\equiv\langle a(\cdot)\rangle_\f,\,  A=0\},
$$
and

$$
(\mathscr{K}^s_\star)_\perp:={\rm Rk}(\mathcal{D})=\{(a,\,A)\in\mathscr{K}^s_\star\,:\,\langle a(\cdot)\rangle_\f =0\}.
$$

We can then apply a Ljapunov-Schmidt reduction by setting
\[
\al_0 := \av{a(\cdot)}_\f,\qquad \al = a-\al_0
\]
so as to obtain the range and the kernel 
equations
\begin{subequations}\label{rango}
\begin{align}
&(\om\cdot \del_\f)\al -\mathcal{Q}A= \e\del_I f(\f+\al_0+\al,\,A_0+A) 
-\bigl\langle \e\del_I f(\cdot+\al_0+\al,\,A_0+A) \bigr\rangle_\f, \label{range1} \\
&(\om\cdot \del_\f)A = -\e\del_\theta f(\f+\al_0+\al,\,A_0+A)+
\bigl\langle \e\del_\theta f(\cdot+\al_0+\al,\,A_0+A) \bigr\rangle_\f, \label{range2}
\end{align}
\end{subequations}
and
\begin{subequations}\label{ker}
\begin{align}
& \eta+\mathcal{Q}A_0+\bigl\langle \e\del_I f(\cdot+\al_0+\al,\,A_0+A) \bigr\rangle_\f=0, \label{ker1} \\
& \bigl\langle \e\del_\theta f(\cdot+\al_0+\al,\,A_0+A) \bigr\rangle_\f=0. \label{ker2}
\end{align}
\end{subequations}


\begin{rmk}\label{ancoraGauge}
\emph{
    As in Remark \ref{Gauge}, if $(\al,A)\in (\mathscr{K}^s_\star)_\perp$ 
    solves \eqref{rango} and $\om$ has rationally 
    independent components, then $(\al(\cdot+\f_0),A(\cdot+\f_0))$ solves
     \eqref{rango} as well for all $\f_0\in\TTT^\ZZZ$.
     }
\end{rmk}


Let us introduce the action functional 
\begin{equation}\label{lag}
\begin{aligned}
\mathcal{L}[a,\tilde{A}](\f_0):= \fint_{\TTT^\ZZZ} \Big(&\tilde{A}_{\f_0}\cdot(\om\cdot\del_\f)a_{\f_0}-\eta\cdot \tilde{A}_{\f_0}\\
&- 
\frac{1}{2}\mathcal{Q}\tilde{A}_{\f_0}\cdot \tilde{A}_{\f_0}-\epsilon f(\f_0+\f+a_{\f_0},\tilde{A}_{\f_0})
 \Big)d\f,
 \end{aligned}
\end{equation}
where $a_{\f_0}=\al_0+\al(\f_0+\al_0+\f)$ and $\tilde{A}_{\f_0}=A_0+A(\f_0+\al_0+\f)$.
In view of Remark \ref{ancoraGauge}, we have the following result.


\begin{lemma}\label{metalemma}
Choose any $A_0\in \matU_{\rho/2}(\ell^{\gotq,\io}(\RRR))$.
Assume that there exists $s>0$ such that $(\al, A)\in (\mathscr{K}^s_\star)_\perp$ is a 
solution of \eqref{rango}. Assume that there is $(\hat{\al},\hat{A})$ such that
\begin{equation}\label{cova}
\al(\f,\al_0,A_0)=\hat\al(\f+\al_0,A_0),\qquad A(\f,\al_0,A_0)=\hat A(\f+\al_0,A_0),
\end{equation}
 and fix
\begin{equation}\label{mochasenso}
    \eta=\eta(\al_0,A_0)=-(\calQ A_0+\langle\e\del_If(\cdot+\al_0+
    \al(\cdot+\al_0,A_0),A_0+A(\cdot+\al_0,A_0))\rangle).
\end{equation}
Then, \eqref{ker2} is satisfied as well.
\end{lemma}



\begin{proof}
Differentiating the action functional \eqref{lag} w.r.t.~$\f_0$ and integrating by parts, 
one has
\begin{equation}\label{difff}\begin{aligned}
\del_{\f_0}\mathcal{L}[a,J](\f_0)&= \fint_{\TTT^\ZZZ}(\del_{\f_0}A) (\om\cdot\del_\f \al - 
\mathcal{Q}A - \e\del_If(\f+\f_0+\al_0+\al,\,A_0+A))\, d\f\\
&\quad -\fint_{\TTT^\ZZZ} (\del_{\f_0}\al)((\om\cdot\del_\f)A+\e\del_\theta f(\f+\f_0+\al_0+\al,\,A_0+A))\,d\f\\
&\quad - \big\langle\e\del_\theta f(\cdot+\f_0+\al_0+\al,\,A_0+A)\big\rangle_\f-
\fint_{\TTT^\ZZZ}(\del_{\f_0}(\om\cdot\del_\f)\al)A_0\,d\f\\
&\quad - \fint_{\TTT^\ZZZ}(\del_{\f_0}A)(\eta+\mathcal{Q}A_0)\,d\f,
\end{aligned}\end{equation}

Using \eqref{rango}, \eqref{mochasenso} and Remark 
\ref{ancoraGauge}, we then obtain
\begin{equation}\label{boom}\begin{aligned}
\del_{\f_0}\mathcal{L}[a,J](\f_0)&=- \bigl\langle \epsilon\del_\theta f \bigr\rangle_\f 
- \fint_{\TTT^\ZZZ}(\del_{\f_0}A) \bigl\langle \epsilon\del_I f\bigr\rangle_\f\,d\f-
\fint_{\TTT^\ZZZ} (\del_{\f_0}\al)\bigl\langle \epsilon\del_\theta f\bigr\rangle_\f\,d\f  \\
&\quad - \fint_{\TTT^\ZZZ}(\del_{\f_0}(\om\cdot\del_\f)\al)A_0\,d\f+
\fint_{\TTT^\ZZZ}(\del_{\f_0}A)\bigl\langle\e\del_If\bigr\rangle\,d\f\\
&=- \bigl\langle \epsilon\del_\theta f \bigr\rangle_\f,
\end{aligned}\end{equation}
where we denoted 
$$
\bigl\langle \epsilon\del_\theta f \bigr\rangle_\f:=\bigl\langle \epsilon\del_\theta 
f(\f_0+\cdot+\al_0+\al(\cdot+\f_0+\al_0,A_0),\,A_0+A(\cdot+\f_0+\al_0,A_0)) \bigr\rangle_\f,
$$
and
$$
\bigl\langle \epsilon\del_I f \bigr\rangle_\f:=\bigl\langle \epsilon\del_I
 f(\f_0+\cdot+\al_0+\al(\cdot+\f_0+\al_0,A_0),\,A_0+A(\cdot+\f_0+\al_0,A_0)) \bigr\rangle_\f.
$$

Note that in the last equality of \eqref{boom} we used  that the other terms are zero. 
Indeed, up to a change of variables, we have
$$
\begin{aligned}
&\fint_{\TTT^\ZZZ}(\del_{\f_0}\al(\f+\f_0+\al_0,A_0)) \bigl\langle \epsilon\del_\theta
f \bigr\rangle_\f\,d\f = \left(\del_{\f_0}\fint_{\TTT^\ZZZ} \al(\psi,A_0)\,d\psi\right)\bigl\langle \epsilon\del_\theta
f \bigr\rangle_\f= 0,
\end{aligned}
$$
and 
$$
\fint_{\TTT^\ZZZ}(\del_{\f_0}(\om\cdot\del_\f)\al(\f+\f_0+\al_0,A_0))A_0\,d\f = 
\left(\del_{\f_0}(\om\cdot\del_\f) \fint_{\TTT^\ZZZ}\al(\psi,A_0)\,d\psi\right)A_0=0,
$$
since $\al$ has zero average.
On the other hand by \eqref{cova} we have

\[
\begin{aligned}
\del_{\f_0}\mathcal{L}[a,\tilde{A}](\f_0)
    &=\del_{\f_0}\fint_{\TTT^\ZZZ}\left(\tilde{A}\cdot(\om\cdot\del\f)a-\eta\cdot \tilde{A}- 
    \frac{1}{2}\mathcal{Q}\tilde{A}\cdot \tilde{A}-\epsilon f(\f_0+\f+a,\tilde{A})
 \right)d\f \\
 &=\del_{\f_0}\fint_{\TTT^\ZZZ} \left(\tilde{A}\cdot(\om\cdot\del_\theta)a-\eta\cdot \tilde{A}-
  \frac{1}{2}\mathcal{Q}\tilde{A}\cdot \tilde{A}-\epsilon f(\theta+a,\tilde{A})\right)d\theta=0,
\end{aligned}
\]
so the assertion follows.
\end{proof}



\begin{rmk}
\emph{
    From the proof of Lemma \ref{metalemma} we deduce also that $\eta$ do not
    depend on $\al_0$ so we shall write $\eta=\eta(A_0)$.}
\end{rmk}



\begin{coro}\label{laprova}
   { Fix $\e<\tilde{\e}:=\min\{(CL_f)^{-1},(2C\|f\|_{s,\rho,\star}/c)^{-3/2}\}$, where $L_f$ is the Lipschitz constant of $\del_If$ and $C>0$ is such that $\|\calQ^{-1}\|_{op}\leq C$}. Moreover, assume that there exists $s>0$ such that $(\al, A)\in (\mathscr{K}^s_\star)_\perp$ 
    is a solution of \eqref{rango} satisfying \eqref{cova},
    and fix $\eta(A_0)$ as in \eqref{mochasenso}. Then there exists $A_0 \in \matU_{\rho/2}(\ell^{\gotq,\io}(\RRR))$
    such that $\eta(A_0)=0$.
\end{coro}



\begin{proof}
{
We claim that the following non-linear functional
$$
\Phi:u\in\matU_{\rho/2}(\ell^{\mathfrak{q},\infty}(\RRR))\longmapsto \Phi(u):=-\mathcal{Q}
^{-1}\langle\e\del_If(\cdot+a(\cdot,u),u+A(\cdot,u))\rangle_\f
$$
takes values in $\matU_{\rho/2}(\ell^{\mathfrak{q},\infty}(\RRR))$. Indeed the smallness hypothesis on $\e$
ensures that
$$
\|\Phi(u)\|_{\gotq,\io}\leq \e C\|f\|_{s,\rho,\star} < \frac{\rho}{2} 
$$
Now, if $u,\,w\in\matU_{\rho/2}(\ell^{\mathfrak{q},\infty}(\RRR))$}, one has that

$$
\begin{aligned}
\|\Phi(u)-\Phi(w)\|_{\mathfrak{q},\infty}\leq &\e\|\mathcal{Q}^{-1}\|_{op}
\|\langle\del_If(\cdot+a(\cdot,u),\,u+A(\cdot,u))\\
&-\del_If(\cdot+a(\cdot,w),\,w+A(\cdot,w))\rangle_\f\|_{\mathfrak{q},\infty}
\end{aligned}
$$
and, since $f$ and its derivatives satisfy the Cauchy estimates \eqref{cauchy2}, \eqref{cauchy3}, 
it follows that $\del_If$ is Lipschitz. Let us denote with $L_f$ the Lipschitz's constant. Then, it holds that
$$
\|\langle\del_If(\cdot+a(\cdot,u),\,u+A(\cdot,u))-\del_If(\cdot+a(\cdot,w),\,w+
A(\cdot,w))\rangle_\f\|_{\mathfrak{q},\infty}\leq L_f\|u-w\|_{\mathfrak{q},\infty},
$$
so that we obtain the bound
$$
\|\Phi(u)-\Phi(w)\|_{\mathfrak{q},\infty}\leq\e CL_f\|u-w\|_{\mathfrak{q},\infty}.
$$
{Thus} $\Phi$ is a contraction map and, by Banach fixed point theorem, 
there exists a unique point $A_0\in\matU_{\rho/2}(\ell^{\mathfrak{q},\infty}(\RRR))$ such that $\Phi(A_0)=A_0$.
\end{proof}


\begin{rmk}
    \emph{Corollary \ref{laprova} proves the last part of Theorem \ref{main} under the assumptions of Lemma 
    \ref{metalemma}.}
\end{rmk}

We now turn our 
attention to \eqref{rango}, recalling that we wish their solutions to
satisfy the hypotheses of Lemma \ref{metalemma}.
We start by considering a formal Lindstedt series expansions, i.e.~we write
\begin{equation}\label{q}
\al(\f)=\al(\f;\e) =\sum_{k\ge 1}\e^k \sum_{\nu\in\ZZZ^\ZZZ_f} e^{\ii \nu\cdot\f} \al^{(k)}_\nu,
\end{equation}
\begin{equation}\label{p}
    A(\f)=A(\f;\e) =\sum_{k\ge 1}\e^k \sum_{\nu\in\ZZZ^\ZZZ_f} e^{\ii \nu\cdot\f} A^{(k)}_\nu
\end{equation}
so that plugging \eqref{q}, \eqref{p} into \eqref{rango} we obtain
\begin{subequations}\label{ricorre1}
\begin{align}
&\ii(\om\cdot \nu) \al^{(k)}_\nu -\mathcal{Q}A^{(k)}_\nu = 
[\del_I f(\f+\al_0+\al(\f),\,A_0+ A(\f))]_\nu^{(k-1)},\quad \nu\ne 0 \label{rangebo} \\
&\ii(\om\cdot \nu) A^{(k)}_\nu = -[\del_\theta f(\f+\al_0+\al(\f),\,A_0+A(\f))]^{(k-1)}_\nu,
\quad \nu\ne 0. \label{rangeboo}
\end{align}
\end{subequations}

\begin{rmk}\label{elemedie}
\emph{
Inserting \eqref{q},\eqref{p} into \eqref{ker} we obtain also
\begin{subequations}\label{ricorre2}
\begin{align}
& \mathcal{Q}A^{(k)}_0+ [\del_I f(\f+\al_0+\al(\f),\,A_0+A(\f))]^{(k-1)}_0=0, \label{kerbo} \\
& [\del_\theta f(\f+\al_0+\al(\f),\,A_0+A(\f))]^{(k-1)}_0=0. \label{kerboo}
\end{align}
\end{subequations}
}
\end{rmk}

Then, if the sums in \eqref{q}, \eqref{p} are absolutely convergent and 
$\al^{(k)}_\nu$, $A^{(k)}_\nu$ satisfy \eqref{ricorre1}, for all 
$k\ge 1$ and $\nu\neq0$, it follows that $(\al(\f),\, A(\f))$ satisfy \eqref{rango} and hence, if the
hypotheses of Lemma \ref{metalemma} are met,
also \eqref{ker2} is satisfied, which in turn means that \eqref{kerboo} is satisfied as well for all $k\ge1$.

Setting
\begin{equation}\label{sommestar}
\sum^\star :=  \sum_{p,q\ge0} \sum_{\substack{\nu_0,\ldots, \nu_p,\nu'_1,\ldots+\nu'_q\in \ZZZ^\ZZZ_f \\
\nu_0+\ldots +\nu_p+\nu'_1+\ldots+\nu'_q=\nu}}
\sum_{\substack{k_1,\ldots,k_p,k'_1,\ldots,k'_q \ge 1 \\ k_1+\ldots + k_p+k'_1+\ldots+k'_q = k-1}}
\end{equation}
we may expand explicitly
\begin{equation}\label{espando1}
\begin{aligned}
    [\del_I f(\f+\!a(\f),\tilde{A}(\f))]^{(k-1)}_\nu
    \!&=\! \sum^\star
 \frac{(\ii \nu_0)^q }{p!q!}
\del_I^{p+1}f_{\nu_0}(\al_0,A_0)[A^{(k_1)}_{\nu_1},\ldots, A^{(k_p)}_{\nu_p},\al^{(k'_1)}_{\nu'_1},\ldots, \al^{(k'_q)}_{\nu'_q}],
\end{aligned}
\end{equation}
\begin{equation}\label{espando2}
\begin{aligned}
    [\del_\theta f(\f+\!a(\f),\tilde{A}(\f))]^{(k-1)}_\nu&\!= \!\sum^*
 \frac{(\ii \nu_0)^{q+1}}{p!q!}\del_I^{p} 
f_{\nu_0}(\al_0,A_0)[A^{(k_1)}_{\nu_1},\ldots, A^{(k_p)}_{\nu_p},\al^{(k'_1)}_{\nu'_1},\ldots, \al^{(k'_q)}_{\nu'_q}]\,.
\end{aligned}
\end{equation}

Note that the sums over $p,q$ in \eqref{sommestar} are actually finite as it follows 
from the constraint on $k_1,\ldots,k_p,k'_1,\ldots,k'_q$. Moreover, again 
by the constraint on $k_1,\ldots,k_p,k'_1,\ldots,k'_q$, \eqref{ricorre1} are recursive equation for
$\al^{(k)}$, $A^{(k)}$ in terms 
of $\al^{(< k)}:=\{\al^{(j)}\}_{j=1}^{k-1}$ and 
 $A^{(< k)}:=\{A^{(j)}\}_{j=1}^{k-1}$.


\begin{rmk}\label{tensore} 
\emph{
Note that $(i\nu_0)^q\del^{p+1}_If_{\nu_0}$ and $(i\nu_0)^{q+1}\del^{p}_If_{\nu_0}$ 
are $(p+q+1)$-tensors, and the symbol $(i\nu_0)^q\del^{p+1}_If_{\nu_0}$ in \eqref{espando1}, 
has to be interpreted as 
\[
    \begin{aligned}
   (\ii\nu)^q&\del^{p+1}_If_{\nu}[A^{(k_1)}_{\nu_1},\ldots,A^{(k_p)}_{\nu_p},\al^{(k'_1)}_{\nu'_1},
   \ldots, \al^{(k'_q)}_{\nu'_q}]\\
   &=\sum_{\substack{i_1,\ldots,i_q\in\ZZZ\\j_1,\ldots j_p \in\ZZZ}} (\ii \nu_0)_{i_1}
   \ldots  (\ii \nu_0)_{i_{q}} \del_I\frac{\del^p}{\del I_{j_1}\ldots\del I_{j_p}}f_{\nu_0}\\
   &\qquad\times(\al^{(k'_1)}_{\nu'_1})_{i_1}\cdot\ldots
   \cdot (\al^{(k'_q)}_{\nu'_q})_{i_q}(A^{(k_1)}_{\nu_1})_{j_1}\cdot\ldots\cdot (A^{(k_p)}_{\nu_p})_{j_p}
   \end{aligned}
    \] 
    while the symbol $(i\nu_0)^{q+1}\del^{p}_If_{\nu_0}$ in \eqref{espando2} has to be interpreted as 
    \[
    \begin{aligned}
(\ii\nu)^{q+1}&\del^{p}_If_{\nu}[A^{(k_1)}_{\nu_1},\ldots,A^{(k_p)}_{\nu_p},\al^{(k'_1)}_{\nu'_1},
\ldots, \al^{(k'_q)}_{\nu'_q}] \\
   &=\sum_{\substack{i_1,\ldots,i_q\in\ZZZ\\j_1,\ldots j_p \in\ZZZ}} 
   (\ii \nu_0)_{i_1}\ldots  (\ii \nu_0)_{i_{q}} (\ii\nu_0)\frac{\del^p}{\del I_{j_1}
   \ldots\del I_{j_p}}f_{\nu_0}\\&\qquad\times(\al^{(k'_1)}_{\nu'_1})_{i_1}
   \cdot\ldots\cdot (\al^{(k'_q)}_{\nu'_q})_{i_q}(A^{(k_1)}_{\nu_1})_{j_1}\cdot\ldots\cdot 
   (A^{(k_p)}_{\nu_p})_{j_p}.
   \end{aligned}
    \] 
}
\end{rmk}



\begin{rmk}\label{seilabelato}
\emph{
    For all $k\ge1$ and all $\nu\in\ZZZ^{\ZZZ}_f\setminus\{0\}$, thanks to the momentum
    conservation $\nu_0+\ldots +\nu_p+\nu'_1+\ldots+\nu'_q=\nu$, by induction on $k$ one deduces
\begin{equation}\label{induttisci}
\al^{(k)}_\nu(\al_0,A_0)=e^{\ii\nu\cdot\al_0}\al^{(k)}_\nu(A_0),
\qquad A^{(k)}_\nu(\al_0,A_0)=e^{\ii\nu\cdot\al_0}A^{(k)}_\nu(A_0),
\end{equation}
and hence, if the series in \eqref{q}, \eqref{p} are absolutely convergent, then \eqref{cova} holds.
}
\end{rmk}

In  order to prove the absolute convergence of the Lindstedt series \eqref{q} and 
\eqref{p}, we shall introduce a convenient graphical representation for the 
coefficients $\al^{(k)}_\nu(\al_0,A_0)$, $A^{(k)}_\nu(\al_0,A_0)$; this will allow us to obtain
 $\|\al^{(k)}_\nu(\al_0,A_0)\|\le C^k e^{-s|\nu|_\star/4}$ and  
$\|A^{(k)}_\nu(\al_0,A_0)\|_{\mathfrak{q},\infty}\le C^k e^{-s|\nu|_\star/4}$, which in turn 
is enough to conclude the proof of Theorem \ref{main}.
In order to simplify the notation, from now on we shall not write explicitly the dependence 
on $\al_0,A_0$ unless needed. 
\subsection{Tree Expansion} \label{alberi} 

%
%

A graph $G$ is an ordered pair $G = (V,L)$, where $V=V(G)$ is a non-empty set, whose elements 
are called \emph{vertices}, and $L=L(G)\subseteq V\times V$ is a set of unordered couples of 
elements of $V(G)$, whose elements are called \emph{lines}. 
A graph $G$ is \emph{finite}, if $|V(G)|,|L(G)|<\infty$. We can represent a (finite) graph 
$G$ as a set of points (the vertices) and lines connecting them.
A graph $G$ is said to be \emph{oriented} if its lines are ordered pairs: in such a case we say
that the line $\ell=(v,w)$ exits $v$ and enters $w$.
 Given $G$ a graph, a \emph{subgraph} $S$ is a pair 
$V(S)\subseteq V(G), L(S)\subseteq L(G)$ such that $L(S) \subseteq V(S)\times V(S)$ 
and if $G$ is oriented, then $S$ preserves the orientation. Given $G$, a \emph{path} from 
the vertex $v_1$ to the vertex $v_p$ is a set of the form $P(v_1,v_p)=\left\{(v_1,v_2),(v_2,v_3),
\ldots,(v_{p-1},v_p)\right\}\subseteq L(G)$. If $G$ is oriented, the path is possible only if it 
follows the orientation. We say that $v\preceq w$ if $P(v,w)\ne\emptyset$.
A \emph{cycle} is a path that starts from and ends to the same vertex. 

A \emph{tree} is a graph without cycles. Given a tree, we define the \emph{degree of a vertex} as 
the number of incident lines.
Given a tree $\vartheta$,
we can choose any vertex of degree 1 and then assign the orientation so that the lines go 
towards that vertex: we call \emph{root} $r=r(\vartheta)$
this special vertex and \emph{root line} the line $\gotl=\gotl(\vartheta)$
entering $r$.
Given an oriented tree $\vartheta$ with root $r$,  we define $N(\vartheta):= V(\vartheta)\setminus\left\{r\right\}$
the set of \emph{nodes}. We write $w=\pi(v)$ if there is 
$\ell=(v,\pi(v))\in L(\vartheta)$ and we may write also $\ell_v=(v,\pi(v))$. 
Note that every node $v$ of a tree $\vartheta$ has an exiting line, $\ell_v$. 
We say that $\ell_v\preceq \ell_w$, if $v\preceq w$ and that $v\preceq \ell_w$, if $v\preceq w$. 
Finally, given an oriented tree, a \emph{leaf} is a node with no lines entering it.

We want to associate with each tree $\vartheta$ a value 
$\Val(\vartheta)$ and write the coefficients $\al^{(k)}_\nu,\, A^{(k)}_\nu$ as sums over the tree values.
To this aim we start by associating labels to the nodes and lines of a tree as follows.

\begin{defi}\label{nodi}
    Let $\vartheta$ be a tree. We associate with each node $v\in N(\vartheta)$
    \begin{itemize}
    \item an order label $\delta_v\in\{0,1\}$;
    \item a mode $\nu_v\in\ZZZ^\ZZZ_f$, with the constraint $\nu_v=0$ if $\de_v=0$.
    \end{itemize}
    We also define the \emph{order of }$\vartheta$ as
    \begin{equation}\label{odrinetree}
    {\rm ord}(\vartheta):=\sum_{v\in N(\vartheta)}\delta_v.
\end{equation}
\end{defi}

\begin{defi}\label{linee}
{ Let $\vartheta$ be a tree. We associate with each line $\ell\in L(\vartheta)$
\begin{itemize}
\item a momentum $\nu_\ell\in\ZZZ^\ZZZ_f$ with the constraints
\begin{subequations}\label{constlinee}
\begin{align}
&\nu_\ell = \sum_{\substack{w\in N(\vartheta)\\w\prec \ell}}\nu_w,\label{conserva}\\
&\nu_\ell \ne 0,\qquad \mbox{ if }\ell\ne\gotl(\vartheta);\label{marmellata}
\end{align}
\end{subequations}
\item a type label $\z_\ell$ which assumes the symbolic values $\al,\,A$, 
and we shall say that $\ell$ is a line of type $\z_\ell$.
\end{itemize}
}
\end{defi}


\begin{rmk}
\emph{
    Given $v\in N(\vartheta)$, let $m_{v}$ be the number of lines entering it: since all 
    nodes have an exiting line, the number of incident lines of $v$ is $m_v+1$.
    }
\end{rmk}

Given $v\in N(\vartheta)$, set 
\begin{equation}\label{anchequi}
\begin{aligned}
\mathscr{P}_v&:=\{w\in N(\vartheta)\,\,s.t.\,\, \pi(w)=v\,\,and\,\,\z_{\ell_w}=A\},\\
\mathscr{Q}_v&:=\{w\in N(\vartheta)\,\,s.t.\,\, \pi(w)=v\,\,and\,\,\z_{\ell_w}=\al\},
\end{aligned}
\end{equation}
and define
\begin{equation}\label{quimiserve} 
p_v:=|\mathscr{P}_v|,\qquad q_v:=|\mathscr{Q}_v|, 
\end{equation}
so that $m_v=p_v+q_v$.

%

\begin{defi}\emph{\textbf{(Allowed trees).}}\label{etich}
We say that a tree $\vartheta$ is allowed if for any $v\in N(\vartheta)$ s.t. $\de_v=0$, one 
has $\z_{\ell_v}=\al$, $p_v=1$, $q_v=0$.
\end{defi}

\begin{defi}
        We define the set $\Theta^{(k)}_{\nu,\z}$ as the set of allowed trees $\vartheta$
        with ${\rm ord}(\vartheta)=k$ such that the root line $\gotl=\gotl(\vartheta)$ has momentum $\nu_{\gotl}=\nu$ and 
        type label $\z_{\gotl}=\z$.
\end{defi}

From now on we shall call simply ``tree'' an element of $\Theta^{(k)}_{\nu,\z}$ for some choice of the indices.

\begin{rmk}\label{momentononnullo}
{
\emph{
Given a tree $\vartheta$, if $\gotl(\vartheta)$ exits $v$ with $\de_v=0$, then $\nu_{\gotl(\vartheta)}\ne0$.
Otherwise the conservation law \eqref{conserva} would imply that line entering $v$ carries zero momentum
as well, but this is impossible due to \eqref{marmellata}.
}}
\end{rmk}

\begin{defi}\emph{\textbf{(Propagator).}}\label{propago} 
{
Given a tree $\vartheta$, 
we associate to each line $\ell\in L(\vartheta)$ a propagator
\[
g_\ell:= g_\ell(\om\cdot\nu_\ell) := 
\begin{cases}
\frac{1}{\ii(\om\cdot\nu_\ell)}\quad \nu_\ell\ne 0,&\\
1\qquad\quad \nu_{\ell} = 0.&
\end{cases}
\]
}
\end{defi}


Note that if $g_\ell=1$ then $\ell=\gotl(\vartheta)$.

\begin{defi}\emph{\textbf{(Node factor).}}\label{fattoro} Let $\vartheta$ be an allowed tree 
and $v\in N(\vartheta)$. We define
$$
D_v := \left\{\begin{aligned}
    &-\ii\nu_v,\qquad \ell_v\quad \mbox{ is of type }\, A\\
    &\del_I,\qquad\quad\,\,\, \ell_v\quad \mbox{ is of type } \al,\\
\end{aligned}\right.
$$
 and associate to the node $v$ a node factor

 $$
 F_v:=\left\{\begin{aligned}
    &\frac{1}{m_v!}D_v(\ii\nu_v)^{q_v}\del^{p_v}_If_{\nu_v},\qquad if\,\, \delta_v=1\\
    &\mathcal{Q},\qquad\qquad\qquad\qquad\quad\,\,\,\, if\,\, \delta_v=0,\\
\end{aligned}\right.
 $$
 where $m_v=p_v+q_v$.
\end{defi}

\begin{defi}\emph{\textbf{(Value of a tree).}}\label{valueeu}
   Given tree $\vartheta\in\Theta^{(k)}_{\nu,\z}$, we define the value $\Val(\vartheta)$ of $\vartheta$ as
    \begin{equation}\label{valore}
    \Val(\vartheta):=\left(\prod_{\ell\in L(\vartheta)}g_\ell\right) \left(\prod_{v\in N(\vartheta)}F_v\right).
  \end{equation}
\end{defi}

\begin{rmk}\label{simboletto}
\emph{
The symbol 
    $$
    \prod_{v\in N(\vartheta)}F_v
    $$
    appearing in Definition \ref{valueeu}, has to be interpreted recursively as 
    $$
    \prod_{v\in N(\vartheta)}F_v=F_{v_0}\left[\prod_{v\in N(\vartheta_1)}
    F_v,\ldots,\prod_{v\in N(\vartheta_{m_{v_0}})}F_v\right],
    $$
    where $v_0$ is the node the root line $\gotl(\vartheta)$ exits and 
    $\vartheta_1,\ldots,\vartheta_{m_{v_0}}$ are the subtrees whose root lines enter $v_0$.
The node factor \(F_v\) can be regarded, up to a permutation of its arguments, as the multilinear operator
\begin{equation}\label{multi}
\begin{aligned}
F_v:\;&
\underbrace{\ell^\infty(\RRR)\times\cdots\times
\ell^\infty(\RRR)}_{q_v\text{-times}}
\times
\underbrace{\ell^{\gotq,\infty}(\RRR)\times\cdots\times
\ell^{\gotq,\infty}(\RRR)}_{p_v\text{-times}}\longrightarrow
\ell^{\zeta_{\ell_v}}(\RRR),
\end{aligned}
\end{equation}
where
\[
\ell^{\zeta_{\ell_v}}(\RRR):=
\begin{cases}
\ell^{\gotq,\infty}(\RRR), & \zeta_{\ell_v}=A,\\
\ell^\infty(\RRR), & \zeta_{\ell_v}=\alpha.
\end{cases}
\]
More precisely, the \(q_v\) arguments belonging to \(\ell^\io(\RRR)\) correspond to the lines of type \(\al\) entering
$v$, whereas the \(p_v\) arguments 
belonging to \(\ell^{\gotq,\io}(\RRR)\) correspond to the lines of type \(A\) entering $v$. 
}
\end{rmk}

Given $v\in N(\vartheta)$, let us introduce the operator norm
\begin{equation}\label{opevatoriale}
\begin{aligned}
\|F_v\|_{\mathrm{op},v}
:={}&
\sup_{\substack{\|z_j\|=1\\
j=1,\ldots,q_v}}
\sup_{\substack{\|\xi_k\|_{{\gotq,\infty}}=1\\
k=1,\ldots,p_v}}
\big\|F_v[z_1,\ldots,z_{q_v},
\xi_1,\ldots,\xi_{p_v}]\big\|_{{\zeta_{\ell_v}}},
\end{aligned}
\end{equation}
where
\begin{equation}
\|\cdot\|_\z :=
\begin{cases}
\|\cdot\|, & \z=\al,  \\
\|\cdot\|_{\gotq,\io}, & \z=A.
\end{cases}
\end{equation}

We have the following result.

\begin{lemma}\label{alberelli} For all $k\ge1$, $\nu\in\ZZZ^\ZZZ_f\setminus\{0\}$ and $\z\in\{\al,A\}$ one has formally
\begin{equation}\label{lavita}
   \z^{(k)}_\nu = \sum_{\vartheta\in\Theta^{(k)}_{\nu,\z}}\Val(\vartheta).
  \end{equation}
For $\nu=0$ one has formally
\begin{equation}\label{lamorte}
\begin{aligned}
G_{0,\al}^{(k)}&:=[\del_I f(\f+\al_0+\al,A_0+A)]^{(k-1)}_0=\sum_{\vartheta\in\Theta^{(k)}_{0,\al}}
\Val(\vartheta), \\
G_{0,A}^{(k)}&:=-[\del_\theta f(\f+\al_0+\al,A_0+A)]^{(k-1)}_0=\sum_{\vartheta\in\Theta^{(k)}_{0,A}}
\Val(\vartheta).
\end{aligned}
\end{equation}
\end{lemma}
\begin{proof}
    The proof is by induction on $k$. For $k=1$ \eqref{lavita} and \eqref{lamorte} are clearly verified, so let us assume the
    thesis to hold for all 
    $k'\leq k$ and prove the case $k'=k+1$.
    
    
    Suppose first $\z_{\gotl(\vartheta)} = A$. Let $v_0$ be the node 
    which $\gotl(\vartheta)$ exits and note that it must be 
    $\delta_{v_0}=1$. Recalling \eqref{anchequi} and \eqref{quimiserve}, let 
    $\matP_{v_0}=\{\ell_1,\ldots,\ell_p\}$, $\matQ_{v_0}=\{\ell_{p+1},\ldots,\ell_{p+q}\}$ be 
    the lines entering in $v_0$.
    Let also $\vartheta_1,\ldots,\vartheta_p,\vartheta_{p+1},\ldots,\vartheta_{p+q}$ be the 
    subtrees of $\vartheta$ such that, for all $1\leq j\leq p+q$, the root line of $\vartheta_j$ is $\ell_j$;
    see Figure \ref{abebe}.

\begin{figure}[ht] 
\centering 
\ins{120pt}{-112pt}{$\ell_0$}
\ins{185pt}{-85pt}{$v_0$}
\ins{120pt}{-85pt}{$A$}
\ins{340pt}{-23pt}{$\vartheta_1$}
\ins{220pt}{-42pt}{$\ell_1,\,A$}
\ins{360pt}{-71pt}{$\vartheta_2$}
\ins{245pt}{-72pt}{$\ell_2,\,A$}
\ins{350pt}{-166pt}{$\vartheta_{p+q}$}
\ins{237pt}{-132pt}{$\ell_{p+q},\,\al$}
\includegraphics[width=4in]{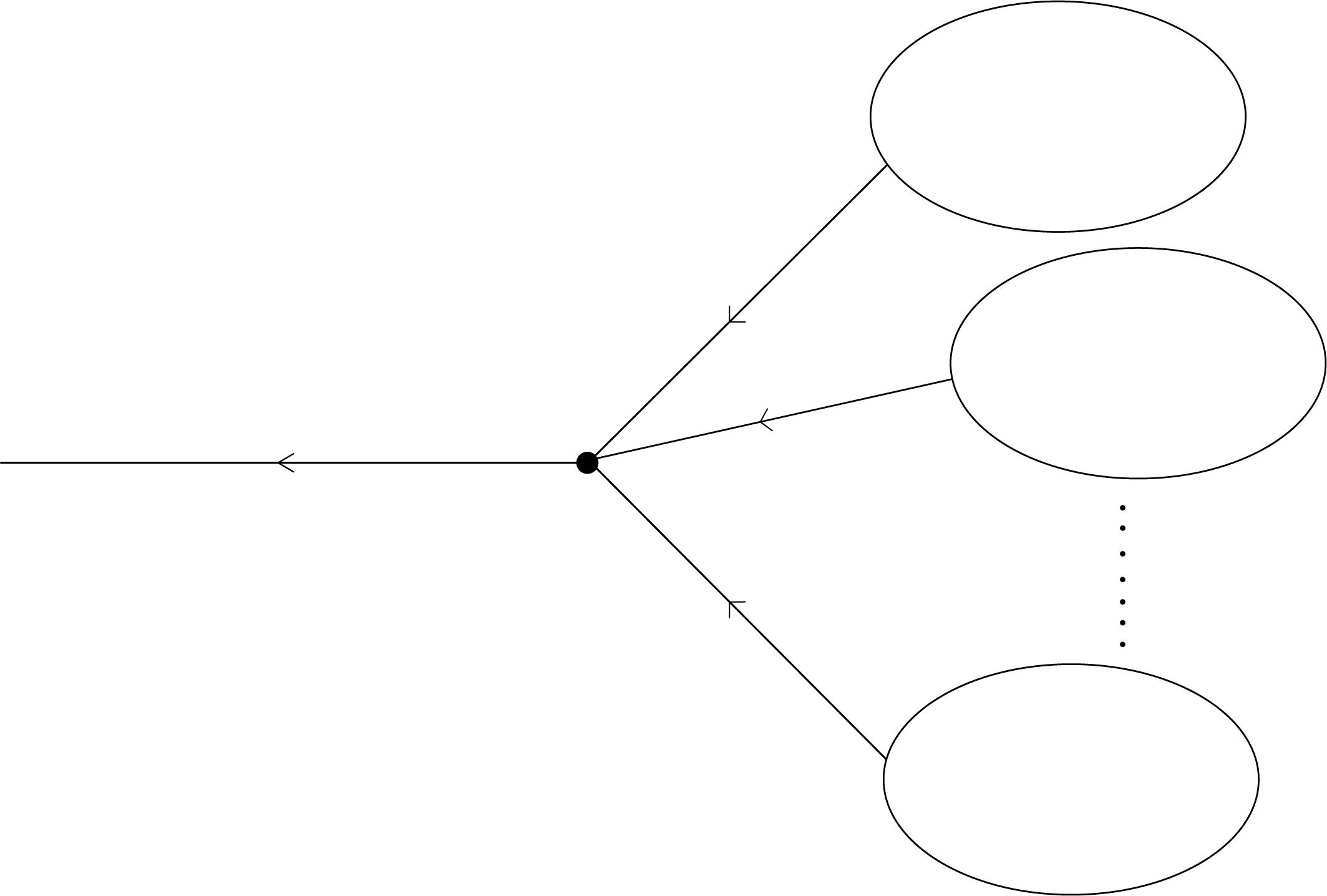} 
\vskip.0truecm 
\caption{Graphical representation of $\vartheta$ in Lemma \ref{alberelli}.} 
\label{abebe} 
\end{figure} 

The value of $\vartheta$ is given by
$$
\Val(\vartheta)=-{g_{\gotl(\vartheta)}}\frac{1}{m_{v_0}!}(\ii\nu_0)^{q+1}
\del^p_If_{\nu_0}[\Val(\vartheta_1),\ldots,\Val(\vartheta_{p+q})].
$$

Each of the $m_{v_0} $ lines entering $v_0$ can be labeled either $A$ or $\al$, with the 
constraint that $p$ are $A$ and $q$ are $\al$. Thus if we sum over all possible 
ways to assign $p$ type labels $A$ (and hence $q=m-p$ type labels $\al$)
the factor $1/m_{v_0}!$ is replaced by

$$
\begin{pmatrix}
m \cr p
\end{pmatrix}\frac{1}{m_{v_0}!}
 = \frac{1}{p!q!} ,
$$
so that, by the inductive hypothesis, one has
$$
\begin{aligned}
    \sum_{\vartheta\in\Theta^{(k+1)}_{\nu,A}}\Val(\vartheta)&=-{g_{\gotl(\vartheta)}}
    \sum^\star\frac{1}{p!q!}\\
&\quad\,\,\cdot(\ii\nu_0)^{q+1}\del^p_If_{\nu_0}[\al^{(k'_1)}_{\nu'_1},\ldots, 
\al^{(k'_q)}_{\nu'_q},A^{(k_1)}_{\nu_1},\ldots,A^{(k_p)}_{\nu_p}]=
\begin{cases}
A^{(k+1)}_{\nu},\quad\nu\ne0,&\\
G^{(k)}_{0,A},\quad \nu=0.&
\end{cases}
\end{aligned}
$$

Let us now consider the case $\z_{\gotl(\vartheta)}=\al$ and let 
$v_0\in N(\vartheta)$ be the node from which the root line exits.  

If $\delta_v=1$, as before the value of $\vartheta$ is given by
$$
\Val(\vartheta)={g_{\gotl(\vartheta)}}\frac{1}{m_{v_0}!}(\ii\nu_0)^{q}\del^{p+1}_I
f_{\nu_0}[\Val(\vartheta_1),\ldots,\Val(\vartheta_{p+q})],
$$
while if $\delta_{v_0}=0$ and $v$ is the unique node such that $\pi(v)=v_0$, since
by Remark \ref{momentononnullo} $\nu_{\gotl(\vartheta)}=\nu\ne0$,
the value of $\vartheta$ is given by
$$
\Val(\vartheta)=-\frac{1}{(\ii(\om\cdot\nu))}\mathcal{Q}\big[\frac{1}{(\ii(\om\cdot\nu))}\frac{1}{m_{v}!}(\ii\nu_0)^{q+1}
\del^p_If_{\nu_0}[\Val(\vartheta_1),\ldots,\Val(\vartheta_{p+q})]\big],
$$
so the result follows again by the inductive hypothesis.
\end{proof}

Lemma \ref{alberelli} is only formal since we still have to prove that the sums in \eqref{lavita}
are absolutely convergent. Later we shall prove (see Corollary \ref{dameungrr}) that this is in fact the case, with bounds
\begin{equation}\label{notazione}
\sum_{\vartheta\in\Theta^{(k)}_{\nu,\z}}\|\Val(\vartheta)\|_\z \le C(k)^k e^{-\frac{s}{2}|\nu|_\star},
\end{equation}
for some $C(k)\to +\io$ as $k\to+\io$. Clearly the bound above is not enough to prove the absolute convergence
of \eqref{p}, \eqref{q} so more work will be required. Ultimately we aim at proving a bound like 
\begin{equation}\label{hovinto}
    \sum_{\vartheta\in\Theta^{(k)}_{\nu,\z}}\|\Val(\vartheta)\|_\z \leq C^ke^{-\frac{s}{4}|\nu|_\star},
\end{equation}
for some $s, C$: indeed, if \eqref{hovinto} holds true, Theorem \ref{main} follows with $\e_0=C^{-1}$.

\subsection{Preliminary bounds}

In order to prove the bound \eqref{hovinto} we start with the following 
results whose proof can be found for instance in \cite{GBG}.

\begin{lemma}\label{formine}
    Let $S_k$ be the set of unlabeled trees with $k$ nodes. Then, 
    \begin{equation}\label{control}
         |S_k| \leq 4^k.
    \end{equation}
\end{lemma}
\begin{lemma}\label{sacchetto} Let
  $\vartheta\in\Theta^{(k)}_{\nu,\z}$, then
\begin{equation}\label{sighkee}
    \frak p(\vartheta):= \sum_{v\in N(\vartheta)}m_v \leq 2k-1.
\end{equation}  
\end{lemma}
\begin{lemma}\label{picasso}
    Given any $\vartheta\in\Theta^{(k)}_{\nu,\,\z}$ one has
    $|L(\vartheta)|\leq 2k$.
\end{lemma}

For any $\vartheta\in\Theta^{(k)}_{\nu,\z}$ set 
    $\mathfrak{S}(\vartheta):=\{v\in N(\vartheta) : \de_v=0\}$.
    
\begin{lemma}\label{frak}
    Given $\vartheta\in\Theta^{(k)}_{\nu,\z}$ one has $|\mathfrak S(\vartheta)|\leq k$.
\end{lemma}

\begin{proof}
    The proof is by induction on $k$. If $k=1$ one has $|\frak S|\leq 1$ by explicit verification.
   Let us assume the assertion to hold for any $k'\leq k$ and
     consider a tree $\vartheta\in\Theta^{(k+1)}_{\nu,\z}$. 
     Let $v$ be the node such that $\gotl(\vartheta)=\ell_{v}$. 
     
     If $\de_v=1$ then
     let $\vartheta_1,\ldots,\vartheta_{m}$, 
     be the subtrees of $\vartheta$ whose root lines enter $v$, so that by the inductive hypothesis
     \[
         |\mathfrak{S}(\vartheta)|=\sum_{j=1}^{m_v}|\mathfrak{S}(\vartheta_j)|\leq
          \sum_{j=1}^{m_v}{\rm ord}(\vartheta_j)=k.
     \]
     
     If $\de_v=0$, let $v_0$ be the node such that $\pi(v_0)=v$  and  let $\vartheta_1,\ldots,\vartheta_{m}$, 
     be the subtrees of $\vartheta$ whose root lines enter $v_0$. Again by the inductive hypothesis
     \[
         |\mathfrak{S}(\vartheta)|=1+\sum_{j=1}^{m_v}|\mathfrak{S}(\vartheta_j)|\leq
          1+\sum_{j=1}^{m_v}{\rm ord}(\vartheta_j)=1+k.
     \]
so the assertion follows.
\end{proof}
Finally we have the following results on the product of the node factors of a given tree, whose proof is 
an application of the Cauchy estimate \eqref{cauchy1} in Lemma \ref{miracolo1}
and Definition \ref{tensonu}.

Recall that $\calQ \in \MM(\ell^{\mathfrak{q},\infty}(\RRR))
\cap\MM(\ell^{\infty}(\RRR))$ so there is $M>0$ such that  $\|\calQ\|_{op}\leq M$.
For any $A_0\in \matU_{\rho/2}(\ell^{\gotq,\io})$, define
 \begin{equation}\label{raggiocau}
r(A_0):=
\sup\{r'<\rho\, :\, \mathscr{U}_{r',A_0}(\ell^{\mathfrak{q},\io}(\RRR))\subset\mathscr{U}_\rho(\ell^{\mathfrak{q},\io}
(\RRR))\}.
\end{equation}
\begin{lemma}\label{noprob}
  Let $M>0$ be such that $\|\calQ\|_{op}\leq M$.   Given any $\vartheta\in\Theta^{(k)}_{\nu,\z}$, $\z\in\{\al,A\}$, one has
    \begin{equation}\label{controllonodi}
        \left\|\prod_{v\in N(\vartheta)}F_v\right\|_\z\leq C_1^k\prod_{\substack{{v\in N(\vartheta)}\\
        {\de_v=1}}}e^{-\frac{s}{2}|\nu_v|_\star},
    \end{equation}
    {
    where $C_1:=32eMs^{-2} r(A_0)^{-1}\|f\|_{s,\rho,\star}\max\{1,c_1\}$ and $c_1$ is the constant appearing in Lemma \ref{caaarino}.
    }
\end{lemma}

\begin{proof}
    We start by writing   
    $$
    \left\|\prod_{v\in N(\vartheta)}F_v\right\|_\zeta\leq\prod_{v\in N(\vartheta)}\|F_v\|_{op,v}
    =\prod_{\substack{{v\in N(\vartheta)}\\{\de_v=0}}}\|F_v\|_{op,v}\prod_{\substack{{v\in N(\vartheta)}\\{\de_v=1}}}\|F_v\|_{op,v},
    $$
    where $\|\cdot\|_{op,v}$ is defined in \eqref{opevatoriale}.
    Note that if a node $v$ is such that $\de_v=0$, then $F_v=\calQ$ and we have $\|F_v\|_{op,v}\le M$.
    On the other hand, if $\de_v=1$, one has
    $$
    F_v=\frac{1}{m_v!}(-1)^{\de_{\z_{\ell_v},A}}(\ii\nu_v)^{q_v+\de_{\z_{\ell_v},A}}
    \del^{p_v+\de_{\z_{\ell_v},\al}}_If_{\nu_v}(A_0),
    $$
    where $\de_{\z_{\ell_v},\z}$ is the Kronecker's delta. 
    
By \eqref{boundino}, the fact that $p_v\leq k$, $q_v+1\leq2k$ and the decay of the derivatives of an analytic function combined with Remark \ref{vantaggio}, we may bound
    \begin{equation}\label{stimafattoridinodo}
    \begin{aligned}
    \prod_{\substack{v\in N(\vartheta) \\ \de_v=1,\, \z_{\ell_v}=A}}&\|F_v\|_{op,v}\leq \Big({2}e\|f\|_{s,\rho,\star}r^{-1}(A_0)\Big)^k\prod_{\substack{v\in N(\vartheta) \\ \de_v=1,\, \z_{\ell_v}=A}}
    \frac{p_v!}{m_v!}|\nu_v|_\star|\nu_v|_\star^{q_v}e^{-s|\nu_v|_\star}\\
    &=\Big({2}e\|f\|_{s,\rho,\star}r^{-1}(A_0)\Big)^k\prod_{\substack{v\in N(\vartheta) \\ \de_v=1,\,\z_{\ell_v}=A}}
    \frac{p_v!}{m_v!}|\nu_v|_\star|\nu_v|_\star^{q_v}e^{-\frac s4|\nu_v|_\star}e^{-\frac s4|\nu_v|_\star}e^{-\frac s2|\nu_v|_\star}\\
    &\leq \Big(\frac{32e}{s^2}\|f\|_{s,\rho,\star}r^{-1}(A_0)\Big)^k\prod_{\substack{v\in N(\vartheta) \\ \de_v=1,\,\z_{\ell_v}=A}}
    \frac{p_v!q_v!}{m_v!}e^{-\frac s2|\nu_v|_\star}\\
    &\leq\Big(\frac{32e}{s^2}\|f\|_{s,\rho,\star}r^{-1}(A_0)\Big)^k\prod_{\substack{v\in N(\vartheta) \\ \de_v=1,\,\z_{\ell_v}=A}}
    e^{-\frac s2|\nu_v|_\star}.
    \end{aligned}
    \end{equation}

Similarly, by using the same ingredients as before, bounding $\|\nu\|_1^{q_v}\leq |\nu|_{\star}^{q_v+1}$
    and using the fact that $\bvert\cdot\bvert_{op,\io}\leq \bvert\cdot\bvert_{op,\gotq,\io}$ and
    $\|d_I^{p+1}f_\nu(0)\|_{op,\gotq,\io}\leq c_1\bvert d_I^p\del_If_\nu(0)\bvert_{op,\mathfrak{q},\infty}$ (see Lemma \ref{caaarino}), one can repeat
    the same step as in \eqref{stimafattoridinodo} and obtain 
    \[
    \prod_{\substack{v\in N(\vartheta) \\ \de_v=1,\,\z_{\ell_v}=\alpha}}\|F_v\|_{op,v}\leq\Big(\frac{32c_1e}{s^2}\|f\|_{s,\rho,\star}r^{-1}(A_0)\Big)^k
    \prod_{\substack{v\in N(\vartheta) \\ \de_v=1,\,\z_{\ell_v}=\alpha}}
    e^{-\frac s2|\nu_v|_\star}.
    \]
    Thus the assertion follows.
\end{proof}



As a consequence of Lemma  \ref{noprob} we deduce that the only difficulty in proving \eqref{hovinto}
is due to the presence of the propagators, i.e.~the small divisors.

\section{Small divisors and well definiteness of the formal series}

As argued at the end of the previous section, the factors that give rise to difficulties in proving the
convergence of the Lindstedt series are the propagators, as it happens even in the finite-dimensional
case and with Diophantine frequencies; see \cite{CGP}-Section 7 for some examples.
Precisely we first identify the subgraphs that may cause `real damage', and then we prove that in fact they do not.

\subsection{Resonant Clusters}\label{RC}

Given any tree $\vartheta$,
it is convenient to 
associate with each line $\ell\in L(\vartheta)$ a further label in order to control the ``size” of the small 
divisor $|\om\cdot\nu_\ell|$. We then need to clarify what ``size" means, by specifying ``how small" 
a small divisor is.

Consider the non-increasing sequence $\beta^\star_\om$ in Definition \ref{br}. We want 
associate with a line $\ell$ a scale label $h_\ell$ if, approximately, $|\om\cdot\nu_\ell| \sim \beta^\star_\om(h_\ell)$; 
actually, since the sequence $\left\{\beta^\star_\om(m)\right\}_{m\ge0}$ is only non-increasing, 
for the scales to be uniquely defined we need to consider the decreasing subsequence
$\left\{\beta^\star_\om(m_h)\right\}_{h\ge0}$ defined as follows as follows.
Let us introduce the sequences $\left\{m_h,p_h\right\}_{h\ge0}$ with $m_0 = 0$ and, for all $h\ge0$, 
$m_{h+1} = m_h + p_h$, where $p_h:= \max\left\{q\in\ZZZ_+ : \beta^\star_\om(m_h+q)<\frac{1}
{2}\beta^\star_\om(m_h)\right\}$.

\begin{figure}[ht] 
\centering 
\ins{60pt}{-194pt}{$m_0$}
\ins{32pt}{-11pt}{$\be_\om^\star(m_0)$}
\ins{25pt}{-90pt}{$\frac{1}{2}\be_\om^\star(m_0)$}
\ins{25pt}{-135pt}{$\frac{1}{2}\be_\om^\star(m_1)$}
\ins{257pt}{-194pt}{$m_1$}
\ins{332pt}{-194pt}{$m_2$}
\includegraphics[width=4in]{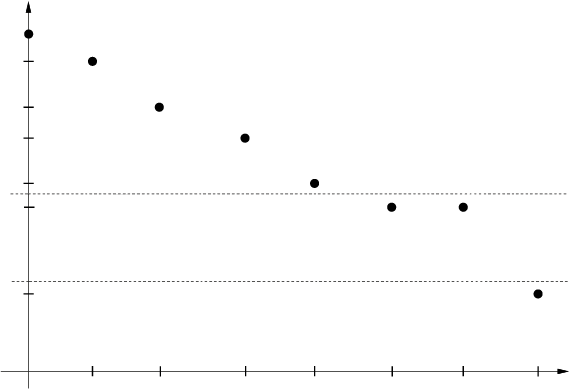} 
\vskip.4truecm 
\caption{Graphical representation of the sequence $\{\beta^\star_\om(m)\}_{m\ge0}$.} 
\label{successfull} 
\end{figure} 

\vskip.5truecm

Then, the subsequence $\left\{\beta^\star_\om(m_h)\right\}_{h\ge0}$ is decreasing:
the term $\beta^\star_\om(m_h)$ is the largest element of $\{\beta^\star_\om(m)\}_{m\ge0}$ 
smaller than $\frac{1}{2}\beta^\star_\om(m_{h-1})$, where we are using the convention $\beta^\star_\om(m_{-1})=+\infty$.

With each line $\ell\in L(\vartheta)$ we associate a scale label $h_\ell\in\ZZZ_+$ if $\nu_\ell\ne0$, 
and $h_{\ell}=-1$ if $\nu_{\ell}=0$. Note that $h_{\ell}=-1$ may happen only if $\ell=\gotl(\vartheta)$.
 Denote  $\Theta^{(k)}_{\nu,\z,h}$ the set of trees with order $k$, $\z_{\gotl(\vartheta)} = \z$,
$\nu_{\gotl(\vartheta)} = \nu $ and $h_\ell \le h$ for all $\ell\in L(\vartheta)$ and set also
\[
\Theta=\bigcup_{\substack{\z\in\{\al,A\}\\\nu\in\ZZZ^\ZZZ_f\\k\ge1\\h\ge-1}}\Theta^{(k)}_{\nu,\z,h}.
\]
The presence of the scale label allows us to change slightly the definition of the value of 
a tree. Precisely, for any $\vartheta\in\Theta^{(k)}_{\nu,\z,h}$, we define $\Val(\vartheta)$ as 
in \eqref{valore}, replacing the propagators with a modified version that depends on the scale labels, 
as detailed below.

Let $\chi : \RRR\to\RRR$ be a $C^\infty$ even function, non increasing for $x\ge0$ such that

\begin{equation}\label{stopartizionando}
   \chi(x)= \left\{
\begin{aligned}
    &1\qquad |x|\leq\frac{1}{2}\\
    &0\qquad |x|\ge1
\end{aligned}
    \right..
    \end{equation}

\begin{figure}[ht] 
\ins{85pt}{-15pt}{$\Psi_2(x)$}
\ins{385pt}{-160pt}{$x$}
\ins{35pt}{-35pt}{1}
\ins{170pt}{-15pt}{$\Psi_1(x)$}
\ins{325pt}{-15pt}{$\Psi_0(x)$}
\ins{50pt}{-160pt}{$\frac{\beta^\star_\om(m_2)}{16}$}
\ins{90pt}{-160pt}{$\frac{\beta^\star_\om(m_1)}{16}$}
\ins{180pt}{-160pt}{$\frac{\beta^\star_\om(0)}{16}$}
\ins{145pt}{-160pt}{$\frac{\beta^\star_\om(m_1)}{8}$}
\ins{308pt}{-160pt}{$\frac{\beta^\star_\om(0)}{8}$}
\centering 
\includegraphics[width=5in]{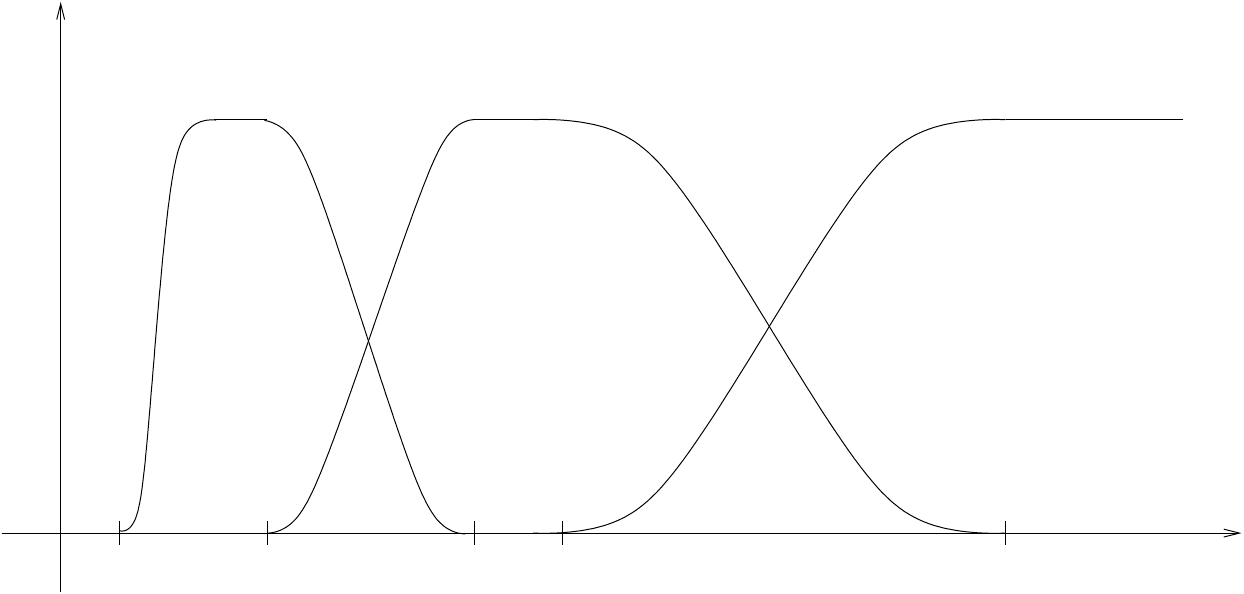} 
\vskip.2truecm 
\caption{Graph of some of $C^\infty$ functions $\Psi_h(x)$ partitioning the unity in
 $\RRR\setminus\left\{0\right\}$. The function $\chi_0(x)=\chi(8x/\beta^\star_\om(0))$ is 
 given by the sum of all functions $\Psi_h(x)$ for $h\ge1$.} 
\label{partizione} 
\end{figure}

Set $\chi_{-1}:=1$ and $\chi_h(x):=\chi(8x/\beta^\star_\om(m_h))$ for $h\ge0$. Finally, 
set  $\Psi_h(x) := \chi_{h-1}(x)-\chi_h(x)$, for $h\ge0$; see Figure \ref{partizione}

With then modify Definition \ref{propago} as follows.
\begin{defi}\emph{\textbf{(Scaled propagator).}}\label{scalopropago} 
{
Given $\vartheta\in \Theta^{(k)}_{\nu,\z,h}$ 
we associate with each line $\ell\in L(\vartheta)$ a \emph{small divisor} $x_\ell:=\om\cdot\nu_\ell$
and a \emph{propagator}
\begin{equation}\label{quellogiusto}
    g_{\ell}=g_{\ell}(x_\ell):= 
    \begin{cases}
    \frac{\Psi_{h_\ell}(x_\ell)}{ \ii x_\ell},\quad\nu_\ell\ne0,&\\
    1,\qquad\quad \nu_\ell=0.&
    \end{cases}
\end{equation}
}
\end{defi}

Note that again one can have $\nu_\ell=0$ only if $\ell=\gotl(\vartheta)$.

We then define $\Val(\vartheta)$ as in \eqref{valore} but with the scaled propagator \eqref{quellogiusto}.

\begin{rmk}\label{ranger}
\emph{
    Note that if $h_{\ell}\ge0$,
    \begin{equation}\label{nome}
    g_{\ell}\neq0\iff \frac{\beta^\star_\om(m_{h_\ell})}{16}
    <|\om\cdot\nu_\ell|\leq\frac{\beta^\star_\om(m_{h_\ell-1})}{8}.      
    \end{equation}
 This means that
given a tree $\vartheta$, one has $\Val(\vartheta)\ne 0$ for at most $2^k$ choices of the scale labels.
Thus the scale label $h_\ell$ tells us the size of the small divisors appearing in $\Val(\vartheta)$.
}
\end{rmk}

\begin{defi}\label{gammina}
For all $k\ge1$, $h\ge 0$ and $\z\in\{\al,A\}$ we set
\[
\Theta^{(k)}_{0,\z,\le h}:=
\bigcup_{h'=0}^h\Theta^{(k)}_{0,\z,h'}.
\]
\end{defi}

\begin{rmk}\label{zetanuacca}
\emph{
Reasoning as in Lemma \ref{alberelli}, for all $k\ge1$, $\nu\in\ZZZ^\ZZZ_f$ and $\z\in\{\al,A\}$, one has formally
$$
\z^{(k)}_\nu=
\sum_{\vartheta\in\Theta^{(k)}_{\nu,\z,\le\io}}\Val(\vartheta).
$$
}
\end{rmk}

Set also, again formally,
\[
G^{(k)}_{0,\z,h}:=\sum_{\vartheta\in\Theta^{(k)}_{0,\z,\le h}}\Val(\vartheta).
\]

It is convenient to introduce the following.

\begin{defi}$\textbf{\emph{(Support property).}}$
We say that a line $\ell$ with $\nu_{\ell}\ne0$ satisfies the \emph{support property}, if there exist $a,b\in\RRR$ with $a\ge2b\ge8$ such that
    \begin{equation}\label{suppporto}
        \frac{1}{a}\beta^\star_\om(m_{h_\ell})<|\om\cdot\nu_\ell|<\frac{1}{b}\beta^\star_\om(m_{h_\ell-1}).
    \end{equation}
\end{defi}

\begin{rmk}
\emph{
    If $\Val(\vartheta)\ne0$, Remark \ref{zetanuacca} implies that  \eqref{suppporto} holds with $a=16$ and $b=8$.
    }
\end{rmk}

\begin{defi}\label{maxminh}$\emph{\textbf{(Minimum scale).}}$
Given $\vartheta\in\Theta^{(k)}_{\nu,\z,h}$, for any $\ell\in L(\vartheta)$
we define the minimum scale $\underline{h}_\ell$ as
    
    $$
\underline{h}_\ell=\underline{h}(\nu_\ell):=min\{h\in\ZZZ_+\,:\,\Psi_h(|\om\cdot\nu_\ell|)\neq0\}.
    $$
\end{defi}

Now are now ready to introduce the structures may causing problems.

\begin{defi}\label{Cluster}$\emph{\textbf{(Cluster).}}$
   Given $\vartheta\in\Theta^{(k)}_{\nu,\z,h}$ a cluster $\SSS$ on scale $h$ is a maximal connected 
   subgraph  of $\vartheta$ such that the 
   scales of the lines in $L(\SSS)$ are all less than or equal to $ h$ and at least one of them is equal to $h$. 
\end{defi}

 The lines $\ell\in L(\SSS)$ are called \emph{internal lines} of $\SSS$, while the lines $\ell\in L(\vartheta)\setminus 
 L(\SSS)$  which connect a node $v\in N(\SSS)$ to a node $w\in N(\vartheta)\setminus N(\SSS)$ 
 are called \emph{external lines} of $\SSS$. We say that an external line of $\SSS$ \emph{enters} 
 $\SSS$ (i.e., it is an \emph{entering line} in $\SSS$) if the line is oriented towards the node 
 belonging to $N( \SSS)$ and that it \emph{exits} $\SSS$ (i.e. it is a \emph{line exiting} from $\SSS$) otherwise. 
By construction, a cluster has at most one exiting external line; more precisely, it has no exiting 
external lines if it contains the root line, and exactly one otherwise.    
By construction, the external lines of a cluster $\SSS$ on scale $h$ have scales strictly 
    larger than $h$.

\begin{defi}\label{SEC}$\emph{\textbf{(Resonant cluster).}}$
    Given a labeled tree $\vartheta$, we call Resonant Cluster (or, simply, RC) a cluster 
    $\SSS$ of $\vartheta$ such that either $N(\SSS)=\{v\}$ with $\de_v=0$, or
    
    \begin{enumerate}
    
    \item $\SSS$ has only one entering line $\ell'$ and one exiting line $\ell$, and one has $\nu_{\ell'}=\nu_{\ell}=:\nu_{\SSS}$;
    
\item ${h}_{\SSS} :=\max\{h_{\ell_{\SSS}}\, :\, \ell_{\SSS}\in L(\SSS)\}<\hat{h}_S-1$, where 
$\hat{h}_S:=\min\{{h}_{\ell},{h}_{\ell'}\}$;
    
    \item $K(\SSS):=\sum_{v\in N(\SSS)}|\nu_v|_\star \leq 2^{m_{\hat{h}}-1}$.

\end{enumerate}

The number ${h}_{\SSS}$ is called ``scale" of $\SSS$, and we may 
say that ``$\SSS$ has scale $h_{\SSS}$". We say that the RC such that $N(\SSS)=\{v\}$ with $\de_v=0$
has scale $h_S=-1$, and we call it the \emph{trivial} RC.
\end{defi}

Item 2. in Definition \ref{SEC} implies that, if we denote with $P_{\SSS}$ the path 
which joins $\ell'_{\SSS}$ to $\ell_{\SSS}$, then $ \nu_\ell\neq\nu_{\SSS}$ for all $\ell\in P_{\SSS}$. 

{
\begin{defi}\label{rline}
    Given a tree $\vartheta$, a line $\ell\in L(\vartheta)$ is \emph{resonant} if it simultaneously enters a RC $\SSS$ and exits a 
    RC $\SSS'$, and it is \emph{non-resonant} otherwise. 
    We denote with $L_{N\!R}(\vartheta)$ the set of non-resonant lines and set $L_R(\vartheta):= L(\vartheta)\setminus L_{N\!R}(\vartheta)$.
    We set also
    \[
    \xi_h(\vartheta):=|\{\ell\in L_{N\!R}(\vartheta)\,:\, {h}_\ell-1\ge h\} |.
    \]
\end{defi}
}

{
\begin{defi}\label{catena}\emph{\textbf{(Chain of resonant clusters).}}
Given a tree $\vartheta$, a \emph{chain of RCs} in $\vartheta$
is a set of RCs $\Xi=\{\SSS_1,\ldots,\SSS_p\}$ with $p\ge1$ such that, setting 
$\ell_j$ the line exiting $\SSS_j$ and $\ell'_j$ the line entering $\SSS_j$, one has 
$\ell'_{{j}}=\ell_{{{j+1}}}$, for $j=1,\ldots,p-1$ if $p\ge2$ and the lines $\ell_1,\ell'_p$ are non-resonant; 
  we say that $\Xi$ has \emph{lenght} $p$. The lines $\ell_1,\ell'_p$ are called the external lines of the chain, while the lines $\ell_2,\ldots,\ell_p$
  are called links of the chain.
\end{defi}
}

\begin{rmk}
\emph{
   The links of a chain are resonant.
   }
\end{rmk}

\subsection{Bounds}\label{stimeboh}

Set 
\begin{equation}\label{porcamadonna}
K(\vartheta):=\sum_{v\in N(\vartheta)}|\nu_v|_\star.
\end{equation}
The following result, known as {\it Bryuno's Lemma}, shows that the number of non-resonant 
lines can be controlled and therefore,
as we shall see, the non-resonant lines do not give problems.

\begin{lemma}\label{lemmadibryuno}$\emph{\textbf{(Bryuno's Lemma).}}$ 
Let $\vartheta$ be a tree of order $k$ such that any 
$\ell\in L(\vartheta)$ satisfies the support property \eqref{suppporto}.
Then there exists $C\ge0$ such that for any $h\ge0$ one has

\begin{equation}\label{viecce}
 \xi_h(\vartheta)\leq\max\left\{\frac{C}{2^{m_h-1}}K(\vartheta)-2,0\right\}.
 \end{equation} 
\end{lemma}
\begin{proof} 
We prove the result by induction on $k$.

For $k=1$, either $\vartheta$ has only one node $v$ such 
that $\de_v=1$ or it has two nodes, $v$ and $v'$, such that $\de_{v'}=0$ and $\de_v=1$: 
 in both cases one has $\xi_h(\vartheta)\le 2$,
and hence we have to prove that there exists $C\ge0$ such that 
    \begin{equation}\label{bloom}
        \frac{C}{2^{m_h-1}}K(\vartheta)\ge 4.
    \end{equation}
   Let $\ell \in L(\vartheta)$. If $h_\ell - 1 < h$ the result is trivial. Otherwise 
 $m_{h_\ell-1}\ge m_h$, from which we deduce 
    $$
|\om\cdot\nu_\ell|<\frac{\beta^\star_\om(m_{h_\ell-1})}{b}<\frac{2}{b}
\beta^\star_\om(m_{h_\ell}-1)<\beta^\star_\om(m_{h_\ell}-1)<\beta^\star_\om(m_{h}-1),
    $$
   and hence $|\nu_\ell|_\star>2^{m_{h}-1}$ (see \eqref{beta} 
    in Definition \ref{br}). On the other hand, one has 
    $$
K(\vartheta)=\sum_{v\in N(\vartheta)}|\nu_v|_\star=|\nu_\ell|_\star>2^{m_{h}-1},
    $$
  so that one has \eqref{bloom} provided $C\ge3$.

  Let us assume that \eqref{viecce} is true for all trees of order $k'\leq k$ and let $\vartheta$ 
  be a tree of order $k+1$. Let  $\ell_1,\ldots,\ell_p$ be the lines closest to the root line $\ell$ 
  with scale ${h}_j-1\ge h$, for all $1\leq j\leq p$ and $\vartheta_1,\ldots,\vartheta_p$ be 
  the subtrees of $\vartheta$ such that $\ell_j$ is the root line of $\vartheta_j$.
  
  Note that ${\rm ord}(\vartheta_j)\leq k$. 
Furthermore, calling $\SSS$ the subgraph between $\ell$ and $\ell_1,\ldots,\ell_p$, we note 
note that $\SSS$ is a cluster on scale $h_{\SSS}<h$. Moreover, by construction, one has
$$
K(\vartheta)= K(\SSS)+\sum_{j\leq p}K(\vartheta_j).
$$ 
 
    If ${h}_\ell-1<h$ using the inductive hypothesis one has
    $$
        \xi_h(\vartheta)=\sum_{j\leq p}\xi_h(\vartheta_j)\leq\sum_{j\leq p} 
        \max\left\{\frac{C}{2^{m_h-1}}K(\vartheta_j)-2,0\right\}\leq\max\left\{\frac{C}{2^{m_h-1}}K(\vartheta)-2,0\right\}.
$$

If ${h}_\ell-1\ge h$ we distinguish three cases.

If $p=0$ then $\xi_h(\vartheta)=1$ and, reasoning as before, 
one finds $|\nu_\ell|_\star>2^{m_h-1}$. Moreover, we have
$$
|\nu_\ell|_\star=\left|\sum_{v'\preceq\ell}\nu_{v'}\right|_\star = \left|\sum_{v'\in N(\vartheta)}
\nu_{v'}\right|_\star\leq \sum_{v'\in N(\vartheta)}|\nu_{v'}|_\star=K(\vartheta)
$$
and then \eqref{viecce} holds provided $C\ge 4$.

If $p\ge 2$, one has

$$
\begin{aligned}
    \xi_h(\vartheta)&= 1+ \sum_{j\leq p}\xi_h(\vartheta_j)\leq 1+\sum_{j\leq p} 
    \max\left\{\frac{C}{2^{m_h-1}}K(\vartheta_j)-2,0\right\}\\
    &\leq 1+\sum_{j\leq p}\left(\frac{C}{2^{m_h-1}}K(\vartheta_j)-2\right)\leq 1+\frac{C}{2^{m_h-1}}K(\vartheta)-2p\\
    &\leq\frac{C}{2^{m_h-1}}K(\vartheta)-2\leq\max\left\{\frac{C}{2^{m_h-1}}K(\vartheta)-2,0\right\},
\end{aligned}
$$
and then \eqref{viecce} is satisfied once more.

If $p=1$, set $\hat{h}:=\min\{{h}_{\ell},{h}_{\ell_1}\}$. We need to distinguish four sub-cases.

If $\nu_\ell\neq\nu_{\ell_1}$, one has

$$
\xi_h(\vartheta)= 1+\xi_h(\vartheta_1)\leq\frac{C}{2^{m_h-1}}K(\vartheta_1)-1
$$
and observing that $K(\vartheta_1)=K(\vartheta)-K(\SSS)$, we obtain

$$
 \xi_h(\vartheta)\leq\frac{C}{2^{m_h-1}}(K(\vartheta)-K(\SSS))-1=\frac{C}{2^{m_h-1}}
 K(\vartheta)-\frac{C}{2^{m_h-1}}K(\SSS)-1.
$$
On the other hand
$$
|\nu_\ell-\nu_{\ell_1}|_\star=\left|\sum_{v\in N(\SSSS)}\nu_v\right|_\star\leq
\sum_{v\in N(\SSS)}|\nu_v|_\star=K(\SSS)
$$
so that, recalling that by construction one has ${h}_\ell-1,{h}_{\ell'}-1>h$, 
then $|\nu_\ell-\nu_{\ell_1}|_\star$ is ``large''. Precisely, since
\begin{equation}\label{aspet}
\begin{aligned}
    |\om\cdot(\nu_\ell-\nu_{\ell_1})|&\leq|\om\cdot\nu_\ell|+|\om\cdot\nu_{\ell_1}|<
    \frac{1}{b}\beta^\star_\om(m_{h_\ell-1})+\frac{1}{b}\beta^\star_\om(m_{h_{\ell_1}-1})\\
    &<\frac{2}{b}\beta^\star_\om(m_{h_\ell}-1)+\frac{2}{b}\beta^\star_\om(m_{h_{\ell_1}}-1)\\
    &<\frac{2}{b}\beta^\star_\om(m_{h}-1)+\frac{2}{b}\beta^\star_\om(m_{h}-1)<\frac{4}{b}\beta^\star_\om(m_{h}-1)\\
    &\leq\beta^\star_\om(m_h-1),
\end{aligned}
\end{equation}
one has $|\nu_\ell-\nu_{\ell_1}|_\star>2^{m_h-1}$ 
and then \eqref{viecce} is satisfied once more for $C\ge4$.

If $\nu_\ell=\nu_{\ell_1}$ and $K(\SSS)>2^{m_{\hat{h}}-1}$, then
$$
\xi_h(\vartheta)=1+\xi_h(\vartheta_1)\leq\frac{C}{2^{m_h-1}}K(\vartheta_1)-1=
\frac{C}{2^{m_h-1}}K(\vartheta)-\frac{C}{2^{m_h-1}}2^{m_{\hat{h}}-1}-1.
$$
Note that $\hat{h}>\hat{h}-1\ge h$, so if we choose $C\ge4$ the condition \eqref{viecce} is still satisfied.

If $\nu_\ell=\nu_{\ell_1}$ and there exists a line $\ell'\in L(\SSS)$ such that
 ${h}_{\ell'}\ge\hat{h}-1$, as before we obtain 
\begin{equation}\label{yessa}
|\om\cdot\nu_{\ell'}|<\frac{1}{b}\beta^\star_\om(m_{h_\ell'-1})<\frac{2}
{b}\beta^\star_\om(m_{\hat{h}-1}-1)<\frac{4}{b}\beta^\star_\om(m_{\hat{h}}-2)\leq\beta^\star_\om(m_{\hat{h}}-2)
\end{equation}
and then, since $\hat{h}>h$, one has that $|\nu_{\ell'}|_\star>\frac{2^{m_h-1}}{2}$. On the other hand, one has that

$$
|\nu_{\ell'}|_\star=\left|\sum_{\substack{{v\preceq \ell'}\\{v\in N(\SSS)}}}\nu_v\right|
_\star\leq\sum_{\substack{{v\preceq \ell'}\\{v\in N(\SSS)}}}|\nu_v|_\star\leq\sum_{v\in N(\SSS)}|\nu_v|
_\star=K(\SSS)
$$
and then \eqref{viecce}\ holds again provided $C\ge4$.

Finally, let us assume that $\nu_\ell=\nu_{\ell_1}$, $K(\SSS)\leq2^{m_{\hat{h}}-1}$, 
$h_{\SSS}<\hat{h}-1$ and for all $\ell'\in P(\SSS)$ one has that $\nu_{\ell'}\neq\nu$. 
Then, by definition, $\SSS$ is a RC.

Let $\Xi:=\{\SSS_1,\ldots,\SSS_p\}$, $p\ge1$ be the chain such that $\SSS_1=\SSS$ and note that the line $\ell'_p$
entering $\SSS_p$ is non-resonant by Definition \ref{catena}. Let $\vartheta'$ be the subtree of $\vartheta$
 such that $\gotl_{\vartheta'}=\ell'_p$. Then we reason as before for the subtree $\vartheta'$, using
 that the only scenario in which we have not proved the bound \eqref{viecce} for $\vartheta$
 cannot happen for $\vartheta'$ since $\ell'_p$ is non-resonant.
Thus the assertion follows by taking $C=4$.
\end{proof}


\begin{defi}\label{NRvalue}$\emph{\textbf{(Non-resonant value of a tree).}}$ 
Given $\vartheta\in\Theta^{(k)}_{\nu,\z}$, we define the ``\emph{non-resonant value of} 
$\vartheta$" as the sequence 

  \begin{equation}
        \Val_{\!N\!R}(\vartheta):=\left(\prod_{v\in N(\vartheta)}F_v\right)\left(\prod_{\ell\in L_{N\! R}(\vartheta)}g_{\ell}\right).
    \end{equation} 
\end{defi}

One important consequence of Lemma \ref{lemmadibryuno} is the following.

\begin{coro}\label{convergenzavaluenr}
Assume that
    there exist $B,D>0$ such that the propagator of each line of any tree satisfies
    
    \begin{equation}\label{impedimentoh}
    |g_{\ell}|\leq\frac{D}{(\beta^\star_\om(m_{h_\ell}))^B}.
    \end{equation}
    Then, there exist $\tilde C_1$ such that $\tilde C_1(s)\to\infty$ as $s\to 0$ and
    
    $$
\sum_{\vartheta\in\Theta^{(k)}_{\nu,\z,h}}\|
\Val_{\!N\!R}(\vartheta)\|_\z\leq \tilde 
C_1^ke^{-\frac{s}{2}|\nu|_\star}.
    $$
\end{coro}

\begin{proof} For any $h_0\in\ZZZ_+$, set $\NN(h_0):=
|\left\{\ell\in L_{N\!R}(\vartheta) : h_\ell\leq h_0\right\}|$ and note that $\NN(h_0)\leq |L(\vartheta)|\leq 2k$ 
(see Lemma \ref{picasso}). Then it holds that

    $$
    \begin{aligned}
    \prod_{\ell\in L_{N\!R}(\vartheta)}|g_{\ell}|&
    \leq\prod_{h\ge0}\left(\frac{D}{(\beta^\star_\om(m_h))^B}\right)^{\xi_h(\vartheta)} 
    =\prod_{h\ge0}\left(\frac{D^{\frac{1}{B}}}{\beta^\star_\om(m_h)}\right)^{B\xi_h(\vartheta)}\\
    &\leq\left(\frac{D^{\frac{1}{B}}}{\beta^\star_\om(m_{h_0})}\right)^{\NN(h_0)}\prod_{h>h_0}\left(\frac{D^{\frac{1}
    {B}}}{\beta^\star_\om(m_h)}\right)^{B\xi_h(\vartheta)}.
\end{aligned}
$$

Let $A(h_0):=D^{\frac{1}{B}}(\beta^\star_\om(m_{h_0}))^{-1}$ and note 
that $A(h_0)$ increases as $h_0$ increases. From Lemma \ref{lemmadibryuno}, we obtain

\begin{equation}\label{antico}
    \begin{aligned}
    \prod_{\ell\in L_{N\!R}(\vartheta)}|g_\ell|&\leq(A(h_0))^{2k}\prod_{h>h_0}\left(\frac{D^{\frac{1}{B}}}
    {\beta^\star_\om(m_h)}\right)^{\frac{4B}{2^{m_h-1}}K(\vartheta)}\\
    &=(A(h_0))^{2k}\exp{\left(\sum_{h\ge h_0}\frac{4B}{2^{m_h-1}}K(\vartheta)\log\left(\frac{D^{\frac{1}{B}}}
    {\beta^\star_\om(m_h)}\right)\right)}\\
    &=(A(h_0))^{2k}\exp{\left(\frac{4B}{D^{\frac{1}{B}}}K(\vartheta)\sum_{h\ge h_0}\frac{D^{\frac{1}{B}}}{2^{m_h-1}}
    \log\left(\frac{D^{\frac{1}{B}}}{\beta^\star_\om(m_h)}\right)\right)}.
\end{aligned}
\end{equation}

Since $\om\in\mathfrak{B}^\star$, one can choose $h_0=h_0(s)$ such that
\begin{equation}\label{bryunoo}
\kappa(h_0):=\frac{4B}{D^{\frac{1}{B}}}\sum_{h\ge h_0}\frac{D^{\frac{1}{B}}}{2^{m_h-1}}\log\left(\frac{D^{\frac{1}
{B}}}{\beta^\star_\om(m_h)}\right)<\frac{s}{8}  ,
\end{equation}
 so that
\begin{equation}\label{ggggg}
\prod_{\ell\in L_{N\!R}(\vartheta)}|g_{\ell}|\leq(A(h_0))^{2k}e^{\frac{s}{8}K(\vartheta)}.    
\end{equation}

Note that $h_0(s)\to+\infty$ as $s\to 0$, and hence $A(h_0(s))\to+\infty$ as $s\to 0$.
Using \eqref{ggggg} and the estimates \eqref{controllonodi},
one has

$$
\begin{aligned}
    \sum_{\vartheta\in\Theta^{(k)}_{\nu,\z,h}}\|\Val_{\!N\!R}(\vartheta)\|_\z
    &\leq \tilde C_1^k\sum_{\vartheta\in\Theta^{(k)}_{\nu,\z,h}}e^{\frac{s}{8}\sum_{v\in N(\vartheta)}|\nu_v|_\star}\prod_{v\in N(\vartheta)}e^{-\frac{s}{2}|\nu_v|_\star}
    \leq \tilde 
    C_1^ke^{-\frac{3}{8}s|\nu|_\star},
\end{aligned}
$$
where $\tilde C_1:= {\tilde C_1(A_0,s,h_0):=96 Mr(A_0)^{-1}\|f\|_{s,\rho,\star}s^{-2}A^2(h_0)}$,
thus the assertion follows.
\end{proof}

We are now ready to prove the bound in \eqref{notazione}, which makes the identities
of Lemma \ref{alberelli} rigorous.

\begin{coro}\label{dameungrr}
Assume that \eqref{impedimentoh} holds for some $B,D>0$. Then, 
one has
$$
\sum_{\vartheta\in\Theta^{(k)}_{\nu,\z,h}}\|\Val(\vartheta)\|_\z\leq \tilde C_1(k)^ke^{-\frac{s}{4}|\nu|_\star},
$$
where $\tilde C_1(k)\to+\infty$ as $k\to+\infty$. 
\end{coro}

\begin{proof}
Let $h_0=h_0(s/(16k))$ be such that $\kappa(h_0)<s/(16k)$, where $h_0$ and $\kappa(h_0)$ are the quantity
 defined in \eqref{bryunoo}. {Note that $h_0\to+\infty$ as $k\to+\infty$, hence one has $\tilde A(k):=A(h_0(s/16k))\to+\infty$ as $k\to+\infty$}. By writing
 
$$
\Val(\vartheta)=\Val_{\!N\!R}(\vartheta)\left(\prod_{\ell\in L_R(\vartheta)}g_\ell\right),
$$
we can reason as in the proof of Corollary \ref{convergenzavaluenr} and bound {(recall Lemma \ref{noprob})}
{
\[
\begin{aligned}
\|\Val(\vartheta)\|_\z&\leq \Big(\prod_{v\in N(\vartheta)}\|F_v\|_{op,\z}\Big)\Big(\prod_{\ell\in L_{\!N\!R}(\vartheta)}|g_\ell|\Big)
\Big(\prod_{\ell\in L_{\!R}(\vartheta)}|g_\ell|\Big)\\
&\leq (C_1^ke^{-\frac s2K(\vartheta)})((\tilde A(k))^{2k}e^{\frac{s}{8}K(\vartheta)})
\Big(\prod_{\ell\in L_{\!R}(\vartheta)}|g_\ell|\Big).
\end{aligned}
\]
}
Now, if a line $\ell$ is resonant, then there are at least two non-resonant line carrying the same
momentum as $\ell$ (the exiting and the entering line of the chain for which $\ell$ is a link),
and hence, if $h_\ell\ge h_0$, we can bound
$$
|g_\ell|\leq \max_{\substack{{\ell'\in L_{N\!R}(\vartheta)}\\ h_{\ell'}=h_\ell}}|g_{\ell'}|
\leq \prod_{h\ge h_0}
\prod_{\substack{{\ell\in L_{N\!R}(\vartheta)}\\{h_{\ell}=h}}}
\frac{D}{(\beta^\star_\om(m_h))^B}\leq e^{\kappa(h_0)K(\vartheta)}
$$
and conclude that
$$
\prod_{\substack{{\ell\in L_R(\vartheta)}}}|g_\ell|\leq e^{2k\kappa(h_0)K(\vartheta)},
$$
which implies
{
\[
\|\Val(\vartheta)\|_{\z}\leq (C_1^ke^{-\frac s2K(\vartheta)})((\tilde A(k))^{2k}e^{\frac{s}{8}K(\vartheta)}) 
e^{2k\kappa(h_0)K(\vartheta)}\leq \tilde C_1^k(k)e^{-\frac s4 K(\vartheta)},
\]
}
so the assertion follows.
\end{proof}

The results above essentially tell us that the resonant lines are the only possible source of problems. 

Let $\SSS$ be a subgraph of a tree $\vartheta$. Assume $\SSS$ to have one and only one entering line, 
say $\ell'$. Fixed $\ell\in L(\SSS)$, we denote with $\nu^{(0)}_\ell$ 
    the ``\emph{total momentum}" of $\SSS$ between $\ell$ and the line $\ell'$, i.e.
    
    \begin{equation}\label{zeretto}
    \nu_\ell^{(0)}:= \sum_{\substack{{v\preceq\ell}\\{v\in N(\SSS)}}}\nu_v.    
    \end{equation}

\begin{lemma}\label{minchia}
    Consider a labeled tree $\vartheta$ and assume, for all $\ell'\in L(\vartheta)$, the support property 
    \eqref{suppporto}.
    Let $\SSS$ be a RC and $\ell'_{\SSS},\, \ell_{\SSS}\in L(\vartheta)\setminus L(\SSS)$ 
    be the  entering and exiting lines of $\SSS$ respectively. Set $\nu:=\nu_{\ell'_{\SSS}}=\nu_{\ell_{\SSS}}$. Let 
    $P_{\SSS}$ be the path from $\ell'_{\SSS}$ to $\ell_{\SSS}$ and fix $\ell\in P_{\SSS}$.
    Then, it holds that $|\om\cdot\nu^{(0)}_\ell|>\frac{1}{2}|\om\cdot\nu|$.
\end{lemma}

\begin{proof}
Since $h_\ell$ and $h_{\ell'_{\SSS}}$ are integers and $h_\ell<h_{\ell'_{\SSS}}$ (see $ii)$ in Definition \ref{SEC}), 
one has $h_\ell\leq h_{\ell'_{\SSS}}-1$, and hence

    $$
\begin{aligned}
    |\om\cdot\nu^{(0)}_\ell|=|\om\cdot\nu_\ell-\om\cdot\nu|&\ge|\om\cdot\nu_\ell|-|\om\cdot\nu|>\frac{1}{b}
    \beta^\star_\om(m_{h_\ell})-\frac{1}{a}\beta^\star_\om(m_{h_{\ell'_{\SSS}}-1})\\
    &\ge\left(\frac{1}{b}-\frac{1}{a}\right)\beta^\star_\om(m_{h_\ell})\ge\frac{1}{2b}
    \beta^\star_\om(m_{h_\ell})>\frac{1}{2}|\om\cdot\nu|,
\end{aligned}
    $$
    so the assertion follows. 
\end{proof}

\subsection{Symmetries and cancellations}\label{tantaroba}

We now show that, when summing the contributions to 
$\al^{(k)}_\nu,\, A^{(k)}_\nu$, substantial cancellations arise causing the overall sum to satisfy the bound \eqref{hovinto}.
This Section is devoted to the description of the cancellation mechanism.

We start by introducing some notation. Let $\SSS$ be a subgraph of a tree $\vartheta$ with only one exiting 
and one entering lines $\ell_{\SSS}$, $\ell'_{\SSS}$ respectively, let $\vartheta_{\ell_{\SSS}}$ and $\vartheta_{\ell'_{\SSS}}$
be the subtrees of $\vartheta$ having $\ell_{\SSS}$, $\ell'_{\SSS}$ as root line respectively.
Then we have
\[
\Val(\vartheta_{\ell_{\SSS}}) = g_{\ell_{\SSS}} \Wal(\SSS)[\Val(\vartheta_{\ell'_{\SSS}})],
\]
which implicitly defines the linear operator
\[
\Wal(\SSS) : X_{\z_{\ell'_{\SSS}}} \to X_{\z_{\ell_{\SSS}}},\qquad \qquad
X_{\z}=
\begin{cases}
\ell^\io \quad \,\,\,\z =\al\\
\ell^{\gotq,\io}\quad \z = A
\end{cases}\!\!\!\!.
\]

\begin{rmk}\label{SECVal}
\emph{
    Given a RC $\SSS$ of a tree $\vartheta$, one has
    $$
    \Wal(\SSS):=\left(\prod_{v\in N(\SSS)}F_v\right)\left(\prod_{\ell\in L(\SSS)}g_{\ell}\right).
    $$
    }
\end{rmk}

\begin{rmk}\label{esistianchetu}
\emph{
    Let $\SSS$ be a RC and let $\ell'_{\SSS}$, $\ell_{\SSS}$ be the line entering and exiting $\SSS$ respectively.
    Let $\nu$ be the momentum of both such lines and let also $P_{\SSS}$ be the path 
    from $\ell'_{\SSS}$ to $\ell_{\SSS}$.
 Given any $\ell\in P_{\SSS}$ one has $\nu_\ell=\nu+\nu^{(0)}_\ell$ with $|\om\cdot\nu^{(0)}_\ell|>\frac{1}{2}|\om\cdot\nu|$
 by Lemma \ref{minchia}. Moreover, the propagator of $\ell$ is given by 
    \begin{equation}\label{caspiterina}
    g_{\ell}=\frac{\Psi_{h_\ell}(\om\cdot\nu_\ell)}{\ii(\om\cdot\nu_\ell)}=
    \frac{\Psi_{h_\ell}(\om\cdot\nu^{(0)}_\ell+\om\cdot\nu)}{\ii(\om\cdot\nu^{(0)}_\ell+\om\cdot\nu)}.  
    \end{equation}
    }
\end{rmk}

From Remark \ref{esistianchetu} we deduce that given a RC $\SSS$ we may introduce the function
$\Val(\SSS,\cdot):\RRR\to \mathcal{L}(X_{\z_{\ell'_{\SSS}}},X_{\z_{\ell_{\SSS}}})$
\begin{equation}\label{funzioneval}
\Val(\SSS,x):= \left(\prod_{v\in N(\SSS)}F_v\right)\left(\prod_{\ell\in L(\SSS)} 
 \frac{\Psi_{h_\ell}(\om\cdot\nu^{(0)}_\ell+x)}{\ii(\om\cdot\nu^{(0)}_\ell+x)}\right),
\end{equation}
and note that
\[
\Wal(\SSS)=\Val(\SSS,\om\cdot\nu_{\ell'_{\SSS}}).
\]



Recall the set $\Theta^{(k)}_{0,\z,\le h}$ in \eqref{gammina}.

\begin{defi}\emph{\textbf{(Set of dual RCs).}}
    We define $\mathscr{RC}^{(k)}_{\z,\z'}(h)$ as the set of all graphs $\SSS^*$ obtained by attaching a line
    $\ell'_{\SSS^*}$
    with type 
    label $\z_{\ell'_{\SSS^*}}=\z'$ and momentum $\nu_{\ell'_{\SSS^*}}=0$ to a node of a tree in
     $\Theta^{(k)}_{0,\z,\le h}$. 
    We shall denote with $\SSS^*$ an element of $\mathscr{RC}^{(k)}_{\z,\z'}(h)$. Such an $\SSS^*$ is called ``dual 
    RC". We denote with $\ell_{\SSS^*}$ the root line of $\SSS^*$. Given a dual RC $\SSS^*$ we set
    $L^*(\SSS^*):= L(\SSS^*)\setminus\{\ell_{\SSS^*},\ell'_{\SSS^*}\}$. 
\end{defi}

For any $\SSS^*\in\mathscr{RC}^{(k)}_{\z,\z'}(h)$, we denote $\calP_{\SSS^*}$ the path connecting
$\ell'_{\SSS^*}$ to $\ell_{\SSS^*}$; note that $\calP_{\SSS^*}=\emptyset$ if such lines are
 attached to the same node. For any $x\in\RRR$ we associate with any 
 $\ell\in L^*(\SSS^*)$ the propagator

\begin{equation}\label{mottecito}
    g_{\ell}(x):=\left\{\begin{aligned}
        &\frac{\Psi_h(\om\cdot\nu_{\ell}^{(0)})}{\ii(\om\cdot\nu_{\ell}^{(0)})} && \ell\not\in\calP_{\SSS},\\
        &\frac{\Psi_h(\om\cdot\nu_{\ell}^{(0)}+x)}{\ii(\om\cdot\nu_{\ell}^{(0)}+x)} && \ell\in\calP_{\SSS},
    \end{aligned}\right.
\end{equation}
and set 
\[
\Val(\SSS^*,x):= \left(\prod_{v\in N(\SSS^*)}F_v\right)\left(\prod_{\ell\in L^*(\SSS^*)} 
 g_{\ell}(x)\right).
\]


Let us introduce the matrix

\[
\mathcal{M}^{(k)}_{h,\z'\z''}(x) := \sum_{\SSS \in \mathscr{RC}^{(k)}_{\z',\z''}(h)} \Val(\SSS,x),
\]
and write, for all $\z',\z''\in\ZZZ_+$ and all $k\ge1$,

\begin{equation}\label{LEI}
    \mathcal{M}^{(k)}_{h}(x):=\left(\begin{matrix}
    \MM^{(k)}_{h,\,\al\al}(x) & \MM^{(k)}_{h,\,\al A}(x) \\
    \MM^{(k)}_{h,\,A\al}(x) & \MM^{(k)}_{h,\,AA}(x)
\end{matrix}\right),
\end{equation}
while for $k=0$ we set 

\begin{equation}\label{LEI2}
    \mathcal{M}^{(0)}_{h}(x):=\left(\begin{matrix}
    0 & \calQ \\
    0 & 0
\end{matrix}\right).
\end{equation}

Note that the matrix in \eqref{LEI2}, do not depend on the parameters $h,\,x$: we write them
simply to make the notation uniform in $k\ge0$.

\begin{defi}\label{risuona}
Given a tree $\vartheta\in\Theta^{(k)}_{\nu,\z}$, we define $\mathscr{R}_{\z',\z''}(\vartheta)$ 
as the set of all RCs $\SSS$ contained in $\vartheta$ such that the line $\ell'$ entering $\SSS$ is 
of type $\z''$ and the line $\ell$ exiting $\SSS$ is of type $\z'$.
\end{defi}

\begin{defi}
    Given a tree $\vartheta\in\Theta^{(k)}_{\nu,\z}$, we denote with $\TT(\vartheta)$ the set of all 
    the RCs contained in $\vartheta$, i.e.~$\TT(\vartheta):=\{\mathscr{R}_{\al,\al}(\vartheta), 
    \mathscr{R}_{\al,A}(\vartheta),\mathscr{R}_{A,\al}(\vartheta),\mathscr{R}_{A,A}(\vartheta)\}$.
\end{defi}

\begin{defi}\emph{\textbf{($\Xi$-Family of a tree).}}
    Given $\vartheta\in\Theta^{(k)}_{\nu,\z}$ containing a chain $\Xi$,
     let us consider the set $\mathcal{{F}}(\vartheta,\Xi)$ 
    whose elements are the non-equivalent trees $\vartheta'\in\Theta^{(k)}_{\nu,\z}$ obtained from 
    $\vartheta$ by replacing any RC $\SSS$ of the chain 
$\Xi$ with another RC $\SSS'$ such that $\z_{\ell_{\SSS}}=\z_{\ell_{\SSS'}}$, 
$\z_{\ell'_{\SSS}}=\z_{\ell'_{\SSS'}}$ and ${\rm ord}(\SSS)={\rm ord}(\SSS')$. 
    We call $\mathcal{{F}}(\vartheta,\Xi)$ the \emph{$\Xi$-Family} of the tree $\vartheta$.
\end{defi}
\begin{rmk}\label{tuttoilpunto}
\emph{
 Let us consider a tree $\vartheta$ which contains a 
    chain $\Xi=\{\SSS_1,\ldots,\SSS_p\}$ of RC of length $p$.
    Let $\ell_j$ be the line which connects $\SSS_{j-1}$ to $\SSS_{j}$, with $j=1,\ldots,p+1$. 
     Set $\z_j=\z_{\ell_j}$ and $h_j=h_{\ell_j}$ 
    and let $\nu_j=\nu_{\ell_j}$. 
Note that $x_j=x_{j+1}=:x$, for all $j=1,\ldots,p$. Then, we can 
write the value of $\vartheta$ as
$$
\Val(\vartheta)=A(\vartheta)\frac{\Psi_{h_1}(x)}{\ii x}\left[\Val(\SSS_1,x)\prod_{j=2}^p
\frac{\Psi_{h_j}(x)}{\ii x}\Val(\SSS_j,x)\right]\frac{\Psi_{h_{p+1}}(x)}{\ii x}B(\vartheta),
$$
where $A(\vartheta),\,B(\vartheta)$ are some factors. If we set
$h:=\min\{h_j : j\in\{1,\ldots,p\}\}-2$, $k_j:={\rm ord}(\SSS_j)$ and sum on all $\vartheta'$ 
in the $\Xi$-family of $\vartheta$, one has that
\begin{equation}\label{valoroso}
\sum_{\vartheta'\in\mathcal{F}(\vartheta,\Xi)}\Val(\vartheta')=A(\vartheta)
\frac{\Psi_{h_1}(x)}{\ii x}\left[\MM^{(k_1)}_{h}(x)\prod_{j=2}^p\frac{\Psi_{h_j}(x)}{\ii x}
\MM^{(k_j)}_{h}(x)\right]_{\z_1\z_{p+1}}\!\!\!\!\!\!\frac{\Psi_{h_{p+1}}(x)}{\ii x}B(\vartheta),    
\end{equation}
where the symbol $[\cdot]_{\z\z'}$ is the $(\z_1\z_{p+1})$-entry of the matrix in the square brackets,
and the product is ordered.
}
\end{rmk}

The product of the propagators in \eqref{valoroso} gives a factor 
proportional to $|x|^{-(p+1)}$. This may be a problem, even if all the RCs contributing 
to $\MM^{(k_i)}_{h}(x)$, for all $i=1,\ldots,p$, contain no RC, situation in which we may 
bound $\|\MM^{(k_i)}_h\|\leq C^{k_i}$, for a suitable $C>0$, reasoning as in the proof of Corollary
 \ref{convergenzavaluenr}. Indeed, in general, the factor $|x|^{-(p+1)}$ 
produces a non-summable bound and this is a 
problem for the convergence of the Lindstedt series.

Our aim is to exploit some cancellations in \eqref{LEI} due to the Hamiltonian 
nature of the equations, so that the term in the square brackets of \eqref{valoroso} balances the factor $|x|^{-(p+1)}$.

First of all consider the Taylor expansion of
$\MM^{(k)}_h(x)$ up to second order, namely
\begin{equation}\label{taytay}
\MM^{(k)}_h(x)=\MM^{(k)}_h(0)+\del\MM^{(k)}_h(0)x+\OOOO(|x|^2).
\end{equation}

%
%
Let us write explicitly
$$
\MM^{(k)}_h(0) := \left(\begin{matrix}
    \MM^{(k)}_{h,\,\al\al}(0) & \MM^{(k)}_{h,\,\al A}(0) \\
    \MM^{(k)}_{h,\,A\al}(0) & \MM^{(k)}_{h,\,AA}(0)
\end{matrix}\right);\qquad 
\del\MM^{(k)}_h(0):=\left(\begin{matrix}
    \del\MM^{(k)}_{h,\,\al\al}(0) & \del\MM^{(k)}_{h,\,\al A}(0) \\
    \del\MM^{(k)}_{h,\,A\al}(0) & \del\MM^{(k)}_{h,\,AA}(0)
\end{matrix}\right),
$$
where 
$$
\MM^{(k)}_{h,\z_1\z_2}(0):=\sum_{\SSS\in\mathscr{RC}^{(k)}_{\z_1,\z_2}(h)}
\Val(\SSS,0);\qquad \del\MM^{(k)}_{h,\z_1\z_2}(0):=
\sum_{\SSS\in\mathscr{RC}^{(k)}_{\z_1,\z_2}(h)}\left.\del_x\Val(\SSS,x)\right|_{x=0}.
$$

We have the following symmetry.

\begin{lemma}\label{simmetrietta}
For all $k\ge 1,\,h\ge0$ and all $\z\in\{\al,\,A\}$, it holds that 

$$
\MM^{(k)}_{h,\z\al}(0)=\del_{\al_0}G_{0,\z,h}^{(k)}.
$$
\end{lemma}

\begin{proof}
Let us consider a tree $\vartheta\in\Theta^{(k)}_{0,\z,h}$. Thanks to Remark \ref{seilabelato}, the node factors in Definition \ref{fattoro} are in fact of the form $F_v=e^{\ii\nu_v\cdot\al_0}F_v(A_0)$, and hence 
\begin{equation}\label{sivedee}
\begin{aligned}
\del_{\al_0}\Val(\vartheta)&=\left(\prod_{\ell\in L(\vartheta)}g_\ell\right)\sum_{v\in N(\vartheta)}
(\ii\nu_v)F_v\left(\prod_{\substack{{v'\in N(\vartheta)}\\{v'\ne v}}}F_{v'}\right).
\end{aligned}
\end{equation}
On the other hand, given $v\in N(\vartheta)$, if we attach an extra line of type $\alpha$ to it, then the node factor changes into
\[
F_v\quad \rightsquigarrow \quad \frac{(\ii\nu_v)}{m_v+1}F_v
\]
so that if we sum over all possible $m_v+1$ ways of attaching such an extra line, we obtain precisely the factor appearing in \eqref{sivedee}. Hence we may interpret the derivative $\del_{\al_0}$ as the sum over all possible ways of attaching an extra line of type $\alpha$ carrying a zero momentum (otherwise the propagator may change).
\end{proof}

\begin{lemma}
For all $k\ge1\,h\ge0$, one has $\MM^{(k)}_{h,AA}(0)=\del_{A_0}G^{(k)}_{0,A,h}$.
\end{lemma}

\begin{proof}
One reasons as in the proof of Lemma \ref{simmetrietta}.
\end{proof}
From Lemma \ref{simmetrietta} we immediatly deduce the following.

\begin{coro}\label{amen1}
    For all $k\ge1,\,h\ge0$, $\MM^{(k)}_{h,\,\al\al}(0)=0$.
\end{coro}

\begin{proof}
It suffices to rewrite \eqref{sivedee} as 

$$
\del_{\al_0}\Val(\vartheta)=\left(\prod_{\ell\in L(\vartheta)}g_\ell\right)\sum_{v\in N(\vartheta)}(\ii\nu_v)
\left(\prod_{\substack{{v'\in N(\vartheta)}}}F_{v'}\right)
$$
and use the conservation law \eqref{conserva}.
\end{proof}
The following cancellation is also consequence of Lemma \ref{simmetrietta} and it is somewhat reminiscent of the ideas in Lemma \ref{metalemma}.

\begin{coro}\label{amen2}
    For all $k\ge1,\,h\ge0$, $\MM^{(k)}_{h,\,A\al}(0)=0$.
\end{coro}

\begin{proof}
Set $\Lambda_h:=\{\nu\in\ZZZ^\ZZZ_f\,:\,\Psi_{h'}(\om\cdot\nu)\ne0, \text{ for some } h'\leq h\}$ 
and fix $k\in\NNN$. For all $\z\in\{\al,A\}$, define

    \begin{equation}\label{vadoapranzo}
\z^{(\leq k)}_{\leq h}(\f):=\sum_{\nu\in\Lambda_h}e^{\ii\nu\cdot\f}\z^{(\leq k)}_{\leq h,\nu};
\quad \z^{(\leq k)}_{\leq h,\nu}:=\sum_{j=1}^k\e^j\z^{(j)}_{\leq h,\nu};\quad \z^{(j)}_{\leq h,\nu}:=
\sum_{h'=0}^h\sum_{\vartheta\in\Theta^{(j)}_{\nu,\z,h'}}\Val(\vartheta).
    \end{equation}

Note that $\Val(\vartheta)=\Val(\vartheta;\al_0,A_0)$, and hence by Remark 
\ref{seilabelato}, one has $\z^{(\leq k)}_{\leq h}(\f)=\z^{(\leq k)}_{\leq h}(\f+\al_0,A_0)$, 
for all $\z\in\{\al,A\}$. Moreover, by Remark \ref{zetanuacca} and Corollary \ref{dameungrr}, 
$\z^{(\leq k)}_{\leq h,\nu}$ is well defined since one has

 $$
 \sum_{\vartheta\in\Theta^{(k)}_{\nu,\z,h}}\|\Val(\vartheta)\|_\z\leq 
 \sum_{\vartheta\in\bigcup_{h\ge0}\Theta^{(k)}_{\nu,\z,h}}\|\Val(\vartheta)\|_\z= 
 \sum_{\vartheta\in\Theta^{(k)}_{\nu,\z}}\|\Val(\vartheta)\|_\z\leq \tilde C_1(k)^ke^{-\frac{s}{2}|\nu|_\star}.
 $$
%
 
 Using an argument analogous to that in the proof of Lemma \ref{alberelli}, one finds that the 
 coefficient $A^{(j)}_{\leq h,\nu}$ satisfies the equation

 \begin{equation}\label{arreso1}
 \ii(\om\cdot\nu)A^{(j)}_{\leq h,\nu}=\sum_{h'=0}^h\Psi_{h'}(\om\cdot\nu)
 [-\del_\theta f(\f+\al_0+\al^{(\leq j-1)}_{\leq h}, A_0+A^{(\leq j-1)}_{\leq h})]^{(j-1)}_\nu,
 \end{equation}
 while $\al^{(j)}_{\leq h,\nu}$ satisfies

 \begin{equation}\label{arreso2}
  \ii(\om\cdot\nu)\al^{(j)}_{\leq h,\nu}=\sum_{h'=0}^h\Psi_{h'}(\om\cdot\nu)
  \left([\del_I f(\f+\al_0+\al^{(\leq j-1)}_{\leq h}, A_0+A^{(\leq j-1)}_{\leq h})]^{(j-1)}_\nu 
  +\mathcal{Q}A^{(j)}_{\leq h,\nu}\right).
 \end{equation}

Let us consider the function
 
 $$
 \begin{aligned}
f_{\leq h}&(\f+\al_0,A_0) := 
\langle f(\cdot+\al_0+\al^{(\leq k-1)}_{\leq h},A_0+A^{(\leq k-1)}_{\leq h})\rangle^{( k-1)}\\
&\quad+\sum_{\nu\in\Lambda_h}e^{\ii\nu\cdot\f}\!\sum_{h'=0}^h\Psi_{h'}(\om\cdot\nu) 
[f(\f+\al_0+\al^{(\leq k-1)}_{\leq h},A_0+A^{(\leq k-1)}_{\leq h})]^{(\leq k-1)}_\nu 
\end{aligned}
 $$
and with slight abuse of notation, set
\[
\begin{aligned}
\del_\theta f_{\leq h}&(\f+\al_0,A_0) := 
\langle \del_\theta f(\cdot+\al_0+\al^{(\leq k-1)}_{\leq h},A_0+A^{(\leq k-1)}_{\leq h})\rangle^{(k-1)}\\
&\quad+\sum_{\nu\in\Lambda_h}e^{\ii\nu\cdot\f}\!\sum_{h'=0}^h\Psi_{h'}(\om\cdot\nu) 
[\del_\theta f(\f+\al_0+\al^{(\leq k-1)}_{\leq h},A_0+A^{(\leq k-1)}_{\leq h})]^{(\leq k-1)}_\nu; \\
\del_I f_{\leq h}&(\f+\al_0,A_0) := 
\langle \del_I f(\cdot+\al_0+\al^{(\leq k-1)}_{\leq h},A_0+A^{(\leq k-1)}_{\leq h})\rangle^{(k-1)}\\
&\quad+\sum_{\nu\in\Lambda_h}e^{\ii\nu\cdot\f}\!\sum_{h'=0}^h\Psi_{h'}(\om\cdot\nu) 
[\del_I f(\f+\al_0+\al^{(\leq k-1)}_{\leq h},A_0+A^{(\leq k-1)}_{\leq h})]^{(\leq k-1)}_\nu .
\end{aligned}
\]
Finally, define the truncated action functional as

 $$
 \begin{aligned}
 \mathcal{L}[\al^{(\leq k)}_{\leq h},&A^{(\leq k)}_{\leq h}](\al_0):=
 \fint_{\TTT^\ZZZ}\left((A_0+A^{(\leq k)}_{\leq h})\cdot (\om\cdot\del_\f)\al^{(\leq k)}_{\leq h}\right.\\
 &\left.-\frac{1}{2}\mathcal{Q}(A_0+A^{(\leq k)}_{\leq h})\cdot(A_0+A^{(\leq k)}_{\leq h})-\e f_{\leq h}(\f+\al_0,A_0)\right)d\f.
 \end{aligned}
 $$
 By differentiating $\cal L$ w.r.t.~$\al_0$ and integrating by parts as in Lemma \ref{metalemma}, one has

  $$
 \begin{aligned}
\del_{\al_0}\mathcal{L}[\al^{(\leq k)}_{\leq h},&A^{(\leq k)}_{\leq h}](\al_0)=\fint_{\TTT^\ZZZ}\left(\del_{\al_0}
A^{(\leq k)}_{\leq h}\right)\left((\om\cdot\del_\f)\al^{(\leq k)}_{\leq h}-\mathcal{Q}A^{(\leq k)}_{\leq h}-\e\del_If_{\leq h}-\mathcal{Q}A_0\right)\\
&+(\del_{\al_0}\al^{(\leq k)}_{\leq h})\left(-(\om\cdot\del_\f)A^{(\leq k)}_{\leq h}-\e\del_{\theta}f_{\leq h}\right)
d\f-\langle \e\del_{\theta}f_{\leq h}\rangle,
 \end{aligned}
 $$
 and hence using \eqref{arreso1}, \eqref{arreso2}, we find 
 $$
 \begin{aligned}
& (\om\cdot\del_\f)\al^{(\leq k)}_{\leq h}-\mathcal{Q}A^{(\leq k)}_{\leq h}-\e\del_If_{\leq h}=-\langle\del_I f\rangle^{(k)};\\
&-(\om\cdot\del_\f)A^{(\leq k)}_{\leq h}-\e\del_{\theta}f_{\leq h}=-\langle \del_\theta f\rangle^{(k)}.
\end{aligned}
$$

Note also that $\langle \e\del_{\theta}f_{\leq h}\rangle = \langle \del_{\theta} f\rangle^{(k)}$, since the condition 
$\nu\in\Lambda_h$ implies $\nu\neq 0$. Then we find

$$
\begin{aligned}
\del_{\al_0}\mathcal{L}[\al^{(\leq k)}_{\leq h},A^{(\leq k)}_{\leq h}](\al_0)=&\fint_{\TTT^\ZZZ}\left(
\del_{\al_0}A^{(\leq k)}_{\leq h}\right)\left(-\langle\del_I f\rangle^{(k)}-\mathcal{Q}A_0\right)\\
&+(\del_{\al_0}\al^{(\leq k)}_{\leq h})\langle -\del_\theta f\rangle^{( k)} d\f-\langle \del_{\theta}f\rangle^{(k)}.
 \end{aligned}
$$

As in Lemma \ref{metalemma}, we can first perform a change of variables and conclude 
that $\del_{\al_0}\mathcal{L}=-\langle \del_{\theta}f\rangle^{(k)}$. Reasoning again as in Lemma 
\ref{metalemma}, we find $-\langle \del_{\theta}f\rangle^{(k)}=0$ and 
 the proof is concluded.
\end{proof}

\begin{defi}\label{quartarep}\emph{\textbf{(Conjugate of a dual resonant cluster).}}
  Let $\SSS^*\in\mathscr{RC}^{(k)}_{A\z}(h)$. Let $v,v'\in N(\SSS^*)$ be the nodes of order 
  $\de_v=\de_{v'}=1$ such that $\ell'_{\SSS^*}$ enters $v'$ and $\ell_{\SSS^*}$ exits $v$. We define the 
  \emph{conjugate of} $\SSS^*$ as the dual RC $\bar{\SSS}^*$ which can be obtained from
  $\SSS$ by following the prescription below.
  
  \begin{itemize}
    \item We detach $\ell_{\SSS^*}$ from $v$ and attach it to $v'$, while we detach $\ell'_{\SSS^*}$ from 
    $v'$ and attach it to $v$.
    \item If $\ell\in \mathcal{P}_{\SSS}$, then it reverses its orientation — 
    in such a way to be oriented towards $\ell_{\SSS^*}$ — and its type label into the other 
    possible type label in $\{\al, A\}\setminus\{\z_{\ell_*}\}$.
    \item If $\z=A$, both $\ell_{\SSS^*},\ell'_{\SSS^*}$ change their type label into $\al$.
\end{itemize}
\end{defi}

\begin{rmk}\label{ehhh}
\emph{
    Let us consider a dual RC $\SSS^*\in\mathscr{RC}^{(k)}_{A,\z}(h)$ and 
    let $\bar{\SSS}^*$ be its conjugate. By construction one has
    $$
    \prod_{v\in N(\SSS^*)}F_v=-\prod_{v\in N(\bar{\SSS}^*)}F_v.
    $$
}
\end{rmk}

\begin{lemma}\label{simm1}
    Let $\SSS^*\in\mathscr{RC}^{(k)}_{AA}(h)$, let $\bar{\SSS}^*$ be its conjugate and set
    $n:=\#\mathcal{P}_{\SSS}$. Then, one has
    $$
    \prod_{\ell\in L^*(\SSS^*)}g_{\ell}(0)=(-1)^{n}\prod_{\ell\in L^*(\bar{\SSS}^*)}g_{\ell}(0).
    $$
\end{lemma}

\begin{proof}
    Let $\ell_1,\ldots,\ell_n$ be the $n$ lines in $\mathcal{P}_{\SSS} $, let $v_j$ be the node $\ell_j$ exits
 and let $\SSS_j$ be the subgraph connected to the node $v_j$ 
    which does not contain any line on $\mathcal{P}_{\SSS}$.
Let  $\nu_j$ be the sum of 
    all the modes of the nodes contained in $\SSS_j$. Then we have
    $$
    \prod_{\ell\in L^*(\SSS^*)}g_{\ell}(0)=\prod_{j=1}^n\frac{\Psi_h\left(\left|\om\cdot\left(\sum_{h=j}^n 
    \nu_h\right)\right|\right)}{\ii\om\cdot\left(\sum_{h=j}^n \nu_h\right)}\left(\prod_{j=0}^n
    \prod_{\ell\in L(\SSS_j)}g_{\ell}(0)\right).
    $$
On the other hand    
    \begin{equation}\label{modellino}
           \prod_{\ell\in L^*(\bar{\SSS}^*)}g_{\ell}(0)=\prod_{j=1}^n\frac{\Psi_h\left(\left|\om\cdot
           \left(\sum_{h=0}^{j-1} \nu_h\right)\right|\right)}{\ii\om\cdot\left(\sum_{h=0}^{j-1}\nu_h\right)}
           \left(\prod_{j=0}^n\prod_{\ell\in L(\SSS_j)}g_{\ell}(0)\right). 
    \end{equation}
    
The conservation law \eqref{conserva} implies  
 $$
 0=\sum_{h=0}^n \nu_h=\sum_{h=0}^{j-1}\nu_h+\sum_{h=j}^n
\nu_j,
$$
then we can rewrite \eqref{modellino} as

 $$
 \begin{aligned}
         \prod_{\ell\in L(\SSS')}g_{\ell}(0)&=\prod_{j=1}^n\frac{\Psi_h\left(\left|\om\cdot\left(
         \sum_{h=j}^n \nu_h\right)\right|\right)}{\ii\om\cdot\left(-\sum_{h=j}^n \nu_h\right)}\left(\prod_{j=0}
         ^n\prod_{\ell\in L(\SSS_j)}g_{\ell}(0)\right)\\
         &=(-1)^n\prod_{j=1}^n\frac{\Psi_h\left(\left|\om\cdot\left(\sum_{h=j}^n \nu_h\right)\right|\right)}
         {\ii\om\cdot\left(\sum_{h=j}^n \nu_h\right)}\left(\prod_{j=0}^n\prod_{\ell\in L(\SSS_j)}g_{\ell}(0)\right)
 \end{aligned}
    $$
and the assertion follows.
\end{proof}

\begin{rmk}\label{culo}
\emph{
    Let $\SSS^*\in\mathscr{RC}^{(k)}_{\z_\ell\z_{\ell'}}(h)$. If  $\mathcal{P}_{\SSS^*}=\emptyset$, then the 
    propagators associated with $\ell\in L^*(\SSS^*)$ do not depend on $x$, according to 
    \eqref{mottecito}. This implies that $\Val(\SSS^*,x)$ is constant w.r.t.~$x$, and hence $\del_x\Val(\SSS^*,x)=0$.
    }
\end{rmk}

\begin{rmk}\label{propgastronzi}
\emph{
    Let $\SSS^*\in\mathscr{RC}^{(k)}_{A\al}(h)$ and let $\ell\in\calP(\SSS^*)$; note that the propagator of $\ell$ is given by \eqref{mottecito}.
    Call $\tilde\nu_\ell^{(0)}$ the momentum of the subgraph of $\SSS^*$ between $\ell_{\SSS^*}$ 
    and $\ell$ and let $\bar{\SSS}^*$ the be conjugate 
    to $\SSS^*$. In $\bar{\SSS}^*$, the propagator of $\ell$ is given by
    \begin{equation}\label{sisi}
    g_{\ell}(x)=\frac{\Psi_{h_{\ell}}(\om\cdot\nu_\ell)}{\ii(\om\cdot\nu_\ell)}=
    \frac{\Psi_{h_{\ell}}(\om\cdot\tilde\nu_{\ell}^{(0)}+x)}{\ii(\om\cdot\tilde\nu_{\ell}^{(0)}+x)}.      
    \end{equation} 
On the other hand the conservation law \eqref{conserva} implies $\tilde\nu^{(0)}_{\ell}+\nu_{\ell}^{(0)}=0$, 
    so that we can rewrite the propagator in \eqref{sisi} as 
\begin{equation}\label{leisiperdavvero}
    g_{\ell}(x)=\frac{\Psi_{h_{\ell}}(x-\om\cdot\nu_{\ell}^{(0)})}{\ii(x-\om\cdot\nu_{\ell}^{(0)})}.
\end{equation}
Thus if we differentiate the propagators in \eqref{mottecito} and \eqref{leisiperdavvero} 
w.r.t.~$x$ and compute at $x=0$, we obtain that the derivatives are equal.
}
\end{rmk}

\begin{lemma}\label{amen3}
    For all $k\ge1,\,h\ge0$, $\MM^{(k)}_{h,\,AA}(0)=-\MM^{(k)}_{h,\al\al}(0)$.
    \end{lemma}

\begin{proof}
Let $\SSS^*\in\mathscr{RC}^{(k)}_{AA}(h)$ and let $\bar{\SSS}^*\in\mathscr{RC}^{(k)}_{\al\al}(h)$ be its conjugate.
By construction, Remark \ref{ehhh} and Lemma \ref{simm1}, it holds that $\Val(\SSS^*,0)=
-\Val(\bar{\SSS}^*,0)$ and the assertion follows.
\end{proof}

\begin{lemma}\label{amen4}
    For all $k\ge1,\,h\ge0$, $\del\MM^{(k)}_{h,\,A\al}(0)=0$.
\end{lemma}

\begin{proof}
    Let us fix $k,\,h\ge0$ and consider a dual RC $\SSS^*\in\mathscr{RC}^{(k)}_{A\al}(h)$. By Remark \ref{culo} we can 
    confine ourselves to the case $\calP_{\SSS^*}\neq\emptyset$. Let $\bar{\SSS}^*$ be the conjugate of $\SSS^*$. By Remarks \ref{ehhh} and \ref{propgastronzi} it follows
 that $\del_x\Val(\SSS^*,0)=-\del_x\Val(\bar{\SSS}^*,0)$ and the assertion follows by arbitrariness of $\SSS^*$.
\end{proof}

\begin{lemma}\label{straimportante}
For all $p\ge0$, all $k_0,\ldots,k_{p+1}\ge0$ and all $h\ge0$, one has

    \begin{equation}\label{DIABLO}
        \MM^{(k_1)}_{h}(0)\left(\prod_{j=1}^p\del\MM^{(k_j)}_h(0)\right)\MM^{(k_{p+1})}_{h}(0)=0.
    \end{equation}
    where $0$ in the r.h.s.~is the null matrix.
\end{lemma}

\begin{figure}[ht] 
\centering 
\includegraphics[width=3.855in]{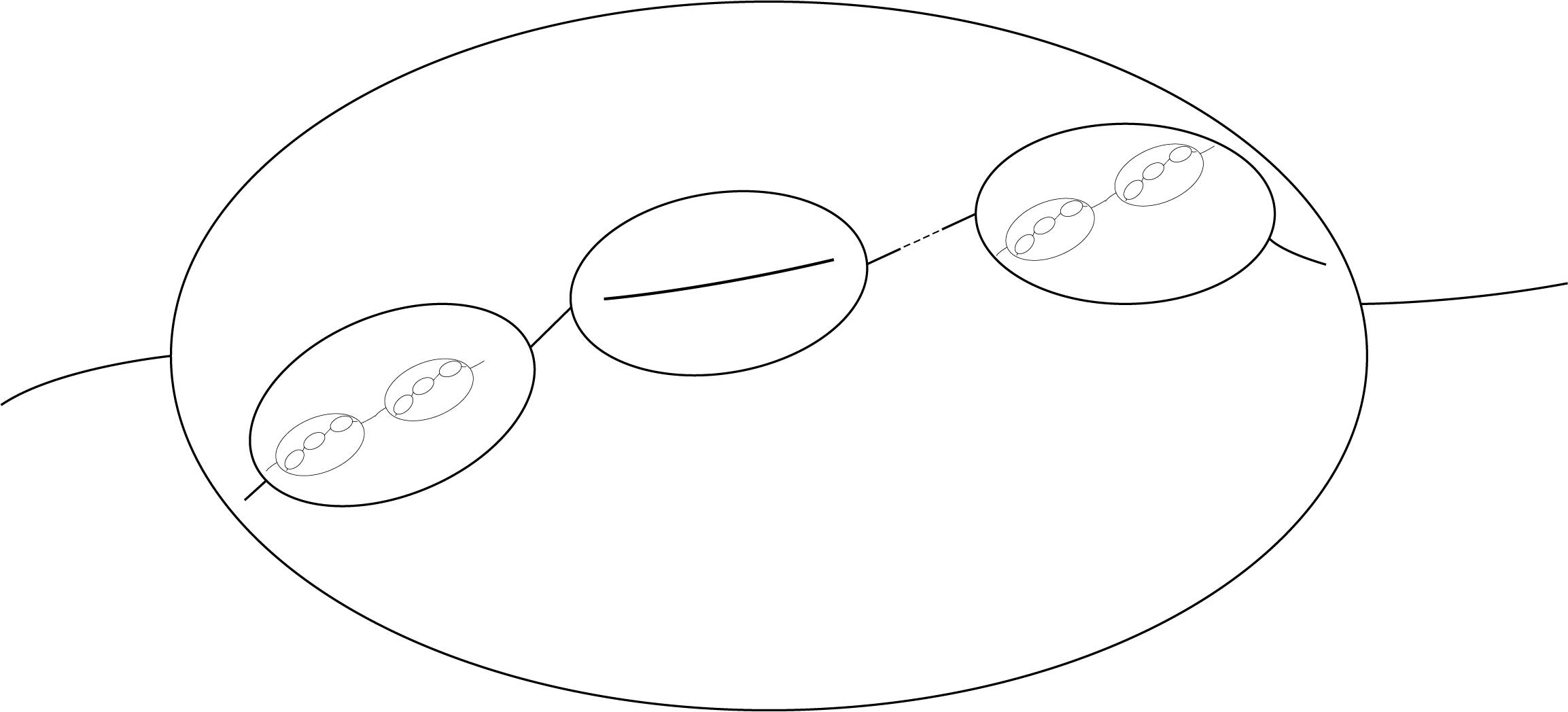} 
\vskip.2truecm   
\caption{Zoom on a RC in a chain of RCs.}
\label{nnnooo}
\end{figure}

\begin{proof}
    By Lemmas \ref{amen1}, \ref{amen2}, \ref{amen3}, \ref{amen4}, for all $i\in\{1,p+1\}$ and all $j=1,\ldots,p$ 
    we can rewrite $\MM^{(k_i)}_{h}(0)$ and $\del\MM^{(k_j)}_{h}(0)$ as
    
    \begin{equation}
        \MM^{(k_i)}_h(0) := \left(\begin{matrix}
    0 & \MM^{(k_i)}_{h,\,\al A}(0) \\
    0 & 0
\end{matrix}\right);\qquad 
\del\MM^{(k_j)}_h(0):=\left(\begin{matrix}
    \del\MM^{(k_j)}_{h,\,\al\al}(0) & \del\MM^{(k_j)}_{h,\,\al A}(0) \\
    0 & \del\MM^{(k_j)}_{h,\,AA}(0)
\end{matrix}\right).
    \end{equation}

    Note that $\MM^{(k_i)}_h(0)\MM^{(k_j)}_h(0)=0$ for any $i,j$. Moreover, 
    $\del\MM^{(k_j)}_h(0)$ is an upper triangular matrix and then, for all $p\in\ZZZ_+$, the matrix 
    $\prod_{1\leq j\leq p}\del\MM^{(k_j)}_h(0)$ is upper triangular as well. In particular, one has
    
        $$
   \prod_{j=1}^p\del\MM^{(k_j)}_h(0):=\left(\begin{matrix}
     \prod_{j=1}^p\del\MM^{(k_j)}_{h,\,\al\al}(0)& X^{(k_1,\ldots,k_p)}_{h,\al A} \\
    0 &  \prod_{j=1}^p\del\MM^{(k_j)}_{h,\,AA}(0)
\end{matrix}\right)
    $$
     for a suitable $X^{(k_1,\ldots,k_p)}_{h,\al A}$. Hence we have 
     
    $$
    \begin{aligned}
          \MM^{(k_1)}_{h}(0)&\left(\prod_{j=1}^p\del\MM^{(k_j)}_h(0)\right)\MM^{(k_{p+1})}_{h}(0)\\
         &=\left(\begin{matrix}
    0 & \MM^{(k_1)}_{h,\,\al A}(0) \\
    0 & 0
\end{matrix}\right)\left(\begin{matrix}
     \prod_{j=1}^p\del\MM^{(k_j)}_{h,\,\al\al}(0)& X^{(k_1,\ldots,k_p)}_{h,\al A} \\
    0 &  \prod_{j=1}^p\del\MM^{(k_j)}_{h,\,AA}(0)
\end{matrix}\right)
\left(\begin{matrix}
    0 & \MM^{(k_{p+1})}_{h,\,\al A}(0) \\
    0 & 0
\end{matrix}\right)\\
&=\left(\begin{matrix}
    0 & \MM^{(k_1)}_{h,\,\al A}(0)\prod_{j=1}^p\del\MM^{(k_j)}_{h,\,AA}(0) \\
    0 & 0
\end{matrix}\right)\left(\begin{matrix}
    0 & \MM^{(k_{p+1})}_{h,\,\al A}(0) \\
    0 & 0
\end{matrix}\right)=0
    \end{aligned}
    $$
    and the assertion follows.
\end{proof}
In view of Lemma \ref{straimportante}, the naif idea would be to substitute the Taylor expansion \eqref{taytay} into \eqref{valoroso} to obtain cancellations.
However the remainder is of the form
%
\begin{equation}\label{formaintegrale}
    \OOOO(|x|^2)=x^2\int^1_0\del^2\MM^{(k)}_h(rx)(1-r)dr,
\end{equation}
which means that in principle a propagator may be differentiated too many times for RCs contained in RCs; see Figure \ref{nnnooo}. Thus exploiting the cancellation mechanism of Lemma \ref{straimportante} requires some further work.

\section{A Renormalization Group Approach}\label{rinormoh}

In this section we exploit the cancellations established in Lemmas \ref{amen1}–\ref{amen4} to obtain uniform bounds on chains of resonant clusters. To make the cancellation mechanism recursive, we introduce a renormalization group scheme, typically used in problems of KAM, statistical mechanics and QFT.

    First note that, as emphasized in the previous section, the product of small divisors can no longer be controlled when 
    they accumulate. For this to actually happen, the same small divisors must appear repeatedly. 
    Consequently, resonant clusters may be a source of problems – and are therefore considered ``relevant" – 
    only when they form a chain. Having this in mind, we introduce 
the following notion.

\begin{defi}\emph{\textbf{(Relevant resonant cluster).}} A RC $\SSS$ of a tree $\vartheta$ is said to be relevant if there exists a chain $\Xi$ of RCs in $\vartheta$ such that $\SSS\in\Xi$.
\end{defi}
Next, we introduce the following idea which is the core of a renormalization group approach.
\begin{defi}\label{depth}\emph{\textbf{(Depth of a resonant cluster).}}
    Given a tree $\vartheta$, we define the depth $d(\SSS)$ of a RC $\SSS\in\TT(\vartheta)$ recursively as 
    follows:\\
   i) if $\SSS$ is not contained in any relevant RC, then $d(\SSS)=0$;\\
    ii) if $\SSS\subseteq \SSS'$ and $\SSS'$ is the smallest relevant resonant cluster strictly containing $\SSS$, then $d(\SSS)=d(\SSS')+1$.
\end{defi}

\begin{rmk}\label{dajeunnome}
\emph{
    If $\Xi=\{\SSS_1,\ldots,\SSS_p\}$ is a chain of RCs, then $d(\SSS_1)=\ldots=d(\SSS_p)$. Moreover, if a RC 
    $\SSS$ is contained in a RC $\SSS'$, then either $\calP_{\SSS}\subset\calP_{\SSS'}$ or 
    $L(\SSS)\cap\calP_{\SSS'}=\emptyset$.
    }
\end{rmk}

\begin{defi}\label{depthl}\emph{\textbf{(Depth of a line).}}
Given a tree $\vartheta$ and a line $\ell\in L(\vartheta)$, we say that $\ell$ has depth $d(\ell)=0$ if there is 
no relevant RC $\SSS$ such that $\ell\in\calP_{\SSS}$, otherwise, if 
$\SSS_{d-1}\subset\SSS_{d-2}\subset\ldots\subset\SSS_0$ are the all and only relevant RCs such that 
$\ell\in\calP_{\SSS_j}$, for $j=0,\ldots,d-1$, we set $d(\ell)=d\ge1$.
\end{defi}

\begin{defi}\emph{\textbf{(Cloud of a line).}}\label{Nuvola} Let $\vartheta$ be a tree and $\ell\in L(\vartheta)$. 
If $d(\ell)\ge1$, we define the cloud of the line $\ell$ as the set $\gotC_{\ell}(\vartheta):=\{\SSS_0,\ldots,
\SSS_{d-1}\}$ of the relevant resonant clusters such that 
$\SSS_{d-1}\subset\SSS_{d-2}\subset\ldots\subset\SSS_0$ and $\ell\in\calP_{\SSS_j}$ for all $j=0\ldots,d-1$, 
and if $d(\ell)=0$ we set $\gotC_{\ell}(\vartheta)=\emptyset$. Given a relevant RC $\SSS\in\TT(\vartheta)$ and a 
line $\ell\in\calP_{\SSS}$, we call the set $\gotC_\ell(\SSS):=\{\SSS'\in\gotC_\ell(\vartheta)\,:\,d(\SSS')>
d(\SSS)\}$ cloud of the line $\ell$ in $\SSS$. 
\end{defi}

\begin{lemma}\label{ah cavolo}
    If $\ell$ is a resonant line, then there exist a non-resonant line $\ell'$ such that $d(\ell')=d(\ell)$, 
    $\nu_{\ell'}=\nu_{\ell}$ and $\underline{h}(\nu_\ell)=\underline{h}(\nu_{\ell'})$.
\end{lemma}

\begin{proof}
    Let $\SSS$ be the deepest RC containing $\ell$, and note that $\ell$ is a link of a chain $\Xi=\{\SSS_1,\ldots,\SSS_p\}$ and $\ell$ is not contained 
    in any other RC inside $\SSS$. The proof follows noting that the line entering in $\SSS_p$ is non-resonant.
\end{proof}

\begin{defi}\label{Loc}\emph{\textbf{(Localization Operator)}}
    Given a dual RC $\SSS$, we define the \emph{Localization Operator} as the linear operator 
    $\mathcal{L}$ such that 
    $$
    \mathcal{L}\Val(\SSS,x):= \Val(\SSS,0).
    $$
    The value $\mathcal{L}\Val(\SSS,x)$ is called \emph{localized value} of the RC $\SSS$.
\end{defi}

\begin{defi}\label{Der}\emph{\textbf{(Derivation Operator)}}
    Given a dual RC $\SSS$, we define the \emph{Derivation Operator} is defined as the linear operator 
    $\del$ such that
    $$
    \del\Val(\SSS,x):=\left.\del_x\Val(\SSS,x)\right|_{x=0}x.
    $$
    The value $\del\Val(\SSS,x)$ is called \emph{derived value} of the RC $\SSS$.
\end{defi}

\begin{defi}\label{Reg}\emph{\textbf{(Regularization Operator)}}
    Given a dual RC $\SSS$, the \emph{Regularization Operator} is defined as the linear operator 
    $\mathcal{R}$ such that 
   $$
   \mathcal{R}\Val(\SSS,x)=x^2\int_0^1(1-y_{\SSS})\del_x^2\Val(\SSS,y_{\SSS}x)dy_{\SSS}.
   $$
    The value $\mathcal{R}\Val(\SSS,x)$ is called \emph{regularized value} of the RC $\SSS$, while 
    $y_{\SSS}\in[0,1]$ is called \emph{interpolation parameter} of the RC $\SSS$.
\end{defi}

%
In view of Definitions \ref{Loc}, \ref{Der}, \ref{Reg}, one has $\calL+\del+\RR=\uno$ and equation 
\eqref{DIABLO} can be reformulated as
\begin{equation}\label{assenzio}
    \calL\MM^{(k)}_h(x)(\del\MM^{(k)}_h(x))^n \calL\MM^{(k)}_h(x)=0,
\end{equation}
where $\OOOO\MM^{(k)}_h(x)$ are obtained, for $\OOOO\in\{\calL,\del,\RR\}$, by applying the linear
 operators defined above to the component of the matrix $\MM^{(k)}_h(x)$.
\subsection{The iterative process}\label{mottooscrivo}

In order to show that the cancellation mechanism described in Section \ref{tantaroba} still works when dealing 
with relevant resonant clusters containing other relevant resonant clusters, it is useful to introduce another 
set of trees.

\begin{defi}\emph{\textbf{(Set of renormalized trees).}}\label{rino}
    Let $\gotR$ be the set of all the trees which can be obtained from the trees 
    $\vartheta\in\Theta$ by assigning to each relevant RC $\SSS$ in $\vartheta$ an operator 
    label $\OOOO_{\SSS}\in\{\calL,\del,\RR,\uno\}$ and an interpolation parameter $y_{\SSS}\in[0,1]$, and to 
    each line $\ell\in L(\vartheta)$ a derivative label $\del_\ell\in\{0,1,2\}$, a set of interpolation parameters 
    $y_{\ell}\in[0,1]^{\langle d(\ell)\rangle}$ and an interpolated momentum $\nu_\ell(y_\ell)$. The new labels 
    are assigned according to the following prescriptions.
    
    1. For all $\vartheta\in\Theta$, let $\gotT_0(\vartheta)$ the set of all the relevant RCs $\SSS$ 
    in $\vartheta$ with $d(\SSS)=0$ (if any), and let $\vto$ be the set of nodes and lines which does not belongs to 
    any $\SSS\in\gotT_0(\vartheta)$. With any line $\ell\in L(\vto)$, we associate $\del_\ell=0$.

    2. With any $\SSS\in\gotT_0(\vartheta)$, we associate an operator label $\OOOO_{\SSS}\in\{\calL,\del,\RR\}$. 
    If the path $\calP_{\SSS}=\emptyset$, we set $\OOOO_{\SSS}=\calL$.

    $\quad $2.1. If $\OOOO_{\SSS}=\calL$, let $\sto$ be the set of the nodes and lines which does not 
    belong to any relevant RC in $\SSS$. With any line $\ell\in L(\sto)$, we associate $\del_\ell=0$.

    $\quad $2.2. If $\OOOO_{\SSS}=\del$, we associate $\del_\ell=1$ with one and only one 
    $\ell\in\calP_{\SSS}$. Let $\sto$ be the set of the nodes and lines in $\SSS$ such that they are not 
    contained in any relevant RC or, if there exists a relevant RC $\SSS'$ in which they are contained, 
    then necessarily $\SSS'\in\gotC_\ell(\SSS)$. We set $\del_{\ell'}=0$ for all line $\ell'\in 
    L(\sto)\setminus\{\ell\}$ and, with any $\SSS'\in\gotC_\ell(\SSS)$, we associate $\OOOO_{\SSS'}=\uno$.

    $\quad $2.3. If $\OOOO_{\SSS}=\RR$, we associate either $\del_\ell=2$ with one and only one line 
    $\ell\in\calP_{\SSS}$ or $\del_{\ell_1}=\del_{\ell_2}=1$ to two distinct lines $\ell_1,\ell_2\in\calP_{\SSS}$.

    $\quad\quad $2.3.1. In the first case, let $\sto$ be the set of the nodes and lines in $\SSS$ such that they 
    are not contained in any relevant RC or, if there exists a relevant RC $\SSS'$ in which they are contained, 
    then necessarily $\SSS'\in\gotC_\ell(\SSS)$. We set $\del_{\ell'}=0$ for all line $\ell'\in 
    L(\sto)\setminus\{\ell\}$ and, with any $\SSS'\in\gotC_\ell(\SSS)$, we associate $\OOOO_{\SSS'}=\uno$.

    $\quad\quad $2.3.2. In the second case, let $\sto$ be the set of the nodes and lines in $\SSS$ such that 
    they are not contained in any relevant RC or, if there exists a relevant RC $\SSS'$ in which they are 
    contained, then necessarily $\SSS'\in\gotC_{\ell_1}(\SSS)\cup\gotC_{\ell_2}(\SSS)$. We set $\del_{\ell'}=0$ 
    for all line $\ell'\in L(\sto)\setminus\{\ell_1,\ell_2\}$ and, with any $\SSS'\in\gotC_{\ell_1}(\SSS)
    \cup\gotC_{\ell_2}(\SSS)$, we associate $\OOOO_{\SSS'}=\uno$.

    3. We define recursively $\gotT_d(\vartheta)$, $d\ge1$, as the set of the relevant RCs $\SSS$ 
    in $\vartheta$ with $d(\SSS)=d$ that do not have an operator label assigned yet, and we associate with 
    any $\SSS'\in\gotT_d(\vartheta)$ an operator label $\OOOO_{\SSS'}\in\{\calL,\del,\RR\}$ and then proceed 
    as in Steps 2.1 to 2.3.

    4. For all relevant RC $\SSS$, we set $y_{\SSS}\in(0,1)$ if $\OOOO_{\SSS}=\RR$, $y_{\SSS}=0$ if 
    $\OOOO_{\SSS}\in\{\calL,\del\}$ and $y_{\SSS}=1$ if $\OOOO_{\SSS}=\uno$. 

    5. For all $\ell\in L(\vartheta)$, if $d(\ell)=0$ we set $y_\ell=1$ and $\nu_\ell(1):=\nu_\ell$, while if 
    $d=d(\ell)\ge1$ and $\SSS_{d-1}\subset\ldots\subset\SSS_0$ are the relevant RCs such that 
    $\ell\in\calP_{\SSS_j}$ for $j=0,\ldots,d-1$, then, shortening $y_j=y_{\SSS_j}$ and calling $\ell'_j$ 
    the line entering $\SSS_j$, we set $\underline{y}_\ell:=(y_{d-1},\ldots,y_0)$ and define 
    $\nu_\ell(\underline{y}_\ell)$ recursively as 
    \begin{equation}\label{lupin}
        \nu_\ell(\underline{y}_\ell):=\nu_\ell^{(0)}(\SSS_{d-1})+y_{d-1}\nu_{\ell'_{d-1}}(\underline{y}_{\ell'_{d-1}});
        \quad \nu_\ell^{(0)}(\SSS_{d-1}):=\sum_{\substack{{v\in N(\SSS_{d-1})}\\{v\preceq \ell}}}\nu_v.
    \end{equation}

    6. For all relevant RC $\SSS$ in $\vartheta$ with $\OOOO_{\SSS}\ne\uno$, let $\gotT(\SSS)$ be the set 
    of the RCs $\SSS'\subset\SSS$ with $\OOOO_{\SSS'}\ne\uno$ such that any relevant RC 
    $\SSS''\subset\SSS$ which contains $\SSS'$ has $\OOOO_{\SSS''}=\uno$.

    We call \emph{renormalized tree} any tree in $\gotR$. Moreover, we denote with $\gotR^{(k)}_{\nu,\z,h}$ 
    the set of renormalized trees of order $k$ such that the root line has momentum $\nu$ and type label $\z$, and the 
    maximum of all the scale labels is $h$.
\end{defi}

\begin{rmk}
\emph{
By iterating \eqref{lupin}, one finds explicitly 
 \begin{equation}\label{esplicito}
        \nu_\ell(\underline{y}_\ell)=\nu_\ell^{(0)}(\SSS_{d-1})+\left(\prod_{j=0}^{d-1}y_j\right)\nu_{\ell'_0}+
        \sum_{j=1}^{d-1}\left(\prod_{h=j}^{d-1}y_h\right)\nu_{\ell'_j}^{(0)}(\SSS_{j-1}).
    \end{equation}
    }
\end{rmk}


\begin{rmk}
\emph{
    By construction, for all relevant RC $\SSS$ of $\vartheta\in\gotR$, one has
$$
\sum_{\ell\in L(\sto)}\del_\ell=\left\{\begin{aligned}
    &0 &&  \OOOO_{\SSS}=\calL;\\
    &1 && \OOOO_{\SSS}=\del;\\
    &2 && \OOOO_{\SSS}=\RR.
\end{aligned}\right.
$$
In particular, according to Definition \ref{rino}, for all chain $\Xi$ of RCs, there are at most two lines $\ell,\ell'$ among the external lines and the links of $\Xi$ with $\del_\ell=\del_{\ell'}=1$ or one line $\ell$ with $\del_\ell=2$.
}
\end{rmk}
We can now define the \emph{renormalized small divisor} as
\begin{equation}\label{harrypotter}
    x_\ell(\underline{y}_\ell):=\om\cdot\nu_\ell(\underline{y}_{\ell})
\end{equation}
and substitute the propagator $g_{\ell}$ of a line $\ell$ with the \emph{renormalized propagator}, defined as
\begin{equation}\label{voldy}
    \matG_\ell(x_\ell(\underline{y}_\ell)) := \left\{\begin{aligned}
        & g_{\ell}(x_\ell(\underline{y}_\ell)) && \del_\ell=0,\\
        & \del g_{\ell}(x_\ell(\underline{y}_\ell)) && \del_\ell=1,\\
        & \del^2g_{\ell}(x_\ell(\underline{y}_\ell)) && \del_\ell=2,
    \end{aligned}\right.
\end{equation}
where $\del$ has to be interpreted as the derivative of $g_{\ell}(x):=\Psi_h(x)x^{-1}$ w.r.t.~its argument. 

\begin{defi}\textbf{\emph{(Renormalized value of a resonant cluster).}}\label{rinormo}
    Given a relevant RC $\SSS\subset\vartheta\in\gotR$ with $\OOOO_{\SSS}\ne\uno$ let $\ell'$ be the line 
    entering $\SSS$ and set
    
    \begin{equation}\label{zero}
        \Val_0(\SSS):=\left(\prod_{v\in N(\sto)}F_v\right)\left(\prod_{\ell\in L(\sto)\setminus\calP_{\SSS}}
        \matG_\ell\right);\quad \pto_{\SSS}:=L(\sto)\cap\calP_{\SSS}.
    \end{equation}
    The renormalized value of $\SSS$ is defined iteratively, if $\OOOO_{\SSS}=\calL$, as

    \begin{equation}\label{rinoL}
        \Val_{\matR}(\SSS):=\Val_0(\SSS)\left(\prod_{\SSS'\in \gotT(\SSS)}\Val_{\matR}(\SSS')\right)
        \left(\prod_{\ell\in\pto_{\SSS}}\matG_\ell
        (x_\ell(\underline{y}_\ell))\right),
    \end{equation}
    if, $\OOOO_{\SSS}=\del$, as

     \begin{equation}\label{rinoD}
        \Val_{\matR}(\SSS):=x_{\ell'}(\underline{y}_{\ell'})\Val_0(\SSS)\left(\prod_{\SSS'\in \gotT(\SSS)}\Val_{\matR}(\SSS')\right)
        \left(\prod_{\ell\in\pto_{\SSS}}\matG_\ell
        (x_\ell(\underline{y}_\ell))\right)
    \end{equation}
    and, if $\OOOO_{\SSS}=\RR$, as
    
    \begin{equation}\label{rinoR}
    \begin{aligned}
                \Val_{\matR}(\SSS):=&(x_{\ell'}(\underline{y}_{\ell'}))^2\Val_0(\SSS)\\
                &\quad\cdot\int_0^1(1-y_{\SSS})\left(\prod_{\SSS'\in \gotT(\SSS)}\Val_{\matR}(\SSS')\right)\left(\prod_{\ell\in\pto_{\SSS}}\matG_\ell
        (x_\ell(\underline{y}_\ell))\right)dy_{\SSS}.
    \end{aligned}
    \end{equation}
\end{defi}
\begin{rmk}
\emph{
    The quantities in \eqref{rinoL}, \eqref{rinoD} and \eqref{rinoR} are well-defined since every $\SSS'\in\gotT(\SSS)$ 
    has depth $d(\SSS')>d(\SSS)$. According to \eqref{lupin}, the renormalized value
     $\Val_{\matR}(\SSS)$ only depends on $y_{\SSS''}$ s.t. 
     $\calP_{\SSS}\cap\calP_{\SSS''}\ne\emptyset$.
     }
\end{rmk}

\begin{defi}\textbf{\emph{(Gain factor).}}\label{nonisoldi}
    We call \emph{gain factor} both the factor $x_{\ell'}(\underline{y}_{\ell'})$ appearing in 
    $\Val_{\matR}(\SSS)$ when $\OOOO_{\SSS}=\del$ and the factor 
    $(x_{\ell'}(\underline{y}_{\ell'}))^2$ appearing in $\Val_{\matR}(\SSS)$ 
    when $\OOOO_{\SSS}=\RR$. We set also 
    \[
    \delta_{\SSS}:=\begin{cases}
    0\qquad \OOOO_{\SSS}=\calL,\id,&\\
    1\qquad \OOOO_{\SSS}=\del,&\\
    2\qquad \OOOO_{\SSS}=\RR.&
    \end{cases}
    \]
\end{defi}

\begin{rmk}
\emph{
    We stress that the product of the renormalized propagators depends on the label $\OOOO_{\SSS}$ 
    associated with the relevant RC $\SSS$; in fact, the propagators $\matG_\ell
        (x_\ell(\underline{y}_\ell))$ associated with the 
    line $\ell\in L(\sto)$ are given by the first row of \eqref{voldy}, except for one line if $\OOOO_{\SSS}=\del$, 
    which is given by the second row of \eqref{voldy}, and one or two lines if $\OOOO_{\SSS}=\RR$, which 
    are given by the third row in \eqref{voldy} or both by the second row in \eqref{voldy}, respectively.
    }
\end{rmk}

\begin{defi}\emph{\textbf{(Renormalized value of a renormalized tree).}} Given a renormalized 
tree $\vartheta\in\gotR$, we define the renormalized value of $\vartheta$ as

\begin{equation}\label{agora}
\Val_\matR(\vartheta):=\left(\prod_{\substack{{\SSS\subset\vartheta}\\{d(\SSS)=0}}}
\Val_\matR(\SSS)\right)\left(\prod_{v\in N(\vto)}F_v\right)
\left(\prod_{\ell\in L(\vto)}\matG_\ell\right).
\end{equation}
\end{defi}
\begin{rmk}\label{supp}
\emph{
    Note that if a tree $\vartheta\in\gotR$ is such that $\Val_\matR(\vartheta)\ne0$, then for all 
    $\ell\in L(\vartheta)$ with $h_\ell\ge0$ one has, by definition of scale, that
    $$
    \frac{1}{16}\be_\om^\star(m_{h_\ell})<|x_\ell(\underline{y}_\ell)|<\frac{1}{8}\be_\om^\star(m_{h_\ell-1}).
    $$
    }
\end{rmk}

The following Lemma follows reasoning as in \cite{CGP}.
\begin{lemma}\label{hogwarts}
    For all $k\ge0,\,\nu\in\ZZZ^\ZZZ_f,\,h\in\ZZZ_+$, one has 
    
    $$
    \sum_{\vartheta\in\Theta^{(k)}_{\nu,\z,h}}\Val(\vartheta)=\sum_{\vartheta\in\gotR^{(k)}_{\nu,\z,h}}
    \Val_\matR(\vartheta).
    $$
\end{lemma}
\subsection{Estimates and conclusions}\label{aaaa}

We conclude the section by showing that the sum of the renormalized values of the trees can be suitably bounded to ensure the convergence of the Lindstedt series.

\begin{lemma}\label{preliminare}
    Let us assume that $\vartheta\in\gotR$ is such that $\Val_\matR(\vartheta)\ne0$. Then, 
    for all line $\ell\in L(\vartheta)$ one has 
    
    $$
    |x_\ell-x_\ell(\underline{y}_\ell)|<\frac{1}{2}|x_\ell(\underline{y}_\ell)|.
    $$
\end{lemma}
\begin{proof}
    The proof is by induction on the depth of the line $\ell\in L(\vartheta)$. 
    
    If $d(\ell)=0$, we have nothing to prove since $\nu_\ell(\underline{y}_\ell)=\nu_\ell(1)=\nu_\ell$ and then
     $x_\ell(\underline{y}_\ell)=x_\ell$. Then, let us assume that a line $\ell$ has depth $d(\ell)\ge1$.
    If $\SSS$ is the relevant RC with highest depth containing $\ell$, then $\underline{y}_\ell=(y_{\SSS},\underline{y}_{\ell'})$, 
    where $\ell'$ is the line entering $\SSS$. Moreover, let us introduce the notations 
    $x_\ell^{(0)}:=\om\cdot\nu_\ell^{(0)}$ and $x:=\om\cdot\nu_{\ell'}$. 
    The conservation law implies that $x_\ell=x_\ell^{(0)}+x$, and then $x_\ell(\underline{y}_\ell)=
    x_\ell^{(0)}+y_{\SSS}x(\underline{y}_{\ell'})$. Since $\Val_\matR(\vartheta)\ne0$, one has that
    
    $$
    \frac{1}{16}\be_\om^\star(m_h)<|x_\ell(\underline{y}_\ell)|<\frac{1}{8}\be_\om^\star(m_{h-1});\quad 
    \frac{1}{16}\be_\om^\star(m_{h'})<|x(\underline{y}_{\ell'})|<\frac{1}{8}\be_\om^\star(m_{h'-1}),
    $$
    where $h':=h_{\ell'}>h_\ell=:h$. On the other hand, by definition of RC and by inductive hypothesis, 
    one has $|x-x(\underline{y}_{\ell'})|<\frac{1}{2}|x(\underline{y}_{\ell'})|$. Let us denote with $\SSS^{(0)}$ 
    the subgraph having $\ell,\,\ell'$ as, respectively, exiting and entering line, and define $\nu_\ell^{(0)}$ the 
    total momentum of $\SSS^{(0)}$, i.e. the momentum defined as in \eqref{zeretto}. One has
    $$
    |\nu_\ell^{(0)}|\leq\sum_{\substack{{v\in N(\SSS)}\\{v\preceq \ell}}}|\nu_v|=
    K(\SSS^{(0)})\leq K(\SSS)\leq 2^{m_{h'}-1},
    $$
    so we can deduce that 
    
    $$
    |x_\ell^{(0)}|\ge\inf_{|\nu|\leq 2^{m_h'-1}}|\om\cdot\nu|=\be_\om^\star(m_{h'}-1)
    \ge\frac{1}{2}\be_\om^\star(m_{h'-1}).
    $$

    Thus, we obtain that

    $$
    |x(\underline{y}_{\ell})|\ge|x_\ell^{(0)}|-|y_{\SSS}x(\underline{y}_{\ell'})|
    \ge\frac{1}{2}\be_\om^\star(m_{h'-1})-\frac{1}{8}\be_\om^\star(m_{h'-1})=\frac{3}{8}\be_\om^\star(m_{h'-1}).
    $$

    Now, using the inductive hypothesis, we have that
    
    $$
    \begin{aligned}
        |x_\ell-x_\ell(\underline{y}_\ell)|=|x-y_{\SSS}x(\underline{y}_{\ell'})|&\leq
        |x-x(\underline{y}_{\ell'})|+(1-y_{\SSS})|x(\underline{y}_{\ell'})|\\
        &<\frac{1}{2}|x(\underline{y}_{\ell'})|+|x(\underline{y}_{\ell'})|=\frac{3}{2}|x(\underline{y}_{\ell'})|\\
        &\leq \frac{3}{16}\be_\om^\star(m_{h'-1})\leq\frac{1}{2}|x(\underline{y}_{\ell})|
    \end{aligned}
    $$
    and the assertion follows.
\end{proof}

\begin{coro}\label{ippocampo}
    Let us assume $\vartheta\in\gotR$ is such that $\Val_\matR(\vartheta)\ne0$. Then, for all line 
    $\ell\in L(\vartheta)$ one has

    \begin{equation}\label{supportone}
         \frac{1}{32}\be_\om^\star(m_{h_\ell})<|x_\ell(\underline{y}_\ell)|<\frac{1}{4}\be_\om^\star(m_{h_\ell-1}).
    \end{equation}    
\end{coro}

\begin{proof}
    It follows from Lemma \ref{preliminare} and Remark \ref{supp}.
\end{proof}
\begin{rmk}\label{seiimplicato}
\emph{
    In \eqref{voldy} we can rewrite, for $n=0,1,2$,
    \begin{equation}\label{adessovabene}
    \del^ng_{\ell}(x_\ell(\underline{y}_\ell))=\sum_{0\leq p\leq n}\frac{\Psi_{h_\ell}^{n,p}
    (x_\ell(\underline{y}_\ell))}{x_\ell(\underline{y}_\ell)^{1+p}};\qquad |\Psi_{h_\ell}^{n,p}(x_\ell(\underline{y}_\ell))|
    \leq\frac{C}{|x_\ell(\underline{y}_\ell)|^{n-p}},
    \end{equation}
    where 
     $$
    \Psi_{h_\ell}^{n,p}=(-1)^p\gamma_{n,p}\del^{n-p}\Psi_{h_\ell};\qquad \gamma_{n,p}:=\left\{\begin{aligned}
        &\,\,\,\,\,\,2 && n=p=2,\\
        &\left(\begin{aligned}
            &n\\
            &p
        \end{aligned}\right) && {\rm otherwise.}
    \end{aligned}\right.,
    $$
and $C$ is some constant. Then, thanks to \eqref{supportone}, we can bound
    $$
    |\del^ng_{\ell}|\leq \frac{a_0}{(x_{\ell}(\underline{y}_{\ell}))^{1+n}};\qquad n=0,1,2,
    $$
    for a suitable constant $a_0\ge1$. 
    }
\end{rmk}

We now aim to combine the cancellation mechanisms arising from the symmetries discussed in 
Section \ref{tantaroba} with the renormalization scheme introduced in Section \ref{mottooscrivo}. In 
order to fully exploit both features, we define a refined set of trees that excludes, from the outset, those 
whose contributions cancel out when summed together. This allows us to control the sum of the norms 
of the values, rather than merely the norms of the total sum.

\begin{defi}\emph{\textbf{(Fully renormalized trees).}}\label{mortaccimia}
Let $\mathfrak{F}\subseteq\mathfrak{R}$ be the subset of the renormalized trees $\vartheta\in\mathfrak{R}$ 
such that if

\begin{itemize}
	\item $\Xi=\{\SSS_1,\ldots,\SSS_p\}$ is a Chain of RCs contained in $\vartheta$ of length $p\ge2$;
	\item there exist $j_1,j_2\in\{1,\ldots,p\}$ such that $j_2>j_1$ 
	and $\OOOO_{\SSS_{j_1}}=\OOOO_{\SSS_{j_2}}=\calL$,
\end{itemize}
then $p\ge3$, $j_2\ge j_{1}+2$ and there exists $j$ such that $j_1<j<j_2$ and $\OOOO_{\SSS_j}\in\{\RR,\uno\}$.
A tree $\vartheta\in\frak F$ is called ``fully renormalized" and we denote with $\mathfrak{F}^{(k)}_{\nu,\z,h}$ 
the set of the allowed trees contained in $\frak F$ with order $k$ such that the root line has momentum $\nu$
 and type label $\z$, and the maximum of the scale labels is $h$.
\end{defi}

\begin{lemma}\label{notte2526}
For all $k\ge 1$, $\z\in\{\al,A\}$ and all $h\ge0$, one has

$$
\sum_{\vartheta\in\Theta^{(k)}_{\nu,\z,h}}\Val(\vartheta)=
\sum_{\vartheta\in\gotF^{(k)}_{\nu,\z,h}}\Val_\matR(\vartheta).
$$
\end{lemma}

\begin{proof}
	It follows from Lemma \ref{hogwarts} and by the equality

	$$
	\sum_{\vartheta\in\gotR^{(k)}_{\nu,\z,h}}\Val(\vartheta)=
	\sum_{\vartheta\in\gotF^{(k)}_{\nu,\z,h}}\Val_\matR(\vartheta),
	$$
	due to Lemma \ref{straimportante} combined with \eqref{assenzio}.
\end{proof}

\begin{lemma}\label{lavandino}
    Given $\vartheta\in\gotF^{(k)}_{\nu,\z,h}$, let $\Xi=\{\SSS_1,\ldots,\SSS_p\}$ be a chain of depth zero contained in 
    $\vartheta$. Then, one has 
    \begin{equation}\label{lypse}
        \left| \matG_{\ell_{\SSS_1}}\prod_{2\leq j\leq p}(x_{\ell'_{\SSS_j}}(\underline{y}
        _{\ell'_{\SSS_j}}))^{\delta_{{\SSS_j}}} \matG_{\ell'_{\SSS_j}}\right|\leq \left|x_{\ell'_{\SSS_1}}(\underline{y}
        _{\ell'_{\SSS_1}})\right|^{-2}.
    \end{equation}
\end{lemma}

\begin{proof}
First observe that the conservation law \eqref{conserva} implies $x_{\ell_{\SSS_1}}=
x_{\ell'_{\SSS_j}}\equiv x$, for all $j=1,\dots,p$, while Definition \ref{mortaccimia} implies that is not possible 
to have $\OOOO_{\SSS_j}=\OOOO_{\SSS_{j+1}}=\calL$ for some $j=1,\ldots,p-1$ or
 $\OOOO_{\SSS_j}=\OOOO_{\SSS_{j+k}}=\calL$ and $\OOOO_{\SSS_{j+1}}=
\ldots=\OOOO_{\SSS_{j+k-1}}=\del$, for some $k=1,\ldots,p-1$, $j=1,\ldots,p-k$. We restrict the proof to the worst-case 
scenario, namely when only one of the RCs of the chain, 
say $\SSS_1$, has $\OOOO_{\SSS_1}=\calL$, and $\OOOO_{\SSS_j}=\del$ for 
all $j=2,\ldots,p$.
Indeed, any other admissible combination of operator labels — for instance, replacing 
$\OOOO_{\SSS_1} = \cal L$ with $\OOOO_{\SSS_1} \in \{\del, \RR\}$, or $\OOOO_{\SSS_j} = \del$ 
with $\OOOO_{\SSS_j} = \RR$ for some $j \ne 1$ — would yield a higher gain. Hence, one has 
that $\delta_{{\SSS_j}}=1$ for all $j=2,\ldots,p$ and $\delta_{{\SSS_1}}=0$. We can then write

    $$
     \left| \matG_{\ell'_{\SSS_1}}\prod_{2\leq j\leq p}(x_{\ell'_{\SSS_j}}(\underline{y}_{\ell'_{\SSS_j}})) \matG_{\ell'_{\SSS_j}}\right|=| \matG_{\ell'_{\SSS_1}}||x|^{p-1}
\prod_{2\leq j\leq p}| \matG_{\ell'_{\SSS_j}}|\leq |x|^{-1},
$$
where we used that $| \matG_{\ell_{\SSS_1}}|\leq |x|^{-1}$. Hence the assertion follows.
\end{proof}

\begin{lemma}\label{drhouse}
    Given $\vartheta\in\gotF^{(k)}_{\nu,\z,h}$, let $\Xi=\{\SSS_1,\ldots,\SSS_p\}$ be a chain of depth $\ge 1$ contained in 
    $\vartheta$. 
    Then, one has 
    
    \begin{equation}\label{apoca}
    \left|\matG_{\ell_{\SSS_1}}\prod_{2\leq j\leq p}(x_{\ell'_{\SSS_j}}(\underline{y}_{\ell'_{\SSS_j}}))^{\delta_{{\SSS_j}}}
     \matG_{\ell'_{\SSS_j}}\right|\leq K\left|x_{\ell'_{\SSS_1}}(\underline{y}_{\ell'_{\SSS_1}})\right|^{-5},
    \end{equation}
    for a suitable $K>0.$
\end{lemma}

\begin{proof}
    Let $\SSS$ be the deepest RC containing $\Xi$ and assume that $\OOOO_{\SSS}=\RR$: this is in fact the worst possible case. Observe that one has only one of the following can happen: 
 
$\quad 1.$ The propagator associated with each external line and each link is not derived.

$\quad 2.$ The propagator of one and only one external line or link is derived once.

$\quad 3.$ The propagator of one and only one external line or link is derived twice.

$\quad 4.$ The propagator of two distinct lines, either external or link, is derived once.

In case $1.$, in the worst-case scenario, there exists $j=1,\ldots,p-4$ such that 
$\OOOO_{\SSS_j}=\OOOO_{\SSS_{j+2}}=\OOOO_{\SSS_{j+4}}=\calL$ and 
$\OOOO_{\SSS_{j+1}}=\OOOO_{\SSS_{j+3}}=\uno$, while $\OOOO_{\SSS_i}=\del$ for any $i\neq j,\ldots,j+4$. Indeed, any other admissible combination of the 
operator labels — for instance, replacing the operator labels $\uno,\,\cal L$ with $\del,\RR$ — would yeld a 
higher gain. Without loss of generality, suppose $j=1$. Then, $\delta_{{\SSS_k}}=0$ for all 
$k=1,\ldots,5$, while  we have $\delta_{{\SSS_i}}=1$ for all $5<i\leq p$. On the other hand, the conservation 
law \eqref{conserva} implies that for all $k=1,\ldots,p$, $x_{\ell'_{\SSS_k}}=x_{\ell_{\SSS_1}}\equiv x$, and 
then we can bound
$$
\left|\matG_{\ell_{\SSS_1}}\prod_{1\leq j\leq p}(x_{\ell'_{\SSS_j}}(\underline{y}
_{\ell'_{\SSS_j}}))^{\delta_{{\SSS_j}}}\matG_{\ell'_{\SSS_j}}\right|=|x|^{-5}\prod_{6\leq j\leq p}|x_{\ell'_{\SSS_j}}
(\underline{y}_{\ell'_{\SSS_j}})\matG_{\ell'_{\SSS_j}}|\leq |x|^{-5}.
$$

In case $2.$, in the worst-case scenario, there is $j=2,\ldots,p-1$ such that
$\OOOO_{\SSS_{j-1}}=\OOOO_{\SSS_{j+1}}=\calL$ and $\OOOO_{\SSS_j}=\uno$, while $\OOOO_{\SSS_i}=\del$, for any $i\neq j-1,j,j+1$. Indeed, any other 
admissible combination of the operator labels — for instance, replacing the operator labels $\uno,\,\cal L$ 
with $\del,\RR$ — would yeld a higher gain.
Assume without loss of generality $j=2$. Hence, using Remark \ref{seiimplicato} to bound the derived propagators, one has
$$
\left|\matG_{\ell_{\SSS_1}}\prod_{1\leq j\leq p}(x_{\ell'_{\SSS_j}}(\underline{y}
_{\ell'_{\SSS_j}}))^{\delta_{{\SSS_j}}}\matG_{\ell'_{\SSS_j}}\right|\leq a_0|x|^{-5},
$$
where $x=x_{\ell'_{\SSS_j}}=x_{\ell_{\SSS_1}}$ for all $j$, by the conservation law.

In case $3.$, let $j=1,\ldots,p$ be such that $\matG_{\ell'_{\SSS_j}}$ has been derived 
twice. Then, in the worst-case scenario, either $\OOOO_{\SSS_j}=\calL$ or $\OOOO_{\SSS_{j+1}}=\calL$ and $\OOOO_{\SSS_i}=\del$, for all other RCs. Without loss of generality, let us assume that $j=1$ 
and that $\OOOO_{\SSS_1}=\calL$. Then, by construction, $\delta_{{\SSS_1}}=0$ and $\delta_{{\SSS_j}}=1$, 
for all $j=2,\ldots,p$ and hence
\[
\left|\matG_{\ell_{\SSS_1}}\prod_{1\leq j\leq p}(x_{\ell'_{\SSS_j}}(\underline{y}
_{\ell'_{\SSS_j}}))^{\delta_{{\SSS_j}}}\matG_{\ell'_{\SSS_j}}\right|=\left|\matG_{\ell_{\SSS_1}}\matG_{\ell'_{\SSS_1}}\prod_{2\leq j\leq p}(x_{\ell'_{\SSS_j}}(\underline{y}
_{\ell'_{\SSS_j}}))\matG_{\ell'_{\SSS_j}}\right|\leq a_0|x|^{-3}.
\]

Finally, in case $4.$, let $\matG_{\ell_{\SSS_{j_1}}},\,\matG_{\ell_{\SSS_{j_2}}}$, $j_1\ne j_2$, be the propagators derived once. Again, the worst-case 
scenario happens when there exists $j=1,\ldots,p$ such 
that $\OOOO_{\SSS_j}=\calL$ and $\OOOO_{\SSS_k}=\del$, for all $k\ne j$. Without loss of generality,
 we can assume that $j=j_1=1$ and that $j_2=2$, and hence one has $\delta_{{\SSS_1}}=0$ and 
 $\delta_{{\SSS_k}}$, for all $k=2,\ldots,p$. On the other hand, as in the previous cases the conservation 
 law 
 implies that $x=x_{\ell'_{\SSS_k}}=x_{\ell_{\SSS_1}}$, for all $k$; thus, taking into account 
 Remark \ref{seiimplicato} and reasoning as in the previous cases, we find that
 
$$
\left|\matG_{\ell_{\SSS_1}}\prod_{1\leq j\leq p}(x_{\ell'_{\SSS_j}}(\underline{y}
_{\ell'_{\SSS_j}}))^{\delta_{{\SSS_j}}}\matG_{\ell'_{\SSS_j}}\right|\leq a_0^2|x|^{-4}.
$$
Thus the assertion follows by choosing $K=\max\{1,a_0,a_0^2\}$.
\end{proof}
\begin{lemma}\label{ciondolo}
    Let $\vartheta\in\gotF^{(k)}_{\nu,\z,h}$. Then, one has
    \begin{equation}\label{tutticontenti}
    \begin{aligned}
                \left|\prod_{\ell\in L(\vto)}\matG_{\ell}\prod_{j\ge0}\prod_{\SSS\in\gotT_j(\vartheta)}(x_{\ell'_{\SSS}}(\underline{y}
                _{\ell'_{\SSS}}))^{\delta_{{\SSS}}}\prod_{\ell\in L(\sto)}\matG_\ell\right|\leq (KA(h_0))^{2k}
                e^{\frac{s}{4}K(\vartheta)},
    \end{aligned}
    \end{equation}
    where $K(\vartheta)$ is defined in \eqref{porcamadonna}, $A(h_0)$ is defined in the proof of Corollary \ref{convergenzavaluenr} and $K$ 
    is the constant appearing in Lemma \ref{drhouse}.
\end{lemma}

\begin{proof}
    Let us define $\gotL(\vartheta)$ as the set of non-resonant lines which enter the chains of $\vartheta$ and set 
    $L^*_{\!N\!R}(\vartheta):=L_{\!N\!R}(\vartheta)\setminus\gotL(\vartheta)$. Moreover, set $\Gamma(\vartheta)$ as 
    the set of all the chains of RCs contained in $\vartheta$. We can rewrite the product 
    of the propagators appearing in the l.h.s.~of \eqref{tutticontenti} as
    
    $$
\prod_{\ell\in L(\vto)}\matG_{\ell}\prod_{j\ge0}\prod_{\SSS\in\gotT_j(\vartheta)}(x_{\ell'_{\SSS}}(\underline{y}
                _{\ell'_{\SSS}}))^{\delta_{{\SSS}}}\prod_{\ell\in L(\sto)}\matG_\ell=\prod_{\ell\in L^*_{\!N\!R}(\vartheta)}
\matG_\ell\prod_{\Xi\in\Gamma(\vartheta)}\prod_{\SSS\in\Xi}(x_{\ell'_{\SSS}}(\underline{y}
_{\ell'_{\SSS}}))^{\delta_{{\SSS}}}\matG_{\ell'_{\SSS}}.
    $$
    Next, we can apply Lemma \ref{drhouse} to bound the term in the r.h.s.~of the equality above as
    
    $$
    \left|\prod_{\ell\in L^*_{\!N\!R}(\vartheta)}\matG_\ell
    \prod_{\Xi\in\Gamma(\vartheta)}
    \prod_{\SSS\in\Xi}(x_{\ell'_{\SSS}}(\underline{y}_{\ell'_{\SSS}}))^{\delta_{{\SSS}}}\matG_{\ell'_{\SSS}}\right|\leq\prod_{\ell\in L^*_{\!N\!R}(\vartheta)}K|x_\ell(\underline{y}_\ell)|^{-5},
    $$
    where we used that $x_\ell(\underline{y}_\ell)=
    x_{\ell_{\SSS_1}}(\underline{y}_{\ell_{\SSS_1}})=x_{\ell'_{\SSS_j}}(\underline{y}_{\ell'_{\SSS_j}})$, 
    for all $j=1,\ldots,p$, by the conservation law \eqref{conserva} and the definition of RC (see Definition \ref{SEC}). Moreover, 
    by \eqref{supportone},
    $|x_\ell(\underline{y}_{\ell})|^{-1}<32(\be_\om^\star(m_{h_\ell}))^{-1}$ and, in particular, given
     $h_0\in\ZZZ_+$, we can bound $|x_\ell(\underline{y}_{\ell})|^{-1}<32(\be_\om^\star(m_{h_0}))^{-1}$, 
     for all line $\ell$ with scale $h_\ell\leq h_0$. Reasoning as in \eqref{antico}, one can bound
    $$
    \begin{aligned}
            \prod_{\ell\in L^*_{\!N\!R}(\vartheta)}K|x_\ell(\underline{y}_\ell)|^{-5}&\leq K^{2k}  
              \prod_{\ell\in L^*_{\!N\!R}(\vartheta)}|x_\ell(\underline{y}_\ell)|^{-5}\\
            &\leq (KA(h_0))^{2k}\exp\left(10K(\vartheta)
            \sum_{h\ge h_0}\frac{2}{2^{m_h-1}}\log\left(\frac{2}{\beta^\star_\om(m_h)}\right)\right),
    \end{aligned}
    $$
so one can choose $h_0$ such that

\begin{equation}\label{bryunoo1}
10\sum_{h\ge h_0}\frac{2}{2^{m_h-1}}\log\left(\frac{2}{\beta^\star_\om(m_h)}\right)<\frac{s}{4},
\end{equation}
and the assertion follows.
\end{proof}

\begin{coro}\label{sintomo}
    Let $\vartheta\in\gotF^{(k)}_{\nu,\z,h}$. Then, one has
    
       \begin{equation}\label{preli1}
                \|\Val_\matR(\vartheta)\|_\z\leq D_1^k
                \prod_{\substack{{v\in N(\vartheta)}\\{\de_v=1}}}e^{-\frac{s}{4}|\nu_v|_\star},    
        \end{equation}
    for a suitable $D_1=D_1(A_0)>0$. 
%
\end{coro}

\begin{proof}
    The proof follows from Lemmas \ref{noprob}, \ref{ciondolo},
     with the constants $D_1$ given by
     
    $$
    D_1:=32eMr(A_0)^{-1}\|f\|_{s,\rho,\star}s^{-2}K^2A^2(h_0)\max\{1,c_1\},
    $$
    recalling the definition \eqref{raggiocau} of $r(A_0)$.
\end{proof}

\begin{lemma}\label{granfinale}
  For all $k\ge1$, $\z\in\{\al,A\}$ and all $\nu\in\ZZZ^\ZZZ_f\setminus\{0\}$, the 
  coefficient $\z^{(k)}_\nu$ admits the bounds
  $$
  \|\z^{(k)}_\nu\|_\z\leq D_2^ke^{-\frac{s}{4}|\nu|_\star}.
  $$
  for a suitable positive constant $D_2$.
\end{lemma}

\begin{proof}
    By Lemma \ref{notte2526}, the coefficient $\z^{(k)}_\nu$ can be written as
    
    $$
\z^{(k)}_\nu=\sum_{\vartheta\in\gotF^{(k)}_{\nu,\z,h}}\Val_\matR(\vartheta).
    $$
Hence, using bound \eqref{preli1} and Lemma \ref{formine}, one has that
$$
\|\z^{(k)}_\nu\|_\z\leq\sum_{\vartheta\in\gotF^{(k)}_{\nu,\z,h}}\|\Val_\matR(\vartheta)\|_\z
\leq D_1^k\sum_{\vartheta\in\gotF^{(k)}_{\nu,\z,h}}
\prod_{\substack{{v\in N(\vartheta)}\\{\de_v=1}}}e^{-\frac{s}{4}|\nu_v|_\star}\leq(4D_1)^ke^{-\frac{s}{4}|\nu|_\star}.
$$

Thus it suffices to choose $D_2:=4D_1$ and the assertion follows.
\end{proof}
In view of Lemma \ref{granfinale}, the function $A(\f;\e)$ in \eqref{p} can be bounded as
\[
\|A\|_{\gotq,\io}\leq C(s)\frac{D_2\e}{1-D_2\e},
\]
for a suitable $C(s)>0$, where  we recall that
\begin{equation}\label{defD2}
D_2=\frac{\gote}{r(A_0)};\quad \gote=\gote(\om,\|f\|_{s,\rho,\star},s,\rho,h_0):=\frac{131072eM\max\{1,c_1\}}{s^2(\be_\om^\star(m_{h_0}))^2}\|f\|_{s,\rho,\star}K^2,
\end{equation}
with $K$ the constant appearing in \eqref{apoca}.
Since $r(A_0)>\rho/2$, we can bound
\[
 C(s)\frac{D_2\e}{1-D_2\e}\leq C(s)\frac{2\gote\e/\rho}{1-2\gote\e/\rho}=C(s)\frac{2\gote\e^{2/3}/c}{1-2\gote\e^{2/3}/c}.
\]
Note that there exists $\e_1>0$ such that the inequality 
\[
C(s)\frac{2\gote\e^{2/3}/c}{1-2\gote\e^{2/3}/c}<\frac{c}{2}\e^{1/3},
\]
which can be written as
\[
\gote \e^{1/3}\Big(C(s)\frac{2\gote}{c}+\e^{1/3}\Big)<\frac{c}{2},
\]
holds for any $|\e|<\e_1$. Hence, for such values of $\e$, one has that $\|A\|_{\gotq,\io}<\rho/2$, or in other words that 
$A\in\matU_{\rho/2}(\ell^{\gotq,\io}(\RRR)).$
\begin{defi}\label{diowic}
    We denote with $\mathcal{D}_{\gamma,\,\mu_1,\,\mu_2}$ the set
    
\begin{equation}\label{dioweakk}
    \mathcal{D}_{\gamma,\,\mu_1,\,\mu_2} := 
    \left\{\om\in\RRR^\ZZZ\,:\, |\om\cdot\nu|\ge \gamma\prod_{j\in\ZZZ}
    (1+\langle j\rangle^{\mu_1}|\nu_j|^{\mu_2})^{-(\mathfrak{q}+1)},\quad
     \forall \,\,\nu\in\ZZZ^\ZZZ_f\setminus\{0\}\right\}.
\end{equation}

Here an henceforth, we fix $\mu_1, \mu_2>1$.
\end{defi}

\begin{prop}\label{bbbb}
Under the hypotheses of Theorem \ref{KAMMONISSIMO}, for $\mu_1,\mu_2>1$, $\gamma>0$ and a suitable 
$h_0\in\NNN$, we have
\[
\e_0=\min\{\tilde\e,\e_1,\e_\star\} 
\]
and $\e_\star$ is defined as 
\[
\e_\star:=\frac{s^2}{131072eMK^2\|f\|_{s,\rho,\star}\max\{1,c_1\}}r(A_0)\inf_{\om\in\mathcal{D}_{\gamma,\mu_1,\mu_2}}
\be_\om^\star(m_{h_0})^2.
\]
In particular, one has that $\be_\om^\star(m_{h_0})$ is proportional to $\gamma$.
\end{prop}
\begin{proof}
The last part of Proposition \ref{bbbb} follows by noting that if $\om\in \mathcal{D}_{\gamma,\mu_1,\mu_2}$,
 then one can write $\om=\gamma\om_*$, where $\om_*\in\mathcal{D}_{1,\mu_1,\mu_2}$. In particular, it follows 
 that $\be_\om^\star(m)=\gamma\be_{\om_*}^\star(m)$ for any $m\in\NNN$. 
\end{proof}

Proposition \ref{bbbb} concludes the first part of the proof of Theorem \ref{KAMMONISSIMO}. We now aim to 
prove \eqref{misurazza}.
\subsection{Proof of \eqref{misurazza}}\label{questo}

We conclude this chapter by proving the last part of Theorem \ref{KAMMONISSIMO}, i.e.~the 
measure statement \eqref{misurazza}.

Fix $\rho>0$ and note that if $h$ is quadratic then

\begin{equation}\label{mappa}
\om:\mathscr{U}_\rho(\ell^{\mathfrak{q},\infty}(\RRR))\to \ell^{\mathfrak{q},\infty}(\RRR);
\qquad \om(I):=\om_0+\mathcal{Q}I,
\end{equation}
with $\mathcal{Q},\calQ^{-1}\in\mathcal{M}(\ell^{\mathfrak{q},\infty}(\RRR))\cap\MM(\ell^{\io}(\RRR))$. 
Note that $I\mapsto\om(I)$ is a real analytic diffeomorphism defined in 
$\mathscr{U}_\rho(\ell^{\mathfrak{q},\infty}(\RRR))$, i.e.~a real analytic map
which is also a differentiable 
homeomorphism and its inverse is a differentiable map as well. 

We start by introducing the following set.


\begin{defi}$\textbf{\emph{(Good Actions).}}$\label{biblico} Let $\rho>0$ be 
fixed and $\om$ as in \eqref{mappa}. We set

\begin{equation}\label{kosa}
    \mathscr{K}_\rho := \{I\in\mathscr{U}_\rho(\ell^{\mathfrak{q},\infty}(\RRR))\,:\,\om(I)\in\mathfrak{B}^\star\}.
\end{equation}
 The set $\mathscr{K}_{\rho}$ is called the \emph{``set of good actions"}. 
\end{defi}


The main theorem of this section is the following. As we shall see, a corollary of the result 
below will suffice to complete the final part of Theorem \ref{KAMMONISSIMO}.


\begin{theorem}\label{CorsiB}
    Let $\rho>0$ be fixed, consider the ball $\mathscr{U}_\rho(\ell^{\mathfrak{q},\infty}(\RRR))$ 
    and the probability measure \eqref{muuu}. Moreover, set $\om$ as in \eqref{mappa}. 
    Then, it holds that $\mu(\mathscr{K}_\rho)>0.$
\end{theorem}



\begin{rmk}\label{matriosca}
\emph{
    Let us set $\gamma,\,\mu_1,\,\,\mu_2>1$, fix $\rho>0$ and consider the set
$$
\mathscr{K}_{\rho}^{}(\gamma):=
\{I\in\mathscr{U}_\rho(\ell^{\mathfrak{q},\infty}(\RRR))\,:\, 
\om(I)\in\mathcal{D}_{\gamma,\,\mu_1,\,\mu_2}\}.
$$
By Lemma \ref{lesgoski}, it follows that 
$\mathscr{K}_{\rho}(\gamma)\subseteq\mathscr{K}_{\rho}$. Then, we can change 
our claim by saying that we want to prove that the complement of 
$\mathscr{K}_{\rho}(\gamma)$ with respect to 
$\mathscr{U}_\rho(\ell^{\mathfrak{q},\infty}(\RRR)$, namely 
$\mathscr{U}_\rho(\ell^{\mathfrak{q},\infty}(\RRR)\setminus\mathscr{K}_{\rho}(\gamma))
:=\mathscr{R}_{\rho}(\gamma)$, has measure $\mu(\mathscr{R}_{\rho}(\gamma))=
C\gamma$ for a suitable $C>0$. The set $\mathscr{R}_{\rho}(\gamma)$ is called 
``\emph{set of resonant actions}".
}
\end{rmk}


Let us write $\mathscr{R}_{\rho}(\gamma)$ explicitly as

$$
\mathscr{R}_{\rho}(\gamma)=\bigcup_{\nu\in\ZZZ^\ZZZ_f\setminus\{0\}}
\underbrace{\left\{I\in\mathscr{U}_\rho(\ell^{\mathfrak{q},\infty}(\RRR))\,:\, |\om(I)\cdot\nu|
<\gamma\prod_{j\in\ZZZ}(1+\langle j\rangle^{\mu_1}|\nu_j|^{\mu_2})^{-
(\mathfrak{q}+1)}\right\}}_{:=\mathscr{R}^{(\nu)}_\rho(\gamma)}.
$$

Since $\om$ is continuous w.r.t.~the product topology, then $I\to\om(I)$ is a 
$\mu$-measurable map. This implies that, for all $\nu\in\ZZZ^\ZZZ_f\setminus\{0\}$,  
$\mathscr{R}^{(\nu)}_\rho(\gamma)$ is a $\mu$-measurable set, hence we can 
give a bound on the probability measure of the set of resonant actions, which is 
a $\mu$-measurable set as well.
For simplicity of notation, let us set

$$
\Delta_{\mu_{1,2}}^{(\nu)}:=\prod_{j\in\ZZZ}(1+\langle j\rangle^{\mu_1}|\nu_j|^{\mu_2})^{-(\mathfrak{q}+1)}.
$$

Since $\mathcal{Q}$ is symmetric, $I\in\mathscr{R}^{(\nu)}_\rho(\gamma)$ 
if and only if it holds that

\begin{equation}\label{orasi}
|\om_0\cdot\nu+I\cdot\mathcal{Q}\nu|<\gamma\Delta_{\m_{1,2}}^{(\nu)},    
\end{equation}

Moreover, since $\calQ$ admits a matrix representation, \eqref{orasi} can  be rewrtited as

\begin{equation}\label{epifania}
   -\gamma\Delta_{\m_{1,2}}^{(\nu)}-\om_0\cdot\nu<\sum_{j\in\ZZZ} I_j(\mathcal{Q}
   \nu)_j<\gamma\Delta_{\m_{1,2}}^{(\nu)}-\om_0\cdot\nu;
   \quad (\mathcal{Q}\nu)_j=\sum_{k\in\ZZZ}\mathcal{Q}_{jk}\nu_k.
\end{equation}

Note that the sum $(\mathcal{Q}\nu)_j$ is actually finite, since $\nu\in\ZZZ^\ZZZ_f$; 
for the same reason, $\om_0\cdot\nu$ is a finite sum, while the sum on $j$ is, 
in general, not finite. Let $j_0\in\ZZZ$ be such that $\|\calQ\nu\|=|(\calQ\nu)_{j_0}|$. 
Such an index exists since $\calQ\nu\in\ell^\infty(\RRR)$, as $\calQ$ is a bounded 
operator, and depends on the choice of $\nu\in\ZZZ^\ZZZ_f$, i.e.~$j_0=j_0(\nu)$.

If we set, for brevity,

$$
\mathfrak{a}(I_{j\neq j_0}):=\frac{1}{\|\mathcal{Q}\nu\|}\left(-
\gamma\Delta_{\m_{1,2}}^{(\nu)}-\om_0\cdot\nu-\sum_{\substack{{j\in\ZZZ}\\j\neq j_0}}
 I_j(\mathcal{Q}\nu)_j\right)
$$
and

$$
\mathfrak{b}(I_{j\neq j_0}):=\frac{1}{\|\mathcal{Q}\nu\|}\left(
\gamma\Delta_{\m_{1,2}}^{(\nu)}-\om_0\cdot\nu-\sum_{\substack{{j\in\ZZZ}\\j\neq j_0}} 
I_j(\mathcal{Q}\nu)_j\right),
$$
we can rewrite \eqref{epifania} as

\begin{equation}\label{letale}
\mathfrak{a}(I_{j\neq j_0})<I_{j_0}<\mathfrak{b}(I_{j\neq j_0}).  
\end{equation}

Of course $\|\mathcal{Q}\nu\|\ne0$ if $\nu\in\ZZZ^\ZZZ_f\setminus\{0\}$, 
since $\mathcal{Q}$ is invertible and the minimum value which $\|\mathcal{Q}\nu\|$ 
can assume is\footnote{Here, $C$ is the constant such that $\|\mathcal{Q}^{-1}\|\leq C$.} 
$C^{-1}$. Indeed, by writing $y=\mathcal{Q}\nu$, one has that 
$\nu=(\mathcal{Q}^{-1})y$ — note that $\nu\ne0$ if $y\ne 0$ —. Then, it holds that

\begin{equation}\label{yppy}
  	  \begin{aligned}
 		   \sup_{\nu\ne0}\frac{1}{\|\mathcal{Q}\nu\|}\leq\sup_{\nu\ne0}
		   \frac{\|\nu\|}{\|\mathcal{Q}\nu\|}=\sup_{y\ne0}
		   \frac{\|(\mathcal{Q}^{-1})y\|}{\|y\|}=\|(\mathcal{\mathcal{Q}}^{-1})\|_{op}
		   \leq C.
	   \end{aligned}
\end{equation}

If $I_{j_0}$ satisfies \eqref{letale}, then $I_{j_0}$ belongs to the interval 
$\Omega(I_{j\neq j_0}):=(\mathfrak{a}(I_{j\neq j_0}),\mathfrak{b}(I_{j\neq j_0}))$ 
which has probability measure equals to

\begin{equation}\label{misurino}
    {\rm meas}(\Omega(I_{j\neq j_0})):=
    \frac{|\mathfrak{b}(I_{j\neq j_0})-\mathfrak{a}(I_{j\neq j_0})|}
    {2\rho\langle j_0\rangle^{-\mathfrak q}}=\frac{\gamma\Delta_{\m_{1,2}}^{(\nu)}}
    {\rho\|\mathcal{Q}\nu\|}\langle j_0\rangle^\mathfrak q=:\de_\nu(\gamma)\langle j_0\rangle^\mathfrak q,
\end{equation}
where we defined $\de_\nu(\gamma):=
\gamma\Delta_{\m_{1,2}}^{(\nu)}/\rho\|\mathcal{Q}\nu\|$. Note that 
$\de_\nu(\gamma)\to0$ if $\gamma\to0$.
Also, note that for $\de_\nu(\gamma)$ sufficiently small — and then, for $\gamma$ 
sufficiently small —, $\mathscr{R}^{(\nu)}_{\rho}(\gamma)$ is contained into the 
$j_0$-normal domain

$$
\begin{aligned}
\mathscr{N}_\rho^{(j_0)}&:=\left\{I\in\mathscr{U}_\rho(\ell^{\mathfrak{q},\infty}(\RRR))
\,:\, I_{j_0}\in\Omega(I_{j\neq j_0})\right\}\\
&=\prod_{\substack{{j\in\ZZZ}\\{j\leq j_0-1}}}
[-\rho\langle j\rangle^{-\mathfrak q},\rho\langle j\rangle^{-\mathfrak q}]\times\Omega(I_{j\neq j_0})
\times \prod_{\substack{{j\in\ZZZ}\\{j\ge j_0+1}}}
[-\rho\langle j\rangle^{-\mathfrak q},\rho\langle j\rangle^{-\mathfrak q}]
\end{aligned}
$$
whose measure, using \eqref{misurino}, is $\mu_\rho(\mathscr{N}_\rho^{(j_0)})=
\de_\nu(\gamma)\langle j_0\rangle^\mathfrak q$. Then, we may bound

$$
\mu_\rho(\mathscr{R}^{(\nu)}_{\rho}(\gamma))\leq\mu_\rho(\mathscr{N}_\rho^{(j_0)})=\de_\nu(\gamma)\langle j_0\rangle^\mathfrak q.
$$

Finally, using the last bound, \eqref{yppy} and Lemma \ref{hamburger}, one has that

$$
\begin{aligned}
\mu_\rho(\mathscr{R}_\rho(\gamma))&\leq\frac{C\gamma}{\rho}\sum_{\nu\in\ZZZ^\ZZZ_f}\langle 
j_0\rangle^\mathfrak q\prod_{j\in\ZZZ}\frac{1}{(1+\langle j\rangle^{\mu_1}|\nu_j|^{\mu_2})^{\mathfrak q+1}}\\
&\leq \frac{C\gamma}{\rho}\sum_{\nu\in\ZZZ^\ZZZ_f}\prod_{j\in\ZZZ}\frac{1}
{1+\langle j\rangle^{\mu_1}|\nu_j|^{\mu_2}}\leq\tilde{C}\gamma,
\end{aligned}
$$
which is enough to conclude the proof of Theorem \ref{CorsiB}.

\begin{coro}
Suppose the assumptions of Theorem \ref{KAMMONISSIMO} hold. Then, \eqref{misurazza} holds.
\end{coro}

\begin{proof}
In view of Lemma \ref{hamburger}, one can bound
\[
\mu_\rho\left(\mathscr{U}_\rho(\ell^{\mathfrak{q},\infty}(\RRR)) \setminus\TT(\bar\e)\right)\leq 
\mu_\rho(\{I\in\mathscr{U}_\rho(\ell^{\mathfrak{q},\io}(\RRR))\,:\, \om(I)\not\in \mathcal{D}_{\gamma,\mu_1,\mu_2}\})
\leq C\gamma,
\]
so that, by using Proposition \ref{bbbb}, one has $\mu_\rho(\TT(\bar{\e}))\leq
 1-\OOOO(\gamma)\leq 1-\OOOO(\sqrt{\bar{\e}})$ and, by taking the limit $\bar{\e}\to0$, the assertion follows.
\end{proof}

\appendix

\section{Analytic estimates}\label{stapp}

In this section we prove some properties of the space $\mathscr{H}^s_{\star,\rho}$, 
in particular we prove that the choice of the $\star$-norm \eqref{stella} ensure that $f \in \mathscr{H}^s_{\star,\rho}$ is real-analytic
in the sense of Definition \ref{deficiente}. 
Let us start with the following technical Lemma.

\begin{lemma}\label{existebis}
{Fix $\rho>0$ and let $f:\mathscr{U}_\rho(\ell^{\mathfrak{q},\io}(\RRR))\to\RRR$ be a function of the form
\[
f(I)=f(0)+
\sum_{p\ge1}\sum_{j_1,\ldots,j_p\in\ZZZ} f_{j_1,\ldots,j_p}I_{j_1}\ldots I_{j_p},
\] 
where $f_{j_1,\ldots,j_p}\in\CCC$ and $f_{\sigma(j_1),\ldots,\sigma(j_h)}=f_{j_1,\ldots,j_h}$ for any permutation $\sigma\in S_h$. 
If $|f|_{s,\rho,\star}<+\infty$, where $|\cdot|_{s,\rho,\star}$ is 
the analytic norm defined in \eqref{eccolaqui}, then one has}
\begin{equation}\label{bankai}
{f_{j_1,\ldots,j_p}=\frac{1}{p!}\frac{\del^pf(0)}{\del I_{j_1}\ldots\del I_{j_p}},\qquad \forall\,\,p\in\ZZZ_+.} 
\end{equation}
%
\end{lemma}

\begin{proof}
If $p=0$, the statement is trivial. Assume then $p\ge1$ and write 
$$
{
\begin{aligned}
f(I)&=f(0)+\sum_{h=0}^{p-1}\sum_{j_1,\ldots,j_h\in\ZZZ} f_{j_1,\ldots, j_h}I_{j_1}\ldots I_{j_h}\\
&+\sum_{q_1,\ldots,q_p\in\ZZZ}f_{q_1,\ldots, q_p}I_{q_1}\ldots I_{q_p}
+\sum_{h\ge p+1} \sum_{j_1,\ldots,j_h\in\ZZZ}f_{j_1,\ldots, j_h}I_{j_1}\ldots I_{j_h}.
\end{aligned}
}
$$
But then
\[
\frac{\del^pf(0)}{\del I_{j_1}\ldots\del I_{j_p}}=\left.\frac{\del^p f(I)}{\del I_{j_1}\ldots\del I_{j_p}}\right|_{I=0}= \left.\frac{\del^p }{\del I_{j_1}\ldots\del I_{j_p}} 
	\sum_{q_1,\ldots,q_p\in\ZZZ}f_{q_1,\ldots, q_p}I_{q_1}\ldots I_{q_p}\right|_{I=0}\!\!\!\!\! = p! f_{j_1,\ldots, j_p}
\]
where in the last equality we used that $f_{\sigma(q_1),\ldots,\sigma(q_h)}=f_{q_1,\ldots,q_h}$, for any permutation $\sigma\in S_h$
and any $h\ge1$. Thus the assertion follows.
\end{proof}

\begin{coro}\label{existe2}
{Under the hypotheses of Lemma~\ref{existebis} one has $f\in\calA_\rho.$}
\end{coro}

\begin{proof}
{By using Lemma \ref{existebis}, we can bound}

$$
{
\sum_{p\ge 1}\left|\sum_{j_1,\ldots j_p\in\ZZZ}|f_{j_1,\ldots,j_p}|I_{j_1}\ldots I_{j_p}\right|=
\sum_{p\ge 1}\frac{1}{p!}\left|\sum_{j_1,\ldots j_p\in\ZZZ}\left|\frac{\del^p f(0)}{\del I_{j_1}\ldots
\del I_{j_p}}\right|I_{j_1}\ldots I_{j_p}\right|\leq |f|_{s,\rho,\star}
}
$$
{which proves the assertion.}
\end{proof}

\begin{lemma}\label{sbuffata}
{Let $f\in\calA_\rho$ and fix $I_0\in \mathscr{U}_\rho(\ell^{\mathfrak{q},\io}(\RRR))$. Set
\[
r(I_0):=
\sup\{r'<\rho\, :\, \mathscr{U}_{r',I_0}(\ell^{\mathfrak{q},\io}(\RRR))\subset\mathscr{U}_\rho(\ell^{\mathfrak{q},\io}
(\RRR))\}
\]
and consider any $\de<r(I_0)/e$. Then, for any $I\in\mathscr{U}_{\de,I_0}(\ell^{\mathfrak{q},\io}(\RRR))$ one can write}
\begin{equation}\label{spentissimo}
{f(I_0+I)=f(I_0)+ \sum_{p\ge 1}\frac{1}{p!}d_I^p f(I_0)\underbrace{[I,\ldots,I]}_{p-times}}
\end{equation}
{and one has
\begin{equation}\label{ultradone}
\sum_{p\ge0}\frac{1}{p!}\|d_I^p f(I_0)\|_{op,\gotq,\io}\de^p\leq C|f|_\rho
\end{equation}
for a suitable $C>0$ depending on $I_0$.}
\end{lemma}

\begin{proof}
The identity \eqref{spentissimo} is a direct consequence of the definition \eqref{difa} and Lemma \ref{existebis},
thus it remains to prove the bound \eqref{ultradone}. By Cauchy estimate for functions belonging to a Banach space 
 (see \cite{APT}) and the Stirling's 
 approximation, one has
\[
\sum_{p\ge0}\frac{1}{p!}\|d_I^p f(I_0)\|_{op,\gotq,\io}\leq |f|_\rho \sum_{p\ge 0}\frac{p^p}{p!}\frac{1}{r^p(I_0)}\de^p\leq 
|f|_\rho\sum_{p\ge 0}\left(\frac{e\de}{r(I_0)}\right)^p,
\]
so the assertion follows.
\end{proof}

\begin{lemma}\label{caaarino}
    Let $\mathfrak{q}>1$ and
    assume the condition $|\del_If|_{s,\rho,\star,\mathfrak{q},\infty}<+\infty$
    to hold. Then, there exists $C>0$ such that $|f|_{s,\rho,\star}\le C\|f\|_{s,\rho,\star}$.
\end{lemma}

\begin{proof}
      Let us bound
    $$
    \begin{aligned}
|f|_{s,\rho,\star}\leq\sum_{\nu\in\ZZZ^\ZZZ_f}e^{s|\nu|_\star}|f_\nu(0)|+
\rho\sum_{\nu\in\ZZZ^\ZZZ_f}e^{s|\nu|_\star}
\sum_{p\ge0}\frac{1}{p!}\|d_I^{p+1}f_\nu(0)\|_{op,\gotq,\io}\rho^p.
    \end{aligned}
    $$
    To prove our claim, we need to show the existence of a constant $c_1>0$ 
    such that $\|d_I^{p+1}f_\nu(0)\|_{op,\gotq,\io}\leq c_1\bvert d_I^p\del_If_\nu(0)\bvert_{op,\mathfrak{q},\infty}$. 
    Given $\x_1,\ldots,\x_{p+1}\in\ell^{\mathfrak{q},\infty}(\RRR)$, one has  
    
    \begin{equation}\label{pokemon}
   		 \begin{aligned}
			&\left|\sum_{j_1,\ldots,j_{p+1}\in\ZZZ}\left|\frac{\del^{p+1}f_\nu(0)}
			{\del I_{j_1}\ldots\del I_{j_{p+1}}}\right|(\x_1)_{j_1}\ldots(\x_{p+1})_{j_{p+1}}\right|\\
			&\qquad\qquad\leq\sum_{j\in\ZZZ}|(\x_{p+1})_j|\left|\sum_{j_1,\ldots,j_{p}
			\in\ZZZ}\left|\frac{\del^{p+1}f_\nu(0)}{\del I_{j_1}\ldots\del I_{j_{p}}\del I_j}\right|
			(\x_1)_{j_1}\ldots(\x_{p})_{j_{p}}\right|\\
			&\qquad\qquad\leq\tilde{C}\left(\sup_{j\in\ZZZ}\left|\sum_{j_1,\ldots,j_{p}\in\ZZZ}\left|
			\frac{\del^{p+1}f_\nu(0)}{\del I_{j_1}\ldots\del I_{j_{p}}\del I_j}\right|
			(\x_1)_{j_1}\ldots(\x_{p})_{j_{p}}\right|\langle j\rangle^\mathfrak{q}\right)
			\sum_{j\in\ZZZ}\langle j\rangle^{-\mathfrak{q}},
 		   \end{aligned}        
    \end{equation}
    so that, taking the supremum over $\|\x_j\|_{\mathfrak{q},\infty}=1$ for $j=1,\ldots,p$ 
    and setting $c_1:=\tilde{C}$, the assertion follows with $C=\max\{1,c_1\rho\}$.
\end{proof}

In view of Lemma \ref{caaarino}, the space $\mathscr{H}^s_{\star,\rho}$ is a subspace 
of the space of real analytic functions. 






\begin{lemma}\label{miracolo1}
For any $s$, $\rho>0$, any $f\in\mathscr{H}^s_{\star,\rho}$ and any $p\ge0$
one has
    \begin{equation}\label{cauchy1}
        \bvert d^p_I\del_If_\nu(0)\bvert_{op,\mathfrak{q},\infty} \leq p!\rho^{-p}\|f\|_{s,\rho,\star}e^{-s|\nu|_\star}.
    \end{equation}
\end{lemma}


\begin{proof}
It follows from the definition of $\|f\|_{s,\rho,\star}$ (see \eqref{om1}).
\end{proof}

\begin{rmk}\label{vantaggio}
\emph{
{
In view of Lemma \ref{sbuffata} we can extend Lemma \ref{miracolo1}. In fact, one has that
\[
  \bvert d^p_I\del_If_\nu(I_0)\bvert_{op,\mathfrak{q},\infty} \leq (2e)^pp!r(I_0)^{-p}\|f\|_{s,\rho,\star}e^{-s|\nu|_\star}.
\]}
}
\end{rmk}


We now prove that if
$f\in\mathscr{H}^s_{\star,\rho}$, then it admits a totally convergent Fourier series representation as in \eqref{fourierf0} 
and its gradient, together with its $p,q$-differentials, satisfy 
the Cauchy estimates.

\begin{lemma}\label{miracolo2}
  Fix $s,\rho>0$. 
    Any function $f\in\mathscr{H}^s_{\star,\rho}$ 
    admits a totally convergent representation as in \eqref{fourierf0}, the
    $\ell^2$-gradients $\del_\theta f$ and $\del_I f$ are analytic sequences in $\ell^{\gotq,\io}$ and $\ell^\io$
    respectively according to Definition \ref{anal}
and  for any $s'\in(0,s)$ the following Cauchy estimates hold
    \begin{subequations}\label{caucaucau}
    \begin{align}
    &\sup_{\substack{\|z_j\|=1\\\forall 1\leq j\leq q}}
    \sup_{\substack{\|\x_j\|_{\mathfrak{q},\infty}=1\\\forall 1\leq j\leq p}}
    \|d^q_\theta d^p_I\del_I f[z_1,\ldots,z_q,\x_1,\ldots,\x_p]\|_\io\leq 
    \frac{p!q!\rho^{-p}}{(s-s')^q}\|f\|_{s,\rho,\star},\label{cauchy2}\\
    &\sup_{\substack{\|z_j\|=1\\\forall 1\leq j\leq q}}
    \sup_{\substack{\|\x_j\|_{\mathfrak{q},\infty}=1\\\forall 1\leq j\leq p}}
    \| d^p_Id^q_\theta\del_\theta f[z_1,\ldots,z_q,\x_1,\ldots,\x_p]\|_{\mathfrak{q},\infty}\leq 
    \frac{Cp!(q+1)!\rho^{1-p}}{(s-s')^{q+1}}\|f\|_{s,\rho,\star}.\label{cauchy3}
    \end{align}
    \end{subequations}
\end{lemma}



\begin{proof}
    The fact that the Fourier series representation of $f$ is totally convergent follows directly from the assumption 
    $f\in\mathscr{H}^s_{\star,\rho}$.
        In turn, the total convergence of the series implies that $f$ can be obtained as the uniform 
    limit of trigonometric polynomials. Now, if we define

$$
\begin{aligned}
    \tilde{d}^q_\theta f[z_1,\ldots,z_q](\theta,I)&:=\sum_{\nu\in\ZZZ^\ZZZ_f}
    f_\nu(I)d^q_\theta e^{\ii\nu\cdot\theta}[z_1,\ldots,z_q]\\
    &=\ii^q\sum_{\nu\in\ZZZ^\ZZZ_f}f_\nu(I)e^{\ii\nu\cdot\theta}
    z_q\cdot(\nu^q[z_1,\ldots,z_{q-1}])
\end{aligned}
$$
and

$$
\begin{aligned}
    \tilde{d}^p_I f[\x_1,\ldots,\x_p](\theta,0)&:=\sum_{\nu\in\ZZZ^\ZZZ_f}
    e^{\ii\nu\cdot\theta}d^p_If_\nu[\x_1,\ldots,\x_p](0)\\ 
    &=\sum_{\nu\in\ZZZ^\ZZZ_f}e^{\ii\nu\cdot\theta}
    \sum_{j_1,\ldots,j_p\in\ZZZ}\frac{\del^p f_\nu(0)}{\del I_{j_1}\ldots
    \del I_{j_p}}(\x_1)_{j_1}\ldots(\x_p)_{j_p},
\end{aligned}
$$
then, for any choice of $s'\in(0,s)$ and all $q'\ge1$, one has 

$$
\sum_{\nu\in\ZZZ^\ZZZ_f}\sup_{\substack{\|z_j\|=1\\ 1\leq j\leq q'}}
\sup_{\theta\in\TTT^\ZZZ_{s'}}\left|e^{\ii\nu\cdot\theta}f_\nu(I)\prod_{1\leq j\leq q'}
(\nu\cdot z_j)\right|\leq \sup_{\nu\in\ZZZ^\ZZZ_f}\|\nu\|_1^{q'}e^{-(s-s')|\nu|_\star}
\sum_{\nu\in\ZZZ^\ZZZ_f}e^{s|\nu|_\star}|f_\nu(I)|
$$
and, for any $\delta>0$, we may bound 

\begin{equation}\label{boundino}
    \sup_{\nu\in\ZZZ^\ZZZ_f}\|\nu\|_1^{q'}e^{-\delta|\nu|_\star}\leq
    \sup_{\nu\in\ZZZ^\ZZZ_f}|\nu|^{q'}_\star e^{-\delta|\nu|_\star}\leq {q'}!\delta^{-q'}.
\end{equation}

 The bound \eqref{boundino} implies the total convergence of 
 $\tilde{d}^q_\theta f[z_1,\ldots,z_q](\theta,I)$ and hence
 $\tilde{d}^q_\theta f[z_1,\ldots,z_q](\theta,I)=d^q_\theta f[z_1,\ldots,z_q](\theta,I)$.
On the other hand, for all $p\ge1$, one has 

$$
\sum_{\nu\in\ZZZ^\ZZZ_f}
\sup_{\substack{\|\x_j\|_{\mathfrak{q},\infty}=1\\1\leq j\leq p}}
\left|d^p_If_\nu[\x_1,\ldots,\x_p](0)\right|\leq\sum_{\nu\in\ZZZ^\ZZZ_f}
\|d_I^pf_\nu(0)\|_{op,\gotq,\io}
$$
and, writing $p=p'+1$, we can use bound \eqref{pokemon} to obtain

\begin{equation}\label{boundino2}
    \|d_I^pf_\nu(0)\|_{op,\gotq,\io}\leq c_1 \bvert d_I^{p'}\del_If_\nu(0)\bvert_{op,\gotq,\io}\leq c_1 
    e^{s|\nu|_\star}p'!\rho^{-p'}\sum_{p\ge0}\frac{1}{p!}\bvert d_I^{p}\del_If_\nu(0)\bvert_{op,\gotq,\io}\rho^{p}.
\end{equation}

The bound \eqref{boundino2} implies the total convergence of 
$\tilde{d}^p_I f[h_1,\ldots,h_p](\theta,0)$ and hence $\tilde{d}^p_I f[h_1,\ldots,h_p]
(\theta,0)=d^p_If[h_1,\ldots,h_p](\theta,0)$.

To show that the $\ell^2$-gradient $\del_\theta f$ is an analytic sequence, we note that

$$
	\begin{aligned}
    		|\del_\theta f|_{s',\rho,\gotq,\infty}&=\sum_{\nu\in\ZZZ^\ZZZ_f}
		e^{s'|\nu|_\star}\|\nu\|\sum_{p\ge0}\frac{1}{p!}\bvert d_I^p\del_If_\nu(0)\bvert_{op,\gotq,\io}\rho^p\\
    		&\leq \|f\|_{s,\rho,\star}(\sup_{\nu\in\ZZZ^\ZZZ_f}|\nu|_\star 
		e^{-(s-s')|\nu|_\star})\max\{1,c_1\rho\}<+\infty.
	\end{aligned}
$$

Moreover, to show that the $\ell^2-$gradient $\del_I f$ is an analytic 
sequence, for any $s'\in(0,s]$ we note that

$$
\begin{aligned}
    |\del_I f|_{s',\rho,\infty}&=\sum_{\nu\in\ZZZ^\ZZZ_f}e^{s'|\nu|_\star}
    \sum_{p\ge0}\frac{1}{p!}\bvert d_I^{p}\del_If_\nu(0)\bvert_{op,\infty}
    \rho^p\leq\|f\|_{s,\rho,\star}<+\infty.
\end{aligned}
$$

By doing so, we deduce that the $\ell^2-$gradients w.r.t.~the angles and w.r.t.~the 
actions of $f$ are well defined and equal to $\del_\theta f,\,\del_I f$ respectively. 
Moreover, $\del_\theta f,\,\del_I f$ are both analytic functions in 
$\TTT_{s'}^\ZZZ\times\mathscr{U}_{\rho}(\ell^{\mathfrak{q},\infty}(\RRR))$, 
for some $s'\in(0,s)$.

Finally, as to the Cauchy estimates, using the bound \eqref{boundino} we have 

$$
\begin{aligned}
	    &\sup_{\substack{\|z_j\|=1\\\forall 1\leq j\leq q}}
	    \sup_{\substack{\|\x_j\|_{\mathfrak{q},\infty}=1\\\forall 1\leq j\leq p}}
	    \|d^q_\theta d^p_I\del_I f[z_1,\ldots,z_q,\x_1,\ldots,\x_p](\theta,0)\|_{\infty}\\
	    &\,\,\,\,=\sup_{\substack{\|z_j\|=1\\\forall 1\leq j\leq q}}
	    \sup_{\substack{\|\x_j\|_{\mathfrak{q},\infty}=1\\\forall 1\leq j\leq p}}
	    \left\|\sum_{\nu\in\ZZZ^\ZZZ_f}e^{\ii\nu\cdot\theta}\prod_{1\leq j\leq q}(\nu\cdot z_j)
	    \sum_{j_1,\ldots,j_p\in\ZZZ}\frac{\del\del^pf_\nu(0)}{\del I\del I_{j_1}\ldots\del I_{j_p}}
	    (\x_1)_{j_1}\ldots(\x_p)_{j_p}\right\|_{\infty}\\
	    &\quad\,\,\leq \sum_{\nu\in\ZZZ^\ZZZ_f}p!\rho^{-p}q!(s-s')^{-q}e^{s|\nu|_\star}\frac{1}{p!}\bvert
	    d_I^p\del_If_\nu(0)\bvert_{op,\io}\rho^p\leq p!\rho^{-p}q!(s-s')^{-q}\|f\|_{s,\rho,\star}.
\end{aligned}
$$

Using the bound \eqref{boundino} again, we also have

$$
\begin{aligned}
   	 &\sup_{\substack{\|z_j\|_{\infty}=1\\\forall 1\leq j\leq q}}
	 \sup_{\substack{\|h_j\|_{\infty}=1\\\forall 1\leq j\leq p}}\| d^p_Id^q_\theta\del_\theta 
	 f[z_1,\ldots,z_q,h_1,\ldots,h_p]\|_{\gotq,\infty}\\
	 &\quad\,\,=\sup_{\substack{\|z_j\|=1\\\forall 1\leq j\leq q}}
	 \sup_{\substack{\|h_j\|_{\mathfrak{q},\infty}=1\\\forall 1\leq j\leq p}}
	 \left\|\sum_{\nu\in\ZZZ^\ZZZ_f}e^{\ii\nu\cdot\theta}\nu
	 \prod_{1\leq j\leq q}(\nu\cdot z_j)\sum_{j_1,\ldots,j_p\in\ZZZ}
	 \frac{\del^pf_\nu(0)}{\del I_{j_1}\ldots\del I_{j_p}}(h_1)_{j_1}\ldots(h_p)_{j_p}\right\|_{\gotq,\io}\\
    	 &\quad\,\,\leq c_1\sum_{\nu\in\ZZZ^\ZZZ_f}p'!\rho^{-p'}e^{-(s-s')|\nu|_\star}
	 \|\nu\|_1^{q+1}e^{s|\nu|_\star}\frac{1}{p'!}\bvert d_I^{p'}\del_If_\nu(0)\bvert_{op,\gotq,\io}\rho^{p'}\\
    	 &\quad\,\,\leq c_1\|f\|_{s,\rho,\star} p!\rho^{1-p}(q+1)!(s-s')^{-(q+1)},
\end{aligned}
$$
where we used Lemma \ref{caaarino} again and set $p=p'+1$. Finally, 
the bound \eqref{cauchy3} follows with $C=c_1$ and the proof is concluded.
\end{proof}



\begin{rmk}
\emph{
    In the proof of Lemma \ref{miracolo2}, we only used Lemma \ref{miracolo1} 
    and that $\|\cdot\|\leq\|\cdot\|_1\leq |\cdot|_\star$.
    }
\end{rmk}


\begin{rmk}\label{luivausatotanto}
\emph{
As a consequence of Lemma \ref{sbuffata}, the Cauchy estimates can be extended to Taylor expansions
centered at arbitrary points of the ball. More precisely, let $I_0\in\mathscr{U}_{\de}(\ell^{\mathfrak{q,\io}}(\RRR))$, where $\de=r(I_0)/2e$. One has
    \begin{equation}\label{cauchy20}
    \begin{aligned}
    \sup_{\substack{\|z_j\|=1\\\forall 1\leq j\leq q}}
    \sup_{\substack{\|\x_j\|_{\mathfrak{q},\infty}=1\\\forall 1\leq j\leq p}}
    &\|d^q_\theta d^p_I\del_I f[z_1,\ldots,z_q,\x_1,\ldots,\x_p](I_0)\|_{\infty} \\
    &\le 
    p!q!r(I_0)^{-p}\|f\|_{s,\rho,\star}\frac{(2e)^p}{(s-s')^q}
    \end{aligned}
    \end{equation}
    and
    \begin{equation}\label{cauchy30}
    \begin{aligned}
    \sup_{\substack{\|z_j\|=1\\\forall 1\leq j\leq q}}
    \sup_{\substack{\|\x_j\|_{\mathfrak{q},\infty}=1\\\forall 1\leq j\leq p}}
    &\| d^p_Id^q_\theta\del_\theta f[z_1,\ldots,z_q,\x_1,\ldots,\x_p](I_0)\|_{\gotq,\io} \\
    &\le p!(q+1)!r(I_0)^{1-p}\|f\|_{s,\rho,\star}\frac{C(2e)^{p}}{(s-s')^{q+1}}.
    \end{aligned}
    \end{equation}
    }
\end{rmk}



\section{Estimates on the Frequencies}\label{ap}

Here we recall some known facts about Diophantine and Bryuno vectors in infinite dimension.

\subsection{A Bourgain's Lemma}

The following measure estimate is proved by reasoning as in \cite{Brg}, Lemma 4.1.

\begin{lemma}\label{hamburger}
    Let us denote with $\mathcal{D}_{\gamma,\,\mu_1,\,\mu_2}^{(\tau)}$ the set
\begin{equation}\label{diostr}
    \mathcal{D}^{(\tau)}_{\gamma,\,\mu_1,\,\mu_2} := \left\{\om\in\RRR^\ZZZ\,:\,
     |\om\cdot\nu|\ge \gamma\prod_{j\in\ZZZ}(1+\langle j\rangle^{\mu_1}|\nu_j|^{\mu_2})^{-\tau},
     \quad \forall \,\,\nu\in\ZZZ^\ZZZ_f\setminus\{0\}\right\}.
\end{equation}
Moreover, let us fix $\mu_1, \mu_2>1$ and $\tau>\max\left\{\frac{1}{\mu_1},\frac{1}{\mu_2}\right\}$. 
Then, it holds that 

$$
\mu(\mathscr{U}_\rho(\ell^{\mathfrak{q},\infty}(\RRR))
\setminus\mathcal{D}^{(\tau)}_{\gamma,\,\mu_1,\,\mu_2})=\OOOO(\gamma),
$$
for all $\rho>0$. In other words, $\mathcal{D}^{(\tau)}_{\gamma,\,\mu_1,\,\mu_2}$ 
has measure $1-\OOOO(\gamma)$ in every ball of $\ell^{\mathfrak{q},\infty}(\RRR)$.
\end{lemma}
\subsection{On the measure of $\mathfrak{B}^\star$}\label{chetitolo}

The  aim of this section is to recall the following result whose details are given in \cite{CGP}.


\begin{prop}\label{lesgoski}
    Let $\sigma>2$. Then, for all $\mu_1>1+\mathfrak{q}$ and all $\mu_2>1$, 
    one has $\mathcal{D}_{\gamma,\,\mu_1,\,\mu_2}\subseteq \mathfrak{B}^\star$. 
    Moreover, there exists a sequence $\be_*=\be_*(\gamma,\mu_1,\mu_2,\s)=
    \{\be_*(m)\}_{m\in\NNN}$ such that for all $\om\in \mathcal{D}_{\gamma,\,\mu_1,\,\mu_2}$, 
    $m\in\NNN$ the condition $\be^\star_\om(m)\ge\be_*(m)$ holds. In paticular, 
    $\BB^\star(\om)$ is uniformly bounded, for 
    $\om\in\mathcal{D}_{\gamma,\,\mu_1,\,\mu_2}$, as
    
    $$
    \BB^\star(\om)\leq\BB_*:=\sum_{m\ge1}\frac{1}{2^m}\log\left(\frac{1}{\be_*(m)}\right)<+\infty.
    $$

    More generally, for all $\be=\{\be(m)\}_{m\in\NNN}$ such that
    
    $$
    \be(m)\leq\be_*(m)\quad \forall m\ge 1,\qquad \BB:=
    \sum_{m\ge1}\frac{1}{2^m}\log\left(\frac{1}{\be(m)}\right)<+\infty,
    $$
    there exists $\mathfrak{D}\subseteq\mathfrak{B}^\star$ such that 
    $\mathcal{D}_{\gamma,\,\mu_1,\,\mu_2}\subseteq\mathfrak{D}$ and 
    $\BB^\star(\om)\leq\BB$, for all $\om\in\mathfrak{D}$.
\end{prop}

\bigskip

\noindent
{\bf Data Availability Statement.} The Authors have no data associated to the present paper.

\noindent
{\bf Conflict of Interest.} The Authors declare that they have no conflict of interest.
 
 \noindent
 {\bf Declaration of AI Use.} The Authors did not use any A.I. in any part of this paper.

\end{document}